\documentclass[a4paper,14pt]{extarticle}

\usepackage[
  left=2cm,
  right=2cm,
  top=2.2cm,
  bottom=2.2cm
]{geometry}

\usepackage{amsmath}
\usepackage{amsfonts}
\usepackage{amsthm}
\usepackage{amssymb}
\usepackage{xcolor}
\usepackage{comment}
\usepackage{mathrsfs}
\usepackage{graphicx}
\usepackage{adjustbox}
\usepackage{caption}
\usepackage{tikz}
\usetikzlibrary{arrows.meta,calc,decorations.markings}

\definecolor{track}{HTML}{535F6A}
\definecolor{reference}{HTML}{76828D}
\definecolor{connecting}{HTML}{B74732}
\definecolor{retained}{HTML}{256D99}
\definecolor{chartborder}{HTML}{A1ABB3}
\usepackage{array,booktabs,longtable}
\usepackage{pgfplots}
\usepgfplotslibrary{fillbetween}
\pgfplotsset{compat=1.15}

\definecolor{gbBlue}{HTML}{2454A4}
\definecolor{gbOrange}{HTML}{C46222}
\definecolor{gbPurple}{HTML}{9852AC}
\definecolor{gbTeal}{HTML}{007C78}
\definecolor{gbInk}{HTML}{243344}
\definecolor{gbGray}{HTML}{AAB2BA}

\pgfmathdeclarefunction{gbchi}{1}{%
  \begingroup
  \pgfmathfloatparsenumber{#1}%
  \pgfmathfloattofixed{\pgfmathresult}%
  \let\gbt\pgfmathresult
  \ifdim\gbt pt>-.9pt
    \ifdim\gbt pt<.9pt
      \pgfmathparse{exp(-(\gbt)^2/(.81-(\gbt)^2))}%
    \else
      \pgfmathparse{0}%
    \fi
  \else
    \pgfmathparse{0}%
  \fi
  \pgfmathsmuggle\pgfmathresult\endgroup
}

\pgfmathdeclarefunction{gbv}{1}{%
  \pgfmathparse{
    2+.25*(#1-1.1)+.25*(#1-1.1)^2
  }}

\pgfmathdeclarefunction{gbpsi}{1}{%
  \pgfmathparse{
    gbchi(4*(#1-1.1))*(.2*(#1-1.1)-.1)
  }}

\pgfmathdeclarefunction{gbw}{1}{%
  \pgfmathparse{gbv(#1)+gbpsi(#1)}}

\pgfmathdeclarefunction{gbD}{1}{%
  \pgfmathparse{
    gbpsi(#1)+.055+.12*(#1-1.1)+.4*(#1-1.1)^2
  }}

\pgfmathdeclarefunction{gbV}{1}{%
  \pgfmathparse{
    gbchi(4*(#1-1.1))*
    (-.045+.32*(#1-1.1)-4*(#1-1.1)^2)
  }}

\pgfplotsset{
  gb axis/.style={
    width=.90\linewidth,
    scale only axis,
    axis x line*=bottom,
    axis y line=none,
    axis line style={gbGray},
    tick align=outside,
    tick style={gbGray},
    ytick=\empty,
    tick label style={font=\large,text=gbInk},
    xlabel={$x$},
    xlabel style={
      at={(axis description cs:1.025,0)},
      anchor=north,
      font=\large,
      text=gbInk
    },
    clip=false,
    samples=501,
    every axis plot/.append style={
      no marks,
      line join=round
    }
  }
}

\usepackage[
    colorlinks=true,
    linkcolor=blue,  
    citecolor=red 
]{hyperref}

\newtheorem{theorem}{Theorem}[section]
\newtheorem{conjecture}{Conjecture}[section]

\newtheorem{lemma}[theorem]{Lemma}
\newtheorem{definition}[theorem]{Definition}
\newtheorem{proposition}[theorem]{Proposition}
\newtheorem{remark}{Remark}

\def\dif{\mathop{}\hphantom{\mskip-\thinmuskip}\mathrm{d}}%
\let\daccent\d
\let\d\relax
\newcommand\d{\ifmmode\dif\else\expandafter\daccent\fi}

\begin{document}

\title{$C^2$-generic Aubry sets for twist maps}
\author{Jianxing Du, Xifeng Su and Philippe Thieullen}
\maketitle
\abstract{For a fixed exact conservative twist map of the cylinder with generating function $S$ and any cohomology class $\mathfrak{c}$, there exists an open and dense subset $\mathcal U_{\mathfrak{c}}\subset C^\infty(\mathbb T)$, with respect to the $C^2$ topology, such that, for every $V\in\mathcal U_{\mathfrak{c}}$, the Aubry set at cohomology class $\mathfrak{c}$ associated with the perturbed generating function $S_V(x,y)=S(x,y)-V(x)$ consists of a single hyperbolic periodic orbit. }

\tableofcontents

\section{Introduction}

Ma\~n\'e's conjecture is a central problem in the study of generic Lagrangian and Hamiltonian flows. For a smooth autonomous Tonelli Lagrangian and a cohomology class fixed in advance, Ma\~n\'e established generic uniqueness of the minimizing invariant measure under smooth potential perturbations \cite{Mane1996,Mane1997}. The conjecture asks whether this measure is generically supported on a periodic orbit or an equilibrium. Perturbing the potential is natural in classical mechanics, but the perturbation affects trajectories with different momenta at the same position, making it difficult to modify the dynamics only near the orbit we wish to make periodic \cite[p.~1729]{Contreras2011}. We must also ensure that the resulting periodic orbit still minimizes the action for the perturbed system \cite{FigalliRifford2015I}. The conjecture's Aubry-set formulation has a further significance in Hamilton--Jacobi theory. Weak K.A.M. solutions are determined by their values on the projected Aubry set \cite[Theorem~8.5.4]{Fathi2008WeakKAM}.

To compare the strong and weak formulations, let $M$ be a closed connected smooth manifold and fix a smooth Tonelli Lagrangian $L$ with complete Euler--Lagrange flow. We distinguish the autonomous case $L:TM\to\mathbb R$ from the time-periodic case $L:TM\times\mathbb T\to\mathbb R$, where $\mathbb T=\mathbb R/\mathbb Z$. The corresponding space of potential perturbations is
\[
\mathscr P=\begin{cases}
C^\infty(M),&\text{in the autonomous case},\\
C^\infty(M\times\mathbb T),&\text{in the time-periodic case}.
\end{cases}
\]
In the two conjectures below, residual subsets of $\mathscr P$ are taken with respect to the $C^\infty$ topology. For $\mathfrak{c}\in H^1(M,\mathbb R)$, a $\mathfrak{c}$-minimizing measure of $L+f$ is an invariant probability measure for its Euler-Lagrange flow that minimizes the action of $L+f-\theta_{\mathfrak{c}}$, where $\theta_{\mathfrak{c}}$ is a smooth closed one-form representing $\mathfrak{c}$. In the autonomous Hamiltonian case, hyperbolicity of a nonconstant periodic orbit is understood relative to its energy level, as in \cite[\S2.6]{Contreras2015Generic}; equivalently, the derivative of the Poincar\'e return map on a transverse section in that energy level has no eigenvalues of modulus one. An equilibrium is hyperbolic if the linearized Hamiltonian vector field has no eigenvalues with zero real part \cite[\S3.2]{Bernard2007Smooth}. In the time-periodic case, let $P$ denote the time-one map. A $q$-periodic point $z$ of $P$, with $q\in\mathbb N$, is hyperbolic if $D(P^q)(z)$ has no eigenvalues of modulus one.

\begin{conjecture}[Ma\~n\'e conjecture: prescribed cohomology class]\label{conjecture:mane-strong}
For every $L$ as above and every cohomology class $\mathfrak{c}\in H^1(M,\mathbb R)$ fixed in advance, there exists a residual subset
\[
\mathcal R_{\mathfrak{c}}(L)\subset\mathscr P
\]
such that, for every $f\in\mathcal R_{\mathfrak{c}}(L)$, the $\mathfrak{c}$-minimizing measure of $L+f$ is unique and supported on a single hyperbolic periodic orbit, or on a hyperbolic equilibrium in the autonomous case.
\end{conjecture}

In the autonomous case, this formulation combines Ma\~n\'e's periodicity conjecture with his generic hyperbolicity statement \cite[Theorem~III and the conjecture, p.~143]{Mane1997}: apply both to $L-\theta_{\mathfrak{c}}$ and intersect the corresponding residual sets. Ma\~n\'e also notes that his main results extend to time-periodic Lagrangians \cite[p.~141]{Mane1997}.

\begin{samepage}
\begin{conjecture}[Ma\~n\'e conjecture: an open and dense set of cohomology classes]\label{conjecture:mane-weak}
For every $L$ as above, there exists a residual subset $\mathcal R(L)\subset\mathscr P$ such that, for every $f\in\mathcal R(L)$, there exists an open and dense subset
\[
U(L,f)\subset H^1(M,\mathbb R)
\]
such that, for every $\mathfrak{c}\in U(L,f)$, the $\mathfrak{c}$-minimizing measure of $L+f$ is unique and supported on a single hyperbolic periodic orbit, or on a hyperbolic equilibrium in the autonomous case. Openness and density of $U(L,f)$ refer to the usual topology of $H^1(M,\mathbb R)$.
\end{conjecture}
\end{samepage}
Conjecture~\ref{conjecture:mane-strong} prescribes the cohomology class before the potential is chosen, whereas Conjecture~\ref{conjecture:mane-weak} allows the admissible set of cohomology classes to depend on the potential; this set need not contain a prescribed cohomology class such as $\mathfrak{c}=0$. If Conjecture~\ref{conjecture:mane-strong} holds, applying it to a countable dense family of cohomology classes and intersecting the corresponding residual sets gives generic potentials satisfying the conclusion on that family. In the time-periodic setting, Ma\~n\'e posed the weak formulation and noted that the cohomology classes with a unique minimizing measure supported on a hyperbolic periodic orbit form an open set for generic potentials \cite[Problem~IV, p.~1219]{Mane1995}. A further residual intersection therefore gives Conjecture~\ref{conjecture:mane-weak}.

In this paper we establish the discrete counterpart of Conjecture~\ref{conjecture:mane-strong} for exact conservative twist maps of the cylinder in the $C^2$ topology on configuration potentials.

We work on the cylinder $\mathbb A=\mathbb T\times\mathbb R$, where $\mathbb T=\mathbb R/\mathbb Z$, and fix a $C^1$ exact conservative twist diffeomorphism $F:\mathbb A\to\mathbb A$. Let $S\in C^2(\mathbb R^2)$ be a generating function for a lift $\widetilde F:\mathbb R^2\to\mathbb R^2$, so that
\[
\widetilde F(x,p)=(y,P)
\quad\Longleftrightarrow\quad
\begin{cases}
p=-D_1S(x,y),\\
P=D_2S(x,y).
\end{cases}
\]
The global twist assumption is specified in Section~\ref{subsection:twist-maps}. For each smooth potential $V\in C^\infty(\mathbb T)$, identified with its $1$-periodic lift to $\mathbb R$, let $F_V:\mathbb A\to\mathbb A$ denote the twist map generated by
\[
S_V(x,y)=S(x,y)-V(x).
\]
The perturbed generating equations $p=-D_1S(x,y)+V'(x)$ and $P=D_2S(x,y)$ give
\[
F_V=F\circ K_V,\qquad
K_V(x,p)=(x,p-V'(x)).
\]
Thus $C^2$ convergence of potentials implies $C^1$ convergence of the corresponding maps on compact subsets of the cylinder. Since the perturbation leaves the mixed derivative $D_{12}^2S:=D_2(D_1S)$ unchanged, it preserves the twist condition \cite{ArnaudMassettiSorrentino2023}.

\begin{theorem}\label{theorem:Mane}
Let $F:\mathbb T\times\mathbb R\to\mathbb T\times\mathbb R$ be a $C^1$ exact conservative twist diffeomorphism with generating function $S\in C^2(\mathbb R^2)$. For every cohomology class $\mathfrak{c}\in\mathbb R$ fixed in advance, there exists a subset
\[
\mathcal U_{\mathfrak{c}}(S)\subset C^\infty(\mathbb T)
\]
that is open and dense for the $C^2$ topology and such that, for every $V\in\mathcal U_{\mathfrak{c}}(S)$, the entire Aubry set at cohomology class $\mathfrak{c}$ associated with $S_V=S-V$ consists of a single hyperbolic periodic orbit of $F_V$.
\end{theorem}

By Moser's suspension theorem \cite{Moser1986}, a smooth exact conservative twist map of the cylinder can be realized as the time-one map of a time-periodic Tonelli Lagrangian system on the circle, so its iterates correspond to observing the flow at integer times. When $S$ and $V$ are smooth, the theorem gives suspending Lagrangians $L_V(x,v,t)$ for the maps generated by $S(x,y)-V(x)$, but does not ensure that they can be chosen as $L_V(x,v,t)=L_0(x,v,t)+f_V(x,t)$ with $L_0$ fixed independently of $V$ and $f_V$ independent of the velocity $v$. These are therefore distinct perturbation problems, and Moser's suspension theorem alone does not establish their equivalence.

Essential invariant circles with irrational rotation numbers provide a basic source of nonperiodic minimizing dynamics. Herman proved that circles with rotation numbers of bounded type (i.e., with bounded continued-fraction coefficients) persist under sufficiently small $C^3$ perturbations of integrable exact conservative twist maps \cite[Chapter~V, Corollary~7.10]{Herman1986}. He also constructed arbitrarily small $C^{3-\varepsilon}$ perturbations of an integrable exact conservative twist map that destroy invariant circles with a prescribed irrational rotation number \cite[Chapter~II, Theorem~4.9]{Herman1983}. Destroying such a circle does not by itself establish periodicity of the minimizing dynamics.

Le Calvez \cite[Theorem~1 and Corollary~1]{LeCalvez1988} studied hyperbolicity for $C^1$ exact conservative twist maps $f$ of the cylinder. His hypotheses are that, at every periodic point $z$ of least period $q$, no eigenvalue of $Df^q(z)$ is a root of unity, and that every intersection between stable and unstable manifolds of hyperbolic periodic orbits is transverse. These nonresonance and transversality conditions hold on a residual subset of the space of $C^k$ exact conservative twist maps, endowed with the $C^k$ topology, for each $k\in\{1,2,\ldots\}\cup\{\infty\}$; see also \cite[Corollary~1.8 and \S6B]{Arnaud2024Denjoy}. For every map satisfying these conditions, there is an open and dense set $U_f\subset\mathbb R$ such that every compact ordered invariant set with rotation number in $U_f$ is hyperbolic; in particular, this applies to every Aubry-Mather set with such a rotation number \cite[Proposition~4.12]{Arnaud2016Hyperbolicity}. More precisely, each rational number $\rho_0$ has an open neighborhood $I$ such that all compact ordered invariant sets with rotation number in $I\setminus\{\rho_0\}$ are hyperbolic; see also \cite[Chapter~I, pp.~33--34]{LeCalvez1991}.

Arnaud \cite[Theorem~1.7 and Corollary~1.8]{Arnaud2024Denjoy} further described these minimizing dynamics in terms of horseshoes. For each $k\in\{1,2,\ldots\}\cup\{\infty\}$, there is a dense $G_\delta$ subset $\mathcal G_k$ of the space of $C^k$ exact conservative twist maps, endowed with the $C^k$ topology, such that every $f\in\mathcal G_k$ admits an open and dense set $U(f)\subset\mathbb R$ for which every minimizing Aubry-Mather set with rotation number in $U(f)$ is uniformly hyperbolic and contained in a hyperbolic horseshoe $\mathcal H$ for some iterate $f^N$. Here $\mathcal H$ is invariant under $f^N$, and $f^N|_{\mathcal H}$ is topologically conjugate to a nontrivial transitive subshift of finite type. Every point of these horseshoes has an orbit without conjugate points, hence a locally minimizing orbit. The result includes aperiodic minimizing Cantor sets with irrational rotation numbers and therefore does not establish periodicity at a prescribed cohomology class.

Herman \cite[\S6.2, Questions~2--3]{Herman1998} raised questions about generic hyperbolicity of minimizing dynamics and approximation of ergodic minimizing measures by periodic-orbit measures of the same flow on the same energy surface. Following the formulation of Contreras, Figalli, and Rifford \cite{Contreras2015Generic}, the hyperbolicity problem can be stated as follows: is the Aubry set generically hyperbolic? For a cohomology class fixed in advance, the question is whether the corresponding Aubry set is hyperbolic for generic potential perturbations. Le Calvez's result concerns an open and dense set of rotation numbers depending on the twist map and does not directly give this conclusion at a prescribed cohomology class. Its genericity statement concerns perturbations in the space of twist maps; it does not by itself establish genericity within the family generated by $S(x,y)-V(x)$, with $S$ fixed and only the configuration potential $V$ varying.

A conditional generic hyperbolicity result in arbitrary dimension was proved by Contreras and Iturriaga \cite[Theorem~D]{ContrerasIturriaga1999}. For a fixed $C^4$ autonomous Tonelli Lagrangian $L$ on a closed connected manifold $M$ and a prescribed cohomology class $\mathfrak{c}$, applying their theorem to $L-\theta_{\mathfrak{c}}$ gives a residual set of potentials $f\in C^\infty(M)$, in the $C^\infty$ topology, for which the $\mathfrak{c}$-minimizing measure of $L+f$ is unique. If its support is a periodic orbit or an equilibrium, that orbit or equilibrium is hyperbolic. In the periodic-orbit case, the stable and unstable manifolds also intersect transversely within the energy level.

Contreras, Figalli, and Rifford answered the hyperbolicity question for autonomous Tonelli Hamiltonians on a closed surface $M$ in the $C^2$ topology on potentials \cite[Theorem~1.1]{Contreras2015Generic}. For a fixed Hamiltonian $H$ of class $C^2$ and each prescribed cohomology class $\mathfrak{c}$, their theorem yields an open and dense subset $\mathcal V_{\mathfrak{c}}\subset C^2(M)$ such that the entire $\mathfrak{c}$-Aubry set of $H+V$ is hyperbolic in its energy level for every $V\in\mathcal V_{\mathfrak{c}}$.

They also proved that an arbitrarily small $C^2$ potential perturbation can produce a hyperbolic periodic orbit meeting any prescribed neighborhood of the $\mathfrak{c}$-Aubry set of $H$ \cite[Theorem~1.2]{Contreras2015Generic}. Moreover, there is a residual subset $\mathcal G_{\mathfrak{c}}\subset C^2(M)$ in the $C^2$ topology such that, for every $V\in\mathcal G_{\mathfrak{c}}$, the Hamiltonian $H+V$ has a unique $\mathfrak{c}$-minimizing measure, which is a weak limit of invariant measures on hyperbolic periodic orbits of the same Hamiltonian, with Hausdorff convergence of their supports \cite[Theorem~1.3]{Contreras2015Generic}. Here equilibria are included as constant orbits, and the approximating periodic orbits are not required to be minimizing.

Periodic approximation leaves open the problem of making the minimizing dynamics itself periodic. Figalli and Rifford's Aubry closing lemmas \cite{FigalliRifford2015I,FigalliRifford2015II} address this problem by producing potential perturbations for which the entire Aubry set is a single periodic orbit or an equilibrium. More precisely, suppose that an autonomous Tonelli Hamiltonian $H\in C^k$ admits a global critical subsolution that is $C^{k+1}$ on an open neighborhood of the positive orbit of a recurrent point of the projected Aubry set. On surfaces, $k\ge2$ suffices and the perturbing potential can be chosen in $C^k$ \cite[Theorem~2.4]{FigalliRifford2015I}; for $\dim M\ge3$, they require $k\ge4$ and obtain a potential in $C^{k-1}$ \cite[Theorem~1.1]{FigalliRifford2015II}. In both cases, the potential can be arbitrarily small in the $C^2$ topology. Without the additional regularity assumption on the critical subsolution, they established the corresponding density result in the $C^1$ topology for $H\in C^k$ with $k\ge4$ \cite[Theorem~1.2]{FigalliRifford2015II}.

These conditional closing results make the regularity of critical subsolutions directly relevant to the periodicity problem. For autonomous Tonelli Hamiltonians on closed manifolds, Fathi and Siconolfi proved the existence of $C^1$ critical subsolutions that are strict outside the projected Aubry set \cite[Theorem~1.3]{FathiSiconolfi2004}. Bernard strengthened this result to $C^{1,1}$ regularity \cite{Bernard2007C11}. When the Hamiltonian is smooth and its entire Aubry set is a finite union of hyperbolic periodic orbits and hyperbolic equilibria, he proved that such critical subsolutions can be chosen smooth \cite{Bernard2007Smooth}. The general $C^{1,1}$ existence theorem does not supply the additional local regularity required for $C^2$ closing.

In discrete weak K.A.M. theory, Bernard and Zavidovique \cite[Theorem~1.4]{BernardZavidovique2013} proved that, under their semiconcavity hypothesis for the discrete Lax--Oleinik operators, whenever continuous critical subsolutions exist, one can be chosen locally $C^{1,1}$ and smooth outside the projected Aubry set. Our proof uses discrete Lax--Oleinik regularization to obtain  critical sub-actions that are $C^{1,1}$ near a finite segment of a calibrated orbit and still calibrate that orbit.

In the preprint \cite[Corollary~D]{contreras2024proofc2manesconjecture}, Contreras announced a proof of the $C^2$ Ma\~n\'e conjecture for autonomous Tonelli Lagrangians on a closed surface $M$. For each fixed $L\in C^2(TM)$ and prescribed cohomology class $\mathfrak{c}$, there is a $C^2$-open and dense set of potentials $f\in C^2(M)$ for which the entire $\mathfrak{c}$-Ma\~n\'e set of $L+f$ consists of a single hyperbolic periodic orbit or a hyperbolic equilibrium and coincides with the $\mathfrak{c}$-Aubry set.

The proof of Theorem~\ref{theorem:Mane} is given for $\mathfrak{c}=0$, and the unindexed Aubry set always refers to this cohomology class. The result for any prescribed cohomology class $\mathfrak{c}\in\mathbb R$ follows by applying the statement for the zero cohomology class to
\[
S_{\mathfrak{c}}(x,y)=S(x,y)-\mathfrak{c}(y-x).
\]
The open and dense set $\mathcal U_{\mathfrak{c}}(S)$ may depend on $\mathfrak{c}$. Thus Theorem~\ref{theorem:Mane} has the same order of choices as  Conjecture \ref{conjecture:mane-strong}, while giving a conclusion about the entire Aubry set and an open and dense set of potentials in the $C^2$ topology.


To organize the proof and compare the roles of dimension and regularity, we also consider symplectic twist maps $F$ on $\mathbb A^d:=\mathbb T^d\times\mathbb R^d$, with generating functions $S\in C^2(\mathbb R^{2d})$, for $d\geq1$. Let $\mathcal A\subset\mathbb A^d$ be the Aubry set associated with $S$, and let $\mathcal A_V\subset\mathbb A^d$ be the Aubry set associated with $S-V$ for $V\in C^\infty(\mathbb T^d)$.

For each $d\geq 1$ and each generating function $S\in C^2(\mathbb R^{2d})$, define the following sets of potentials:\begin{align*} H^{d}(S)&:= \bigl\{ V \in C^\infty(\mathbb{T}^d) : \mathcal{A}_V \text{ is hyperbolic} \bigr\}, \\[1mm]
M^{d}(S) &:= \bigl\{ V \in C^\infty(\mathbb{T}^d) :
\mathcal{A}_V \text{ is a minimal invariant set} \bigr\}, \\[1mm] 
P^{d}(S) &:= \bigl\{ V \in C^\infty(\mathbb{T}^d) : \mathcal{A}_V \text{ is a single periodic orbit} \bigr\}, \\[1mm]
Q^{d}(S) &:= \bigl\{ V \in C^\infty(\mathbb{T}^d) : \mathcal{A}_V \text{ contains a periodic orbit} \bigr\}, \\[1mm]
HM^{d}(S) &:= H^{d}(S) \cap M^{d}(S), \\[1mm] HP^{d}(S) &:= H^{d}(S) \cap P^{d}(S).\end{align*} 
 Here, minimality means that every orbit in $\mathcal{A}_{V}$
is dense in $\mathcal{A}_{V}$. For convenience, we will omit \((S)\) from the notation.
The definitions immediately imply $P^{d}\subset Q^{d}$, $P^{d} \subset M^{d}$ and $HP^{d}\subset HM^{d}$.

\begin{theorem}\label{theorem:OpenAndDense}
	 $HP^1$ is open and dense in $C^\infty(\mathbb{T})$ for the $C^2$ topology.
\end{theorem}

Theorem~\ref{theorem:Mane} follows from Theorem~\ref{theorem:OpenAndDense} by applying it to $S_{\mathfrak{c}}(x,y)=S(x,y)-\mathfrak{c}(y-x)$. Unless otherwise specified, closures and interiors are taken in $C^\infty(\mathbb T^d)$ equipped with the $C^2$ topology. To prove Theorem~\ref{theorem:OpenAndDense}, we establish the following four density statements:
\begin{enumerate}
	\item [(A)] $C^\infty(\mathbb{T})\subset \overline{M^1}$,
	\item [(B)] $M^1\subset\overline{Q^1}$,
	\item [(C)] $Q^1\subset \overline{P^1}$,
	\item [(D)] $P^1\subset \overline{HP^1}$,
\end{enumerate}
and the following two openness statements:
\begin{enumerate}
	\item [(E)] $HP^1\subset \operatorname{Int} H^1$,
	\item [(F)] $HP^1\subset \operatorname{Int} P^1$.
\end{enumerate}
It follows immediately from (A)-(D) that \(C^\infty(\mathbb{T})=\overline{HP^1}\), while (E)-(F) imply that
\[
HP^1\subset \operatorname{Int}H^1\cap\operatorname{Int}P^1=\operatorname{Int}HP^1.
\]
The main difficulty is (B), which we divide into two cases:

\begin{enumerate}
	\item [(B1)] $M^1\setminus H^1\subset\overline{Q^1}$,
	\item [(B2)] $HM^1\subset \overline{Q^1}$.
\end{enumerate}
Our proof of (B1) adapts the strategy of Contreras, Figalli, and Rifford \cite[\S3.3]{Contreras2015Generic}, with a different order of construction:
\begin{itemize}
\item They first construct a potential perturbation and a closed orbit with zero total action, then build a global subsolution candidate. They subsequently modify the potential so that this candidate becomes a critical subsolution calibrating the orbit, while preserving the orbit and its zero total action.
\item For the chosen periodic configuration, we first construct a candidate critical sub-action $w$ and then choose the potential $V$ so that $w$ is a global  critical sub-action for $S_V$ and calibrates that configuration.
\end{itemize}
Our proof of (B2) follows a different strategy from that of \cite{contreras2024proofc2manesconjecture}. Using a local coboundary identity, we construct arbitrarily small $C^2$ potential perturbations that realize a change of cohomology class near the Aubry set. The differentiability of Mather's $\beta$-function at irrational rotation numbers allows us to choose these perturbations so that the rotation number becomes rational. Aubry-Mather theory then guarantees the existence of a minimizing periodic orbit in the perturbed Aubry set.

The closing arguments (B1) and (B2) are specific to the cylinder. The remaining steps hold for symplectic twist maps in every dimension. More precisely, we prove the following statements, with $d\geq1$ in (A$^\prime$), (C$^\prime$), (D$^\prime$), (E$^\prime$), and (F$^\prime$):
\begin{enumerate}
\item [(B1)] $M^1\setminus H^1\subset\overline{Q^1}$ \quad ($C^2$ closure);
\item [(B2$^\prime$)] $HM^1\subset\overline{Q^1}$ \quad ($C^\infty$ closure);
\item [(A$^\prime$)] $C^\infty(\mathbb T^d)\subset\overline{M^d}$ \quad ($C^\infty$ closure);
\item [(C$^\prime$)] $Q^d\subset\overline{P^d}$ \quad ($C^\infty$ closure);
\item [(D$^\prime$)] $P^d\subset\overline{HP^d}$ \quad ($C^\infty$ closure);
\item [(E$^\prime$)] $HP^d\subset\operatorname{Int}H^d$ \quad ($C^2$ interior);
\item [(F$^\prime$)] $HP^d\subset\operatorname{Int}P^d$ \quad ($C^2$ interior).
\end{enumerate}

Section~2 collects the discrete weak K.A.M. theory, Green bundles, and auxiliary lemmas used in the proofs. Sections~3--9 prove (B1), (B2$^\prime$), (A$^\prime$), (C$^\prime$), (D$^\prime$), (E$^\prime$), and (F$^\prime$), respectively. With Section~2 as a common foundation, these proofs can be read independently; readers familiar with the background may consult the auxiliary lemmas as needed.

We end this section by introducing several notational conventions. We write
$\mathbb T^d=\mathbb R^d/\mathbb Z^d$ and
$\mathbb A^d=\mathbb T^d\times\mathbb R^d$.
The canonical projection from $\mathbb R^d$ onto
$\mathbb T^d$ is denoted by $\operatorname{pr}$, and
$\pi_i:X_1\times X_2\to X_i$ denotes the projection
onto the $i$-th coordinate for $i\in\{1,2\}$.
When $d=1$, we write $\mathbb T$ and $\mathbb A$.
The symbols $\langle\cdot,\cdot\rangle$ and $\|\cdot\|$
denote the Euclidean inner product and norm, respectively.
We equip $\mathbb T^d$ with the induced quotient distance.
We identify functions on $\mathbb T^d$ with their
$\mathbb Z^d$-periodic lifts to $\mathbb R^d$ whenever
no confusion can arise.
For $S\in C^2(\mathbb R^d\times\mathbb R^d)$,
$D_iS$ denotes the gradient in the $i$th variable and
$D_{ij}S$ the corresponding Hessian block; explicitly,
with $z_1=x$ and $z_2=y$,
\[
(D_{ij}S)_{k\ell}
=
\frac{\partial^2 S}
{\partial (z_i)_k\,\partial (z_j)_\ell},
\qquad i,j\in\{1,2\},\quad 1\le k,\ell\le d.
\]
Thus $D_{ji}S=(D_{ij}S)^T$.
When $d=1$, these derivatives are scalar-valued.
For a convex function $f$, $\partial f$ denotes its
convex subdifferential. For an open set $U\subset\mathbb R^d$, we denote by
$C^{1,1}(U)$ the space of continuously differentiable
functions whose first derivatives are Lipschitz on $U$.
The notation $C^{1,1}_{\mathrm{loc}}(U)$ means that
the first derivatives are locally Lipschitz, or equivalently,
Lipschitz on every compact subset of $U$, with a constant
that may depend on the compact subset.

In the abstract and introduction, $\mathfrak{c}$ denotes a cohomology class. We write $c(S)$ for the Ma\~n\'e critical value of $S$ at zero cohomology, abbreviated to $c$ when $S$ is fixed. Its relation to Mather's $\alpha$-function is
\[
c(S_{\mathfrak{c}})=\alpha_S(\mathfrak{c}),
\qquad
S_{\mathfrak{c}}(x,y):=S(x,y)-\langle\mathfrak{c},y-x\rangle.
\]
In particular, $c(S)=\alpha_S(0)$.

\section{Preliminaries}

\subsection{Circle homeomorphisms}
 Let $f:\mathbb T\rightarrow\mathbb T$ be an orientation-perserving homeomorphism. We can lift $f$ to an increasing homeomorphism $\widetilde{f}:\mathbb R\rightarrow\mathbb R$ such that $\operatorname{pr}\circ \widetilde{f}=f\circ \operatorname{pr}$. Any two lifts differ by an integer translation. We donote the rotation number of $f$ and $\widetilde{f}$ by $\rho(f)\in\mathbb{T}$ and $\rho(\widetilde{f})\in\mathbb{R}$ respectively.

\begin{lemma}\cite[Page 352]{katok2002first}\label{lemma:ExtensionCircle}
Let $K\subset\mathbb{T}$ be a nonempty
closed set, and let $T:K\to K$ be a homeomorphism preserving
the cyclic order.
Then $T$ extends to an orientation-preserving circle
homeomorphism $f:\mathbb{T}\to\mathbb{T}$.
The extension can be chosen to be affine on each connected
component of $\mathbb{T}\setminus K$, in lifted coordinates.
Moreover, all orientation-preserving circle homeomorphisms
extending $T$ have the same rotation number. Thus
\[
\rho(T):=\rho(f)\in\mathbb{T}
\]
is well defined.
\end{lemma}

\begin{lemma}\label{lemma:RationalRotationNumber}
	Let \(f:\mathbb T\to\mathbb T\) be an orientation-preserving homeomorphism, and let \(K\subset\mathbb T\) be a nonempty compact invariant set such that \(f|_K\) is minimal. Let \(\widetilde{f}:\mathbb R\to\mathbb R\) be a lift of \(f\), satisfying
\[\widetilde{f}(x+1)=\widetilde{f}(x)+1.\]
If \[ \rho(\widetilde{f})=\frac pq,\qquad p\in\mathbb Z,\quad q\ge1,\quad \gcd(p,q)=1, \]
then \(K\) consists of a single periodic orbit of least period \(q\).
\end{lemma}

\begin{proof}

Write \(\widetilde K=\operatorname{pr}^{-1}(K)\), where \(\operatorname{pr} :\mathbb R\to\mathbb T^1\) is the canonical projection, and define
\[
D(x)=\widetilde{f}^q(x)-x-p.
\]
The function \(D\) is continuous and \(1\)-periodic.

We first show that \(D\) vanishes at some point of \(\widetilde K\). Suppose otherwise. Since \(\widetilde{f}\) is strictly increasing and commutes with integer translations, \[ \begin{aligned} 
D(\widetilde{f}(x))
&=\widetilde{f}^{q+1}(x)-\widetilde{f}(x)-p\\
&=\widetilde{f}(\widetilde{f}^q(x))-\widetilde{f}(x+p).
\end{aligned} \]
Thus \(D(\widetilde{f}(x))\) has the same sign as \(D(x)\). It follows that \[ K_+=\{\operatorname{pr}(x)\in K:D(x)>0\}, \qquad K_-=\{\operatorname{pr}(x)\in K:D(x)<0\} \] are disjoint invariant subsets, both open and closed in \(K\), whose union is \(K\). By minimality, one of them equals \(K\).
If \(K_+=K\), compactness gives \(\delta>0\) such that \[ \widetilde{f}^q(x)-x\ge p+\delta \qquad\text{for every }x\in\widetilde K. \] Applying this inequality successively along the orbit yields \[ \widetilde{f}^{nq}(x)-x\ge n(p+\delta). \] Consequently, \[ \rho(\widetilde{f}) =\lim_{n\to\infty}\frac{\widetilde{f}^{nq}(x)-x}{nq} \ge\frac{p+\delta}{q} >\frac pq, \] a contradiction. The case \(K_-=K\) similarly gives \(\rho(\widetilde{f})<p/q\).
 
 Therefore there exists \(x_0\in\widetilde K\) such that \[\widetilde{f}^q(x_0)=x_0+p.\] Hence \(\operatorname{pr} (x_0)\) is periodic. So minimality implies \[K=\{\operatorname{pr} (x_0),f(\operatorname{pr} (x_0)),\ldots,f^{q-1}(\operatorname{pr} (x_0))\},\]
 and $\gcd(p,q)=1$ shows that $q$ is the least period.\end{proof}

\begin{lemma}\label{lemma:MinimalExpansive}
 	Let \(f:\mathbb T\to\mathbb T\) be an orientation-preserving homeomorphism, and let \(K\subset\mathbb T\) be a nonempty compact invariant set. Assume that \(f|_K\) is minimal and expansive: there exists \(\varepsilon_0>0\) such that, for \(x,y\in K\),
\[d(f^n(x),f^n(y))<\varepsilon_0\quad\text{for every }n\in\mathbb Z\quad\Longrightarrow\quad x=y.
\]
Then \(K\subsetneq\mathbb T.\)
 \end{lemma}

\begin{proof}
	Suppose that \(K=\mathbb T\). Then \(f\) is a minimal orientation-preserving circle homeomorphism. By Poincar\'e's theorem, there exist an irrational number \(\rho\) and a homeomorphism \(h:\mathbb T\to\mathbb T\) such that
\[ h\circ f=R_\rho\circ h, \qquad R_\rho(t)=t+\rho\pmod1. \]
This is a contradiction since the expansivity is invariant under topological conjugacy on compact metric spaces but the irrational rotation is not expansive. 
\end{proof}

\subsection{Twist maps}\label{subsection:twist-maps}

We begin with the definition of symplectic twist maps.

\begin{definition}\label{definition:TwistMap}
A symplectic twist map is a $C^1$-diffeomorphism $F:\mathbb{A}^d\rightarrow \mathbb{A}^d$ such that \begin{enumerate}
  \item [(i)] $F$ is isotopic to the identity map;
		\item [(ii)] $F$ is exact symplectic: by denoting $F(x,p)=(y(x,p),p^\prime(x,p))$ the $1$-form $p^\prime\d y-p\d x$ is exact;
		\item [(iii)] $F$ is positively twist: if $\widetilde{F}:\mathbb{R}^{2d}\rightarrow\mathbb{R}^{2d}$, denoted by $\widetilde{F}(\widetilde{x}, p)=(\widetilde{y}, p')$, is a lift of $F$, then for all $\widetilde{x}\in\mathbb{R}^d$, the map $p\mapsto \widetilde{y}(\widetilde{x},p)$ is a $C^1$-diffeomorphism of $\mathbb{R}^d$ and $$\bigl\langle\frac{\partial \widetilde{y}}{\partial p}(\widetilde x_0, p_0)\xi, \xi\bigr\rangle>0, \quad \forall \xi\ne0, (\widetilde x_0, p_0)\in \mathbb{R}^{2d}.$$
	\end{enumerate}
\end{definition}

\begin{definition}\label{definition:GeneratingFunction}
  A \emph{generating function} of the lift $\widetilde{F}:\mathbb{R}^{2d}\rightarrow\mathbb R^{2d}$ is a $C^2$ function $S:\mathbb{R}^{2d}\rightarrow\mathbb{R}$ such that \begin{enumerate}
    \item [(i)] $S$ is diagonal-periodic:\begin{align*}
      \forall (x,y)\in\mathbb{R}^{2d},m\in\mathbb{Z}^d \quad S(x+m,y+m)=S(x,y);
    \end{align*}
    \item [(ii)] for all $(x,p), (y,p')\in\mathbb{R}^{2d}$,  we have the following equivalence\begin{align*}
      \widetilde{F}(x,p)=(y,p')\quad \Longleftrightarrow\quad \begin{cases}
        p=-D_1S(x,y)\\ 
        p'=D_2S(x,y)
      \end{cases}.
    \end{align*}
    \item [(iii)]  for all $x\in\mathbb{R}^d$, the map $y\mapsto -D_1S(x,y)$ is a $C^1$-diffeomorphism of $\mathbb{R}^d$ and $$\bigl\langle -D_{12}S(x_0,y_0)\xi, \xi\bigr\rangle >0, \quad \forall \xi\ne0, (x_0, y_0)\in \mathbb{R}^{2d}.$$
      \end{enumerate}
\end{definition}

\begin{remark}\label{remark:LegendreTransform}
\begin{enumerate}
	\item [(i)] For any lift $\widetilde{F}$ of a symplectic twist map  $F$ , there exists a unique generating function $S$, up to addition by a constant, that satisfies Definition \ref{definition:GeneratingFunction}. Conversely, given a function $S$ satisfying the three items in Definition \ref{definition:GeneratingFunction}, the associated function $\widetilde{F}$ is a lift of a symplectic twist map. See \cite[Appendix 1]{MacKey89}. 
	\item [(ii)] Let  $S\in C^2(\mathbb{R}^{2d})$ be a generating function. The $C^1$-diffeomorphism \begin{align*}
		\mathcal{L}:\mathbb{R}^d\times \mathbb{R}^d&\longrightarrow\mathbb{R}^d\times \mathbb{R}^d\\ 
		(x,y)&\mapsto(x,-D_1S(x,y)) 
	\end{align*} is called the  Legendre transform.
	\end{enumerate}
\end{remark}

\begin{lemma}\label{prop:ScHypothesis}
  Let  $S\in C^2(\mathbb{R}^{2d})$ be a generating function. Then $S$ is uniformly superlinear:  \begin{align*}
    \lim_{|x-y|\rightarrow+\infty} \frac{S(x,y)}{|x-y|}=+\infty.
  \end{align*}
  \end{lemma}
  
  \begin{proof}
For each fixed $x$, the assumed positivity implies that,
for $y\neq z$,
\[
\begin{aligned}
&\bigl\langle -D_1S(x,y)+D_1S(x,z),y-z\bigr\rangle\\
&\qquad =
\int_0^1
\bigl\langle
-D^2_{12}S\bigl(x,z+t(y-z)\bigr)(y-z),y-z
\bigr\rangle\,dt
>0.
\end{aligned}
\]
Fix $p\in\mathbb{R}^d$. It follows from the periodicity that  $x\mapsto \pi_1\circ F(x,p)-x$ is continuous and periodic. Consequently,
\[
R_p:=\sup_{x\in\mathbb{R}^d}|\pi_1\circ F(x,p)-x|<\infty.
\]

For fixed $y\in\mathbb{R}^d$, define
\[
\Phi_{y,p}(x):=S(x,y)-p\cdot(y-x).
\]
We claim that
\[
\Phi_{y,p}(x)
\geq
\min_{|z-y|\leq R_p}\Phi_{y,p}(z)
\qquad
\text{for every }x\in\mathbb{R}^d.
\]

To prove this, let $L>R_p$ and minimize $\Phi_{y,p}$ on the
closed ball $\overline{B}(y,L)$.
At a boundary point $x$, consider the direction
\[
h:=y-\pi_1\circ F(x,p).
\]
Since $|x-y|=L$, we have
\[
\begin{aligned}
(x-y)\cdot h
&=-(x-y)^2-(x-y)\cdot\bigl(\pi_1\circ F(x,p)-x\bigr)\\
&\leq -L^2+LR_p<0.
\end{aligned}
\]
Hence $h$ points strictly into the ball.
Also, $y\neq \pi_1\circ F(x,p)$, since otherwise
$h=0$.
Therefore,
\[
\begin{aligned}
D\Phi_{y,p}(x)\cdot h
&=\bigl(p+D_1S(x,y)\bigr)\cdot\bigl(y-\pi_1\circ F(x,p)\bigr)\\
&=-\bigl(-D_1S(x,y)+D_1S(x,\pi_1\circ F(x,p))\bigr)
   \cdot\bigl(y-\pi_1\circ F(x,p)\bigr)
<0.
\end{aligned}
\]
Thus every boundary point admits a direction that both enters
the ball and strictly decreases $\Phi_{y,p}$.
No minimum can therefore occur on the boundary.

Any minimizer $z$ lies in the interior and satisfies
\[
D\Phi_{y,p}(z)=0.
\]
It follows that
\[
-D_1S(z,y)=p,
\]
and hence, by uniqueness,
\[
y=\pi_1\circ F(z,p).
\]
In particular,
\[
|z-y|\leq R_p.
\]
Given any $x\in\mathbb{R}^d$, choosing
$L>\max\{R_p,|x-y|\}$ proves the claim.

Now define
\[
m_p:=
\min_{\substack{y\in[0,1]^d\\ |x-y|\leq R_c}}
\bigl(S(x,y)-p\cdot(y-x)\bigr).
\]
The set over which this minimum is taken is compact, so
$m_p$ is finite. Diagonal periodicity and the preceding claim
then imply
\[
S(x,y)-p\cdot(y-x)\geq m_p
\qquad
\text{for all }x,y\in\mathbb{R}^d.
\]
Thus, for every $p\in\mathbb{R}^d$,
\[
S(x,y)\geq p\cdot(y-x)+m_p.
\]

Finally, let $A>0$ and consider the finite set
\[
E_A:=\{\pm A\sqrt{n}\,e_i:1\leq i\leq d\},
\]
where $e_1,\ldots,e_d$ are the standard basis vectors.
Set
\[
C_A:=\max\left\{0,\max_{p\in E_A}(-m_p)\right\}.
\]
Applying the preceding inequality to each $c\in E_A$ gives
\[
\begin{aligned}
S(x,y)
&\geq \max_{p\in E_A}p\cdot(y-x)-C_A\\
&=A\sqrt{d}\,\|y-x\|_\infty-C_A\\
&\geq A\|y-x\|-C_A.
\end{aligned}
\]
Since $A>0$ is arbitrary, this proves uniform superlinearity.
\end{proof}

Suppose that \(\widetilde F\) admits a \(C^2\) generating function \(S=S(x,y)\). The map \(\widetilde F:(x,p)\mapsto(y,p')\) is implicitly determined by the generating equations:
\begin{equation}\label{eq:GeneratingEquationsOriginal}
	p=-D_1S(x,y),\qquad p'=D_2S(x,y).
\end{equation}
For any $V\in C^2(\mathbb T^d)$, if $S(x,y)$ is a generating function, then $S_V(x,y):=S(x,y)-V(x)$  also satisfies the three items in Definition~\ref{definition:GeneratingFunction}, so is still a generating function. Then the twist map $F_V$ and its lift $\widetilde{F_V}$ is implicitly determined by the generating equations:
\begin{equation}\label{eq:GeneratingEquations}
	p=-D_1S(x,y)+DV(x),\qquad p'=D_2S(x,y).
\end{equation}
Therefore,
\[
F_V=F\circ K_V,\qquad
K_V(x,p)=(x,p-DV(x)).
\]
Thus $C^2$ control of the potential gives $C^1$ control of the map on compact subsets of the cylinder.


\subsection{Discrete weak K.A.M. theory}\label{subsection:weaK.A.M.}
 Although discrete weak K.A.M. theory can be developed under low regularity assumptions and even without a twist condition  \cite{garibaldi2011minimizing, zavidovique2025discrete}, our purpose here is to apply this theory to the study of twist maps. We therefore assume throughout that $S$ is a $C^2$ generating function associated with the symplectic twist map $F:\mathbb{A}^d\rightarrow\mathbb{A}^d$. 
\begin{theorem}[Discrete Weak K.A.M. Theorem]\label{theorem:DWKT} There exists a unique constant $c\in\mathbb R$ such that the equation $$u(y)=\inf_{x \in \mathbb{R}^d} \big\{ u(x) + S (x, y) +c\big\}, \quad \forall y\in\mathbb{R}^d$$ admits at least one solution $u\in C^0(\mathbb{T}^d)$.
\end{theorem}

Such functions $u:\mathbb{T}^d\rightarrow\mathbb{R}$ are called discrete weak K.A.M solutions. The constant $c$ is called the Ma\~n\'e critical value.
We recall the discrete backward Lax-Oleinik operator and  discrete forward Lax-Oleinik operator:

 \begin{definition}\label{definition:LaxOleinik}
The discrete backward and forward Lax--Oleinik operators
$T_-,T_+:C^0(\mathbb T^d)\to C^0(\mathbb T^d)$ are defined by
\begin{align*}
T_-[u](y)
&:=\inf_{x\in\mathbb R^d}
\{u(x)+S(x,y)+c\},\\
T_+[u](x)
&:=\sup_{y\in\mathbb R^d}
\{u(y)-S(x,y)-c\}.
\end{align*}
For each integer $r\geq1$, define the finite-time action
\[
A_r(x,y)
:=
\min_{\substack{w_0,\ldots,w_r\in\mathbb R^d\\
                 w_0=x,\;w_r=y}}
\left\{
\sum_{j=0}^{r-1}S(w_j,w_{j+1})+rc
\right\}.
\]
The iterates of the Lax--Oleinik operators satisfy
\begin{align*}
T_-^r[u](y)
&=\min_{x\in\mathbb R^d}\{u(x)+A_r(x,y)\}\\
&=\min_{\substack{w_0,\ldots,w_r\in\mathbb R^d\\w_r=y}}
\left\{
u(w_0)+\sum_{j=0}^{r-1}S(w_j,w_{j+1})+rc
\right\},\\[2mm]
T_+^r[u](x)
&=\max_{y\in\mathbb R^d}\{u(y)-A_r(x,y)\}.
\end{align*}
\end{definition}

Therefore a weak K.A.M. solution is a fixed point of the operator $T_-$. 

\begin{lemma}
\label{lemma:ContinuityCoercivityAr}
For every integer $r\geq1$, the minimum defining
$A_r$ is attained, and
$A_r\in C^0(\mathbb R^{2d})$ is diagonally periodic
and uniformly superlinear. 
\end{lemma}

\begin{proof}
The existence of minimizing configurations and the continuity of $A_r$ follow from
\cite[Section~3.2]{arnaud2016lyapunov}. 
For every $M>0$, uniform superlinearity and diagonal
periodicity give $B_M\geq0$ such that
\[
S(x,y)\geq M\|y-x\|-B_M,
\qquad \forall x,y\in\mathbb R^d.
\]
Summing along a configuration and using the triangle
inequality yields
\[
A_r(x,y)\geq M\|y-x\|-rB_M+rc,\qquad \forall x,y\in\mathbb R^d.
\]
Since $M$ is arbitrary, $A_r$ is uniformly superlinear
for each fixed $r$.
\end{proof}

\begin{definition}
  A function $u\in C^0(\mathbb{T}^d)$ is called a critical sub-action with respect to $S$ if \begin{align*}
    \forall (x,y)\in\mathbb{R}^{d}\times\mathbb{R}^{d} , \ \quad u(y)-u(x)\leq  S(x,y)+c,
  \end{align*}
  or equivalently, if $u\leq T_-[u]$, or equivalently, if $u\geq T_+[u]$.
\end{definition}

We see that any weak K.A.M. solution is a critical sub-action. The number $c$ is called the critical value due to the following property: 
\begin{lemma}\emph{\cite[Proposition 2.2.7]{zavidovique2025discrete}}\label{lemma:CriticalValue}	If $u\in C^0(\mathbb{T}^d)$ and $c^\prime\in \mathbb R$ satisfies \begin{align*}
    \forall (x,y)\in\mathbb{R}^{d}\times\mathbb{R}^{d} , \ \quad u(y)-u(x)\leq  S(x,y)+c^\prime,
  \end{align*}
then $c\leq c^\prime$.
\end{lemma}

\begin{definition}
  Let $u$ be a critical sub-action. We say that  $(x,y)\in \mathbb{R}^{d}\times \mathbb{R}^{d}$ is calibrated by $u$ if $u(y)-u(x)=S(x,y)+c$.  A sequence $\{x_k\}_{k\in [a,b]}$ is called calibrated if $(x_k,x_{k+1})$ is calibrated for all $k\in [a,b-1]$. The non-strict set $\mathcal{NS}(u)$ of $u$ collects all calibrated pairs:\begin{align*}
    \mathcal{NS}(u):=\{(x,y)\in\mathbb{R}^{2}\mid u(y)-u(x)=S(x,y)+c\}.
  \end{align*}
  It follows from Lemma~\ref{lemma:CriticalValue} that $\mathcal{NS}(u)\ne\emptyset$ for any critical sub-action $u$.
\end{definition}

\begin{lemma}
\label{lemma:LocalizationCalibrated}
Let $u\in C^0(\mathbb T^d)$ be a critical sub-action for $S$ and let $r\geq1$ be an integer.

\begin{enumerate}
\item[(i)]
Suppose that $(x_0,\ldots,x_{r+1})$ is calibrated by $u$.
For every open neighborhood $I$ of $x_0$, there exists
an open convex neighborhood $U_-$ of $x_r$ such that
every sequence attaining $T_-^r[u](y)$, with $y\in U_-$,
has its initial point in $I$. Consequently,
\[
T_-^r[u](y)
=
\inf_{a\in I}\{u(a)+A_r(a,y)\},
\qquad y\in U_-.
\]

\item[(ii)]
Suppose that $(x_{-1},x_0,\ldots,x_r)$ is calibrated by $u$.
For every open neighborhood $J$ of $x_r$, there exists
an open convex neighborhood $U_+$ of $x_0$ such that
every sequence attaining $T_+^r[u](x)$, with $x\in U_+$,
has its terminal point in $J$. Consequently,
\[
T_+^r[u](x)
=
\max_{b\in J}\{u(b)-A_r(x,b)\},
\qquad x\in U_+.
\]
\end{enumerate}
\end{lemma}

\begin{proof}
Set
\[
\Phi_-(y,a):=u(a)+A_r(a,y),
\qquad
\Phi_+(x,b):=A_r(x,b)-u(b).
\]
By Lemma~\ref{lemma:ContinuityCoercivityAr} and the
boundedness of $u$, these functions are continuous
and coercive in their minimizing variables $a$ and $b$, uniformly
when the parameter $y$ and $x$ ranges over a bounded set respectively.
Moreover,
\[
T_-^r[u](y)=\min_a\Phi_-(y,a),
\qquad
T_+^r[u](x)=-\min_b\Phi_+(x,b).
\]

We first prove uniqueness at the reference parameters.
For \emph{(i)}, since $u$ is a critical sub-action and $(x_0,\dots, x_r)$ is calibrated by $u$, we have
\[
\min_a\Phi_-(x_r,a)=u(x_r), \quad \operatorname*{argmin}_a\Phi_-(x_r,a)\ni x_0.
\]
We claim that $\operatorname*{argmin}_a\Phi_-(x_r,a)=\{x_0\}$. Indeed, if $a$ is a minimizer, then
$u(a)+A_r(a,x_r)=u(x_r)$, so any configuration realizing
$A_r(a,x_r)$ is calibrated by $u$.
Appending $(x_r,x_{r+1})$ gives a stationary configuration
whose associated orbit passes through
\[
\bigl(x_r,-D_1S(x_r,x_{r+1})\bigr).
\]
Uniqueness of backward iteration under $\widetilde F$
therefore gives $a=x_0$. For \emph{(ii)}, the same reason gives\[
\operatorname*{argmin}_b\Phi_+(x_0,b)=\{x_r\}.
\]

Apply Lemma~\ref{lemma:Localization} with $g\equiv0$,
taking $W=I$ for $\Phi_-$ and $W=J$ for $\Phi_+$.
After shrinking the resulting parameter neighborhoods
to open convex neighborhoods $U_-$ and $U_+$, we obtain
\[
\operatorname*{argmin}_a\Phi_-(y,a)\subset I,
\qquad y\in U_-,
\]
and
\[
\operatorname*{argmin}_b\Phi_+(x,b)\subset J,
\qquad x\in U_+.\qedhere
\]
\end{proof}

As standard, we introduce the following invariant sets and investigate several properties of them.

\begin{definition}\label{def:Aubry}
  The $2$-Aubry set is defined as \begin{align*}
    \widehat{\mathcal{A}}:=\bigcap_{u \text{ is a critical sub-action}}\mathcal{NS}(u).
  \end{align*}
\end{definition}

This may not be the most common definition, but it can be proven to be equivalent to other definitions \cite[Proposition 10.5]{garibaldi2011minimizing}. It follows from \cite[Theorem 2.4.1]{zavidovique2025discrete} that there exists a critical sub-action $u_0$ such that $$\widehat{\mathcal{A}}=\mathcal{NS}(u_0).$$
So the  $2$-Aubry set is closed and non-empty. It follows from the periodicity of $u_0$ and diagonal-periodicity of $S$ that $\widehat{\mathcal A}$ is diagonal-periodic. Recall the Legendre transform $\mathcal{L}$ defined in Remark~\ref{remark:LegendreTransform}.
\begin{definition}
	The Aubry set is defined as \begin{align*}
  \mathcal{A}:=\mathcal{L}(\widehat{\mathcal A}). \end{align*}
\end{definition}
We observe that the Aubry set $\mathcal{A}$ is periodic in the position variable. We therefore regard it as a subset of the cylinder $\mathbb{A}^d$ and continue to denote it by $\mathcal{A}$.

We list below, without proof, some properties of the Aubry set $\mathcal{A}$ (see for instance \cite{Bernard2008Pseudographs,garibaldi2011minimizing,zavidovique2025discrete} ). 
\begin{proposition}\label{prop:PropertyOfAubry}  Let $S\in C^2(\mathbb{R}^{2d})$ be a generating function associated with the symplectic twist map $F:\mathbb{A}^d\rightarrow\mathbb{A}^d$.
  \begin{enumerate}
    \item [(i)] $\mathcal{A}\subset\mathbb A^d$ is  non-empty and compact;
    \item [(ii)] any critical sub-action $u$ is differentiable on $\pi_1\mathcal{A}$. Moreover, the differential  $\d u:\pi_1\mathcal{A}\rightarrow \mathbb{R}^d$ is independent of $u$;
    \item [(iii)] for any $z_0\in\mathcal{A}$, denote $(x_k,p_k):=z_k:=F^k(z_0)$ for each $k\in\mathbb Z$, then $\{x_k\}_{k\in\mathbb{Z}}$ is the unique sequence  through $x_0$ calibrated by any critical sub-action $u$;
    \item [(iv)] the projection $\pi_1:\mathcal{A}\rightarrow \pi_1\mathcal{A} $ is a bi-Lipschitz homeomorphism.
    \item [(v)] $\mathcal{A}$ is an $F$-invariant set, i.e., $F(\mathcal{A})=\mathcal{A}$ and $F^{-1}(\mathcal{A})=\mathcal{A}$.
  \end{enumerate}
\end{proposition}

\begin{definition}\label{definition:PeierlsBarrier}
	The Peierls barrier is then given by
\[
h(x,y)
:=
\liminf_{r\to\infty}
\inf_{k\in\mathbb Z^d}A_r(x,y+k).
\]
The function $h$ is $\mathbb Z^d$-periodic in each
variable and hence define functions on $\mathbb T^d\times\mathbb T^d$.
\end{definition}
We state below, without proof, some properties of the Peierls barrier.
\begin{proposition}\label{proposition:PeierlsBarrier}
	Let $S\in C^2(\mathbb{R}^{2d})$ be a generating function associated with the symplectic twist map $F:\mathbb{A}^d\rightarrow\mathbb{A}^d$.
	\begin{enumerate}
		\item [(i)] \emph{\cite[Theorem 8.10]{garibaldi2011minimizing}} For any $x\in\mathbb{T}^d$, $h(x,\cdot)$ is a weak K.A.M. solution.
		\item [(ii)] \emph{\cite[Corollary 9.2]{garibaldi2011minimizing}} Suppose $u, u^\prime$ are both weak  K.A.M. solutions.  If $u|_{\pi_1\mathcal A}=u^\prime|_{\pi_1\mathcal A}$, then $u=u^\prime$ everywhere on $\mathbb{T}^d$.
		\item [(iii)] \emph{\cite[Theorem 3.1.5]{zavidovique2025discrete}} The projected Aubry set $\pi_1\mathcal A=\{x\in\mathbb{T}^d : h(x,x)=0\}$.
		\item [(iv)]  \emph{\cite[Proposition 3.1.2]{zavidovique2025discrete}} For all critical sub-action $u\in C^0(\mathbb{T}^d)$, $u(y)-u(x)\leq h(x,y)$. 
	\end{enumerate}
\end{proposition}

\begin{lemma}[A Priori Compactness]\label{lemma:PrioriCompactness}
Let $S\in C^0(\mathbb{R}^{2d})$ be diagonally periodic and
uniformly superlinear:
\[
S(x+m,y+m)=S(x,y), \quad \forall m\in\mathbb Z^d\]
and\[
\frac{S(x,y)}{\|y-x\|}\longrightarrow+\infty
\quad\text{ as }\|y-x\|\longrightarrow\infty.
\]
Let $K\subset \mathbb{R}^d$ be non-empty and compact. There exists a constant $C>0$, depending on $S$ and $K$,
with the following property.

Let $V,u\in C^0(\mathbb{T}^d)$ and suppose that, for some
$\alpha\in\mathbb{R}$ and $a\in K$,
\[
u(y)-u(x)\le S(x,y)-\bigl \langle a, y-x\bigr\rangle-V(x)+\alpha
\qquad\text{ for all }x,y\in\mathbb{R}^d.
\]
Then every calibrated pair $(x,y)$, namely every pair
satisfying
\[
u(y)-u(x)=S(x,y)-\bigl \langle a, y-x\bigr\rangle-V(x)+\alpha,
\]
obeys
\[
\|y-x\|\le C.
\]
In particular, if $K=\{0\}$, then the constant $C$ depends only on $S$.

\end{lemma}

\begin{proof}
Define
\[
M:=
\max_{\substack{x\in[0,1]^d\\ \|t\|\le \sqrt{d}}}
S(x,x+t).
\]
By diagonal periodicity, the inequality
\[
S(x,x+t)\le M
\]
holds for every $x\in\mathbb{R}$ and $\|t\|\le \sqrt{d}$.
Uniform superlinearity implies that there exists
$C>0$, depending only on $S$, such that
\begin{equation}\label{eq:displacement-coercivity}
\|y-x\|>C
\quad\Longrightarrow\quad
S(x,y)-\|K\|_\infty\|y-x\|>M+\sqrt{d}\|K\|_\infty,
\end{equation}
where $\|K\|_\infty:=\sup\{\|x\| : x\in K\}$.
Let $(x,y)$ be a calibrated pair.
For every $m\in\mathbb{Z}^d$, periodicity of $u$ and
the domination inequality give
\[
\begin{aligned}
S(x,y)-\bigl \langle a, y-x\bigr\rangle-V(x)+\alpha
&=u(y)-u(x)\\
&=u(y+m)-u(x)\\
&\le S(x,y+m)-\bigl \langle a, y+m-x\bigr\rangle-V(x)+\alpha.
\end{aligned}
\]
Consequently,
\[
S(x,y)-\|K\|_\infty\|y-x\|\le S(x,y+m)+\|K\|_\infty\|y+m-x\|
\qquad\text{for every }m\in\mathbb{Z}^d.
\]
Choose $m$ such that
\[
\|y+m-x\|\le \sqrt{d}.
\]
It follows that
\[
S(x,y)-\|K\|_\infty\|y-x\|\le S(x,y+m)+\sqrt{d}\|K\|_\infty\le M+\sqrt{d}\|K\|_\infty.
\]
By \eqref{eq:displacement-coercivity}, this implies
$\|y-x\|\le C$.
\end{proof}

\begin{lemma}[Upper semicontinuity of minimal Aubry set]\label{lemma:UpperSemicontinuity}
	Let $F:\mathbb A^d\rightarrow\mathbb A^d$ be a symplectic twist map with a generating function $S\in C^2(\mathbb R^{2d})$. Let $\mathcal {A}$ be the Aubry set associated with $S$, and $\mathcal{A}_{a,V}$ be the Aubry set associated with $$S_{a,V}(x,y):=S(x,y)-\bigl \langle a, y-x\bigr\rangle-V(x), \quad a\in\mathbb{R}^d, V\in C^2(\mathbb{T}^d).$$
	  If $\mathcal{A}$ is  a minimal $F$-invariant set, then for every open
neighborhood $\mathcal U$ of $\mathcal A$, there exists $\varepsilon>0$
such that
\begin{equation}\label{eq:aubry-upper-semicontinuity}
\|a\|+\|V\|_{C^2(\mathbb{T}^d)}<\varepsilon
\quad\Longrightarrow\quad
\mathcal A_{a,V}\subset \mathcal U.
\end{equation}
\end{lemma}

\begin{proof}
	We first show that minimality implies uniqueness of the weak K.A.M. solution up to an additive constant. Let $c$ be the critical value with respect to $S$. 
Let $u_1,u_2$ be two weak K.A.M. solutions, and choose an orbit
\[
z_k=(x_k,p_k)=F^k(z_0),
\qquad z_0\in\mathcal{A}.
\]
Since this orbit calibrates both solutions,
\[
u_j(x_{k+1})-u_j(x_k)=S(x_k,x_{k+1})+c,
\qquad j=1,2.
\]
Subtracting these identities shows that
\[
(u_1-u_2)(x_{k+1})=(u_1-u_2)(x_k).
\]
Thus $u_1-u_2$ is constant along the projected orbit $(x_k)_{k\in\mathbb{Z}}$.
By minimality, this orbit is dense in $\mathcal{A}$,
so its projection is dense in $\pi_1\mathcal{A}$.
Continuity therefore gives
\[
u_1-u_2=C\quad\text{on }\pi_1\mathcal{A}.
\]
Item (ii) of Proposition~\ref{proposition:PeierlsBarrier}  then implies that
$u_1-u_2=C$ on $\mathbb{T}^d$.

Using item (i) of Proposition~\ref{proposition:PeierlsBarrier}, applying this uniqueness to $h(x,\cdot)$ and $h(y,\cdot)$,
where $x,y\in \pi_1\mathcal{A}$, and evaluating their constant difference
at $x$ and $y$, we obtain
\[
h(x,x)-h(y,x)=h(x,y)-h(y,y).
\]
Since $h(x,x)=h(y,y)=0$, we have
\begin{equation}\label{eq:stability-one-class}
h(x,y)+h(y,x)=0,
\qquad \forall x,y\in \pi_1\mathcal{A}.
\end{equation}
Thus the projected Aubry set $\pi_1\mathcal A$ consists
of a single static class. Let $V_j\to0$ in $C^2(\mathbb T^d)$ and $a_j\to 0$ in $\mathbb R^d$, and choose
$z_j\in\mathcal A_{a_j,V_j}$. Write
\[
S_j=S_{a_j,V_j},\qquad F_j=F_{a_j,V_j}, \qquad \mathcal A_j=\mathcal A_{a_j,V_j},
\]
and denote the corresponding critical value by $c_j$.  Choose weak K.A.M. solutions $u_j$ for $S_j$, normalized by
\[
u_j(x_*)=0
\]
at a fixed point $x_*\in\mathbb T^d$.
After discarding finitely many terms, we may assume that
$\|a_j\|\le1$. By Lemma \ref{lemma:PrioriCompactness}, the sets
$\mathcal A_{j}$ lie in a common compact subset of the cylinder.
After passing to a subsequence, we may therefore assume that
$z_j\to z$. Our aim is to show that $z\in\mathcal A$. 

The Lipschitz continuity of $S$ in its second variable
gives a common Lipschitz bound for $u_j$.
Then these solutions $u_j$ are uniformly Lipschitz, uniformly bounded and
\[
|c_j-c|\leq C\|a_j\|+\|V_j\|_{C^0(\mathbb{T}^d)}.
\]
By Arzel\`a-Ascoli's theorem, passing to a further subsequence, we have $u_j\to u$ uniformly,
where $u$ is a weak K.A.M. solution for $S$.

It follows from the generating equations \eqref{eq:GeneratingEquations}:
\[
p=-D_1S(x,y)-a_j+DV_j(x),
\qquad
p'=D_2S(x,y)-a_j
\]that $F_j\to F$ in $C^1$ on compact subsets. Hence,
for every $k\in\mathbb Z$,
$
F_j^k(z_j)\longrightarrow
F^k(z)=:(x_k,p_k).
$
Since the orbit of $z_j\in\mathcal A_{V_j}$ calibrates $u_j$,
passing to the limit gives
\begin{equation}\label{eq:limit-calibration}
u(x_s)-u(x_r)
=
\sum_{k=r}^{s-1}\bigl(S(x_k,x_{k+1})+c\bigr),
\qquad \forall r<s.
\end{equation}

By \cite[Proposition 3.2.2]{zavidovique2025discrete},  every forward or backward accumulation point of $(x_k)_{k\in\mathbb{Z}}$
belongs to $\pi_1\mathcal{A}$. 
Choose $n_\ell,m_\ell\to\infty$ such that
\[
x_{-n_\ell}\to a\in \pi_1\mathcal A,
\qquad x_{m_\ell}\to b\in \pi_1\mathcal A.
\]
Concatenating the calibrated segments from $x_0$ to
$x_{m_\ell}$ and from $x_{-n_\ell}$ to $x_0$ with
configurations approximating $h(x_{m_\ell},x_{-n_\ell})$
gives
\[
h(x_0,x_0)
\le u(x_{m_\ell})-u(x_{-n_\ell})
   +h(x_{m_\ell},x_{-n_\ell}).
\]
Letting $\ell\to\infty$, and using 
\eqref{eq:stability-one-class} and item (iv) of Proposition~\ref{proposition:PeierlsBarrier}, we obtain
\[
0\le h(x_0,x_0)
\le u(b)-u(a)+h(b,a)
\le h(a,b)+h(b,a)=0.
\]
Hence $x_0\in \pi_1\mathcal{A}$ by item (iii) of Proposition~\ref{proposition:PeierlsBarrier}. Since $(x_0,x_1)$ is $u$-calibrated,  we have $$z_0=(x_0,p_0)=(x_0, -D_1S(x_0,x_1))\in \mathcal{A}.$$
We have proved that every convergent sequence
$z_j\in\mathcal A_{j}$ with $V_j\to0$ in $C^2(\mathbb{T}^d)$ and $a_j\to 0$ in $\mathbb{R}^d$ has its limit in
$\mathcal A$. This proves upper semicontinuity: for every open
neighborhood $\mathcal U$ of $\mathcal A$, there exists $\varepsilon>0$
such that
\[
\|a\|+\|V\|_{C^2(\mathbb{T}^d)}<\varepsilon
\quad\Longrightarrow\quad
\mathcal A_{a,V}\subset \mathcal U.\qedhere
\]
\end{proof}

We next consider potentials chosen to select a prescribed invariant
subset of the Aubry set. The potential leaves the dynamics on that
subset unchanged and forces the perturbed Aubry set to lie within it.

\begin{lemma}\label{lemma:ReduceAubrySet}
	Let $F:\mathbb A^d\rightarrow\mathbb A^d$ be a symplectic twist map. If $\Gamma\subset\mathcal A$ is a closed $F$-invariant set contained in the Aubry set, let $K:=\pi_1\Gamma$, then for any $V\in C^2(\mathbb{T}^d)$ satisfying $$V|_K=0,
\qquad
V|_{\mathbb{T}^d\setminus K}<0,$$ we have \[
F_{V}|_\Gamma=F|_\Gamma,
\qquad
c_{V}=c,
\qquad
\mathcal A_{V}\subset\Gamma.
\]
Furthermore, if additionally $\Gamma$ is minimal, then $A_{V}=\Gamma.$
\end{lemma}

\begin{proof}
	Since $V\leq0$ and $V|_K=0$, we have $ D V|_K=0$.
The generating equations \eqref{eq:GeneratingEquations} therefore imply that
\[
F_{V}|_\Gamma=F|_\Gamma.
\]

We next prove that $c_{V}=c$. Let $u$ be a critical sub-action
for $S$.
Since $S_{V}\geq S$, we have
\[
u(y)-u(x)\leq S(x,y)+c\leq S_{V}(x,y)+c.
\]
By Lemma~\ref{lemma:CriticalValue}, this yields
$c_{V}\leq c$.

For the reverse inequality, let $u, u_{V}\in C^0(\mathbb{T}^d)$ be critical sub-actions for $S$ and $S_{V}$, respectively. Choose an orbit $(z_k)_{k\in\mathbb Z}\subset\Gamma$, and write $x_k=\pi_1z_k$. Since the configuration $(x_k)_{k\in\mathbb Z}$ belongs to $K$ and $V|_K=0$, we have, for every $n\geq1$,
\[
\begin{aligned}
u_{V}(x_n)-u_{V}(x_0)
&\leq \sum_{k=0}^{n-1}
       \bigl(S_{V_j}(x_k,x_{k+1})+c_{V}\bigr)\\
&=\sum_{k=0}^{n-1}
       \bigl(S(x_k,x_{k+1})+c\bigr)+n(c_{V}-c)\\
&=u(x_n)-u(x_0)+n(c_{V}-c).
\end{aligned}
\]
Dividing by $n$ and letting $n\to\infty$ yields $c\leq c_{V}$, proving the equality.

We now show that $\mathcal A_{V}\subset\Gamma$.
Let $z_k=(x_k,p_k)$ be an orbit of $F_{V}$ contained
in $\mathcal A_{V}$. Take a  critical sub-action
$u$ for $S$. Since $S_{V}\geq S$ and $c_{V}=c$, the function $u$
is also a critical sub-action for $S_{V}$.
Every Aubry orbit calibrates every critical sub-action, so
\[
u(x_{k+1})-u(x_k)=S_{V}(x_k,x_{k+1})+c_{V}.
\]
Equivalently,
\[
0=
\underbrace{
S(x_k,x_{k+1})+c-u(x_{k+1})+u(x_k)
}_{\geq0}
+
\underbrace{-V(x_k)}_{\geq0}.
\]
Both terms must vanish. Hence $x_k\in K$
for every $k$, and the sequence $(x_k)_{k\in\mathbb Z}$
is calibrated by every  critical sub-action for $S$.

Moreover, $ D {V}(x_k)=0$ for every $k$, so the generating
equations \eqref{eq:GeneratingEquationsOriginal} imply that $(z_k)_{k\in\mathbb Z}$ is also an
orbit of $F$. By the characterization of the Aubry set
through calibration by all  critical sub-actions (see Definition \ref{def:Aubry}),  this
orbit belongs to $\mathcal A$. Therefore
\[
\mathcal A_{V}
\subset \mathcal A\cap\pi_1^{-1}(K).
\]
By the Aubry graph property, i.e., item (iv) of Proposition~\ref{prop:PropertyOfAubry},  we conclude that
\[
\mathcal A_{V}
\subset \mathcal A\cap\pi_1^{-1}(K)=\Gamma.
\]

Finally, $\mathcal A_{V}$ is nonempty and $F_{V}$-invariant.
As $\Gamma$ is minimal, it has
no proper nonempty invariant subset. Consequently,
\[
\mathcal A_{V}=\Gamma,
\]
which completes the proof.
\end{proof}

A complementary criterion starts with a finite calibrated chain
that closes modulo integer translations. Together with a domination
inequality, such a chain determines the critical value and gives a
periodic orbit in the perturbed Aubry set. This supplies a direct way
to recognize an Aubry orbit from domination and calibration data.

\begin{lemma}\label{lemma:critical-cycle}
Suppose that $V\in C^2(\mathbb{T}^d)$, $w\in C^0(\mathbb{T}^d)$ and a finite chain $(q_k)_{0\leq k\leq P}$ satisfy
\begin{align}
w(y)-w(x)&\le S_V(x,y)+c\quad \forall x,y\in\mathbb R^d,
\label{eq:target-dom}\\
w(q_{k+1})-w(q_k)&=S_V(q_k,q_{k+1})+c
\quad\forall 0\le k\leq P-1,\label{eq:target-cal}\\
q_P&=q_0+m,\qquad m\in\mathbb Z^d.\notag
\end{align}
Then the critical constant $c_V$ of $S_V$ equals $c$, and the 
chain $(q_k)_{0\leq k\leq P}$ projects into $\pi_1\mathcal{A}_V$. Moreover, $(q_k,  D w(q_k))_{0\leq k\leq P-1}\subset\mathcal{A}_V$ is a $P$-periodic orbit of $F_V$. 
\end{lemma}
\begin{proof}
Lemma~\ref{lemma:CriticalValue} and the first inequality gives $c_V\leq c$. Let $f$ be a critical sub-action of $S_V$, then \begin{align*}
	0=&\sum_{k=0}^{P-1} f(q_{k+1})-f(q_k)\\ 
	\leq& \sum_{k=0}^{P-1}S_V(q_k,q_{k+1})+Pc_V\\ 
	=&P(c_V-c).
\end{align*}
Thus $c_V\geq c$. It follows from the second equality that \begin{align*}
	h_V(q_k,q_k)&=\liminf_{r\rightarrow\infty}\inf_{x_0\in q_k+\mathbb Z^d, x_r\in q_k+\mathbb{Z}^d}\sum_{i=0}^{r-1}S_V(x_i, x_{i+1})+rc\\ 
	&\leq \lim_{\ell\rightarrow\infty}\sum_{i=0}^{\ell P-1}w(x_{i+1})-w(x_i)\\ 
	&=0.
\end{align*}Hence, $h_V(q_k,q_k)=0$ for $0\leq k\leq P$. So the item (iii) of Proposition~\ref{proposition:PeierlsBarrier} yields $q_k\in\pi_1\mathcal A_V$ and therefore  $w$ is differentiable at $q_k$. Domination gives
\[
w(t)\le w(q_{k-1})+S_V(q_{k-1},t)+c
\qquad\text{for every }t\in\mathbb R,
\]
with equality at $t=q_k$. Hence 
\[
 D w(q_k)=D_2S_V(q_{k-1},q_k).
\]

Similarly, domination gives
\[
w(t)\ge w(q_{k+1})-S_V(t,q_{k+1})-c
\qquad\text{for every }t\in\mathbb R,
\]
again with equality at $t=q_k$. We have
\[
 D w(q_k)=-D_1S_V(q_k,q_{k+1}).
\]
These are precisely the generating equations \eqref{eq:GeneratingEquations} for $F_V$. Therefore,
\[
F_V\bigl( q_k, D w(q_k)\bigr)
=
\bigl( q_{k+1}, D w(q_{k+1})\bigr).
\]
Finally, the derivative of every critical sub-action on the projected Aubry set equals the momentum defining the Aubry graph.
Hence
\[
\bigl(q_k, D w(q_k)\bigr)\in\mathcal A_V
\qquad\text{for every } 0\leq k\leq P-1,
\]
which completes the proof.
\end{proof}

Consider the quotient space
\[
\mathscr E
:=
(\mathbb R^d\times\mathbb R^d)/\Delta\mathbb Z^d,
\qquad
\Delta\mathbb Z^d:=\{(k,k):k\in\mathbb Z^d\}.
\]
We write $[x,y]$ for the equivalence class of $(x,y)$.
The Legendre transform $\mathcal L$
\[
[x,y]\longmapsto (\operatorname{pr}(x),-D_1S(x,y))
\]
identifies $\mathscr E$ with $\mathbb T^d\times\mathbb R^d$. The vector-valued function
\[
\tau([x,y]):=y-x
\]
is well defined on $\mathscr E$. For $u\in C^0(\mathbb T^d)$, define
\[
\delta u([x,y]):=u(y)-u(x).
\]
\begin{definition}
	A Borel probability measure $\mu$ on $\mathscr E$ is called closed if $$(\pi_1)_*\mu=(\pi_2)_*\mu.$$
	The set of closed measures on  $\mathscr E$ is denoted by $\mathcal{P}$.
\end{definition}
\begin{lemma}\emph{\cite[Proposition 4.1.2]{zavidovique2025discrete}}\label{lemma:ClosedMeasure} A Borel probability measure $\mu$ on $\mathscr E$ is closed if and only if
\begin{equation}\label{eq:closed-coboundary}
\int_{\mathscr E}\delta u \d\mu=0,
\qquad \forall u\in C^0(\mathbb T^d).
\end{equation}
\end{lemma}
\begin{proposition}\emph{\cite[Theorem 4.1.3]{zavidovique2025discrete}}\label{proposition:MinimizingMeasure}
The following equality holds: \begin{equation}\label{eq:MinimizingMeasure}
	-c=\min_{\mu\in\mathcal{P}}\int_{\mathscr E}S(x,y)\d \mu.
\end{equation}
There exists a closed measure realizing the minimum in the previous equality. Moreover, a closed measure realizes this minimum if and only if it is supported on the $2$-Aubry set $\widehat{\mathcal A}$.
\end{proposition}
\begin{definition}
	A closed measure realizing the minimum in \eqref{eq:MinimizingMeasure} is called a Mather measure. The set of Mather measures is denoted by $\mathcal{P}_0(S)$. We define the $2$-Mather set $\widehat{\mathcal M}\subset \mathscr E$ by $$\widehat{ \mathcal M}:=\overline{\bigcup_{\mu\in\mathcal{P}_0(S)}\operatorname{supp}(\mu)}.$$The 2-Mather set is a subset of the 2-Aubry set: $\widehat{\mathcal M}\subset \widehat{\mathcal A}$.\end{definition}

\begin{definition}For any  $\mu\in\mathcal P$ with  $\int_{\mathscr E}S\d\mu<\infty$. The rotation vector of $\mu$ is defined by\[
\rho(\mu):=\int_{\mathscr E}\tau\,d\mu\in\mathbb R^d.
\]The Mather's $\beta$-function is defined by
\[
\beta(\rho)
:=
\min_{\rho(\mu)=\rho}
\int_{\mathscr E}S\,d\mu,
\qquad \rho\in\mathbb R^d.
\]
\end{definition}
The function $\beta:\mathbb R^d\to\mathbb R$ is finite,
convex, and superlinear; see
\cite[Propositions~11.3 and~11.6]{garibaldi2011minimizing}. For $\rho\in\mathbb R^d$, its subdifferential is
\[
\partial\beta(\rho)
:=
\left\{
a\in\mathbb R^d:
\beta(\eta)\ge
\beta(\rho)+\langle a,\eta-\rho\rangle
\text{ for every }\eta\in\mathbb R^d
\right\}.
\]
Since $\beta$ is finite and convex on $\mathbb R^d$,
$\partial\beta(\rho)$ is nonempty for every $\rho$.

The following characterization relates minimization at
a prescribed rotation vector to minimization at a prescribed
cohomology class.

\begin{lemma}\emph{\cite[Proposition~11.9(i)]{garibaldi2011minimizing}}\label{lemma:PartialBetaFunction}
For $a\in\mathbb R^d$, write
\[
S_a(x,y):=S(x,y)-\langle a,y-x\rangle.
\]
For any  $\mu\in\mathcal P$ with  $\int_{\mathscr E}S\d\mu<\infty$, if $a\in \partial\beta(\rho(\mu))$, then 
\[
\mu\in \mathcal P_0(S_a)
\quad\Longleftrightarrow\quad
\int_{\mathscr E}S\,d\mu=\beta(\rho(\mu)).
\]
\end{lemma}

\subsection{Green bundles}\label{subsection:GreenBundle}

We now relate the second derivatives of finite-time actions to the linearized dynamics along minimizing orbits; see \cite{arnaud2010green, arnaud2011link, arnaud2013lower} for the Green-bundle framework. This relation will be used in the local regularity arguments below. Let $S$ be a $C^2$ generating function associated with the symplectic twist map $F:\mathbb{A}^d\rightarrow\mathbb{A}^d$. Throughout the following calculation, all second derivatives of $S$
are evaluated at $(x,y)$, and tangent vectors are written as columns.

Taking the total differential of
\eqref{eq:GeneratingEquationsOriginal}, with $y$ and $p'$
regarded as functions of $(x,p)$, gives
\[
\begin{cases}
\mathrm d p
=-D_{11}S\,\mathrm d x-D_{12}S\,\mathrm d y,\\[2pt]
\mathrm d p'
=D_{21}S\,\mathrm d x+D_{22}S\,\mathrm d y.
\end{cases}
\]
Since $D_{12}S$ is invertible, the first equation yields
\[
\mathrm d y
=-[D_{12}S]^{-1}D_{11}S\,\mathrm d x
-[D_{12}S]^{-1}\mathrm d p.
\]
Substituting this into the second equation, we obtain
\[
\mathrm d p'
=
\bigl(D_{21}S-D_{22}S[D_{12}S]^{-1}D_{11}S\bigr)
\,\mathrm d x
-D_{22}S[D_{12}S]^{-1}\mathrm d p.
\]
Consequently,
\[
D\widetilde F(x,p)=
\begin{pmatrix}
-[D_{12}S]^{-1}D_{11}S
&
-[D_{12}S]^{-1}
\\[3pt]
D_{21}S-D_{22}S[D_{12}S]^{-1}D_{11}S
&
-D_{22}S[D_{12}S]^{-1}
\end{pmatrix}.
\]

For the inverse map, we regard $x$ and $p$ as functions of $(y,p')$.
Since $D_{21}S=(D_{12}S)^T$ is also invertible,
\[
\mathrm d x
=-[D_{21}S]^{-1}D_{22}S\,\mathrm d y
+[D_{21}S]^{-1}\mathrm d p'.
\]
Substituting this into the equation for $\mathrm d p$ gives
\[
\mathrm d p
=
\bigl(-D_{12}S+D_{11}S[D_{21}S]^{-1}D_{22}S\bigr)
\,\mathrm d y
-D_{11}S[D_{21}S]^{-1}\mathrm d p'.
\]
Thus, at $(y,p')=\widetilde F(x,p)$,
\[
D\widetilde F^{-1}(y,p')=
\begin{pmatrix}
-[D_{21}S]^{-1}D_{22}S
&
[D_{21}S]^{-1}
\\[3pt]
-D_{12}S+D_{11}S[D_{21}S]^{-1}D_{22}S
&
-D_{11}S[D_{21}S]^{-1}
\end{pmatrix}.
\]
Here the second derivatives of $S$ are still evaluated at $(x,y)$.

Via the tangent-space identifications induced by the covering map,
these matrices also represent $DF(z)$ and $DF^{-1}(Fz)$,
respectively, where $z$ is the projection of $(x,p)$ onto
$\mathbb A^d$.

For $z\in\mathbb A^d$, write
\[
\mathcal V(z):=\ker D\pi_1(z)
\]
for the vertical subspace. For $z\in\mathbb A^d$ and
each integer $r\ge1$, define the approximated Green bundles by
\[
G_r(z)
:=DF^r(F^{-r}z)\,\mathcal V(F^{-r}z),
\qquad
G_{-r}(z)
:=DF^{-r}(F^rz)\,\mathcal V(F^rz).
\]
Both are Lagrangian subspaces of $T_z\mathbb A^d$.

Recall that in Definition \ref{definition:LaxOleinik}, we define the 
 finite-time action $A_r:\mathbb{R}^d\times\mathbb{R}^d\rightarrow\mathbb{R}, $
 \[
A_r(x,y)
=
\min_{\substack{w_0,\ldots,w_r\in\mathbb R^d\\
                 w_0=x,\;w_r=y}}
\left\{
\sum_{j=0}^{r-1}S(w_j,w_{j+1})+rc
\right\}.
\]

\begin{definition}
\begin{enumerate}
	\item [(i)]  We say that a sequence $(x_k)_{k\in\mathbb{Z}}\subset \mathbb{R}^d$ is globally minimizing, if for any $k\in\mathbb{Z}$, $r\geq 1$ $$A_r(x_k, x_{k+r})=\sum_{j=k}^{k+r-1}S(x_j,x_{j+1})+rc.$$
	\item [(ii)] We say that a sequence $(x_k)_{k\in\mathbb{Z}}\subset \mathbb{R}^d$ is locally minimizing, if for any $k\in\mathbb{Z}$, $r\geq 1$, there exists a neighborhood $U_{k,r}\subset \mathbb{R}^{(r+1)d}$ of $(x_k,\dots, x_{k+r})$ such that  $$\min_{\substack{(w_0,\ldots,w_{r})\in U_{k,r}\\
                 w_0=x_k,\;w_{r}=x_{k+r}}}
\left\{
\sum_{j=0}^{r-1}S(w_j,w_{j+1})+rc
\right\}.=\sum_{j=k}^{k+r-1}S(x_j,x_{j+1})+rc.$$
\item [(iii)] We say that a sequence $(x_k)_{k\in\mathbb{Z}}\subset \mathbb{R}^d$ is stationary if it satisfies the Euler-Lagrange equations: \begin{equation}\label{eq:E-L}
	D_2S(x_{k-1},x_k)+D_1S(x_k,x_{k+1})=0, \quad \forall k\in\mathbb Z.
\end{equation}
In other words, $(x_k, -D_1S(x_k,x_{k+1}))_{k\in\mathbb{Z}}$ is an orbit of $\widetilde{F}$.
\end{enumerate}
	\end{definition}
	
\begin{lemma}\label{lemma:CalibrationGlobalLocal}
	\begin{enumerate}
		\item [(i)]If $(x_k)_{k\in\mathbb{Z}}$ is calibrated by some critical sub-action $u\in C^0(\mathbb T^d)$, then it is globally minimizing.
		\item [(ii)]		If $(x_k)_{k\in\mathbb{Z}}$ is globally minimizing, then it is locally minimizing.
		\item [(iii)] If $(x_k)_{k\in\mathbb{Z}}$ is locally minimizing, then it is stationary.	\end{enumerate}
\end{lemma}

In canonical tangent coordinates, every Lagrangian subspace
$G\subset T_z\mathbb A^d$ transverse to $\mathcal V(z)$
is uniquely represented as
\[
G=\operatorname{graph}(L)
=\{(\xi,L\xi):\xi\in\mathbb R^d\},
\qquad L=L^{T}.
\]
For two such subspaces $G=\operatorname{graph}(L)$ and $G^\prime=\operatorname{graph}(L^\prime)$,
we define their order through the Loewner order:
\[
G\geq G^\prime
\quad\Longleftrightarrow\quad
L-L^\prime\succeq0,
\qquad
G> G^\prime
\quad\Longleftrightarrow\quad
L-L^\prime\succ0,
\]
where $\succeq0$ and $\succ0$ mean positive semidefinite
and positive definite, respectively.

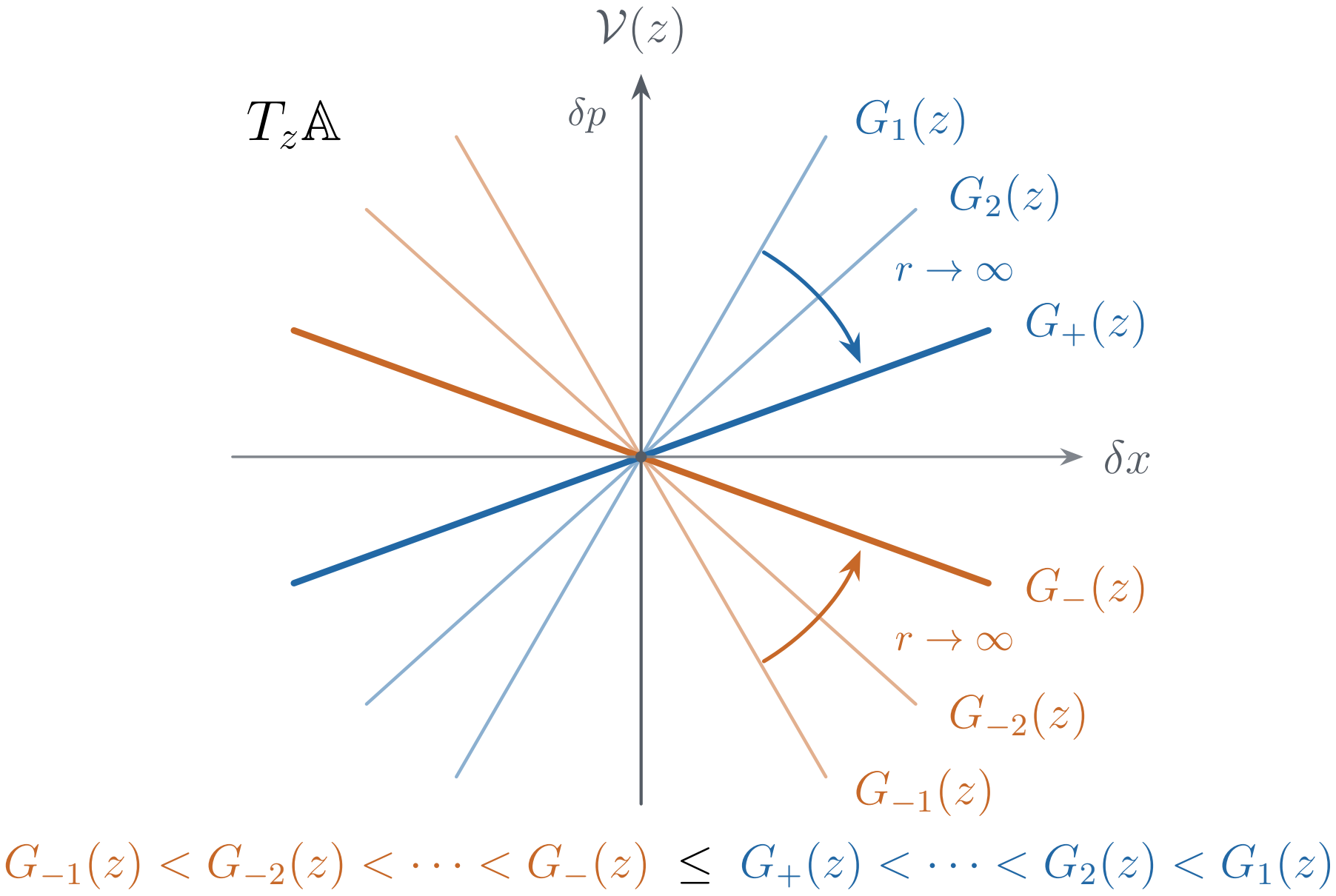
\begin{figure}[htbp]
\centering
\begin{adjustbox}{max width=0.95\linewidth}
\begin{tikzpicture}[x=1cm,y=1cm,>=Stealth,
  every node/.style={font=\small},line cap=round]
  \definecolor{gbplus}{HTML}{2268A5}
  \definecolor{gbminus}{HTML}{C76828}
  \definecolor{gbaxis}{HTML}{555C65}

  \foreach \ang in {60,42}{
    \draw[gbplus!52,line width=.85pt]
      ({-3.3*cos(\ang)},{-3.3*sin(\ang)}) -- (\ang:3.3);
    \draw[gbminus!52,line width=.85pt]
      ({-3.3*cos(\ang)},{3.3*sin(\ang)}) -- (-\ang:3.3);
  }
  \draw[gbplus,line width=1.65pt] (200:3.3) -- (20:3.3);
  \draw[gbminus,line width=1.65pt] (160:3.3) -- (-20:3.3);

  \draw[gbaxis!75,->,line width=.65pt] (-3.65,0) -- (3.95,0)
    node[right,text=gbaxis] {$\delta x$};
  \draw[gbaxis,->,line width=.8pt] (0,-3.1) -- (0,3.42)
    node[above,text=gbaxis] {$\mathcal V(z)$};
  \node[anchor=east,text=gbaxis,font=\footnotesize] at (-.14,3.05)
    {$\delta p$};
  \fill[gbaxis] (0,0) circle (1.45pt);
  \node[anchor=north west,font=\normalsize] at (-3.7,3.35)
    {$T_z\mathbb A$};

  \node[anchor=west] at (60:3.46)
    {$\textcolor{gbplus}{G_1(z)}$};
  \node[anchor=west] at (42:3.46)
    {$\textcolor{gbplus}{G_2(z)}$};
  \node[anchor=west] at (20:3.46)
    {$\textcolor{gbplus}{G_+(z)}$};
  \node[anchor=west] at (-20:3.46)
    {$\textcolor{gbminus}{G_-(z)}$};
  \node[anchor=west] at (-42:3.46)
    {$\textcolor{gbminus}{G_{-2}(z)}$};
  \node[anchor=west] at (-60:3.46)
    {$\textcolor{gbminus}{G_{-1}(z)}$};

  \draw[gbplus,->,line width=1pt]
    (59:2.13) arc[start angle=59,end angle=23,radius=2.13];
  \draw[gbminus,->,line width=1pt]
    (-59:2.13) arc[start angle=-59,end angle=-23,radius=2.13];
  \node[inner sep=2pt,font=\footnotesize]
    at (2.8,1.65) {$\textcolor{gbplus}{r\to\infty}$};
  \node[inner sep=2pt,font=\footnotesize]
    at (2.8,-1.65) {$\textcolor{gbminus}{r\to\infty}$};

  \node[font=\small] at (.25,-3.65) {$
    \textcolor{gbminus}{G_{-1}(z)<G_{-2}(z)<\cdots<G_-(z)}
    \;\leq\;
    \textcolor{gbplus}{G_+(z)<\cdots<G_2(z)<G_1(z)}
  $};
\end{tikzpicture}
\end{adjustbox}

\caption{Approximated Green bundles and their monotone limits in dimension one}
\label{fig:green-bundles}
\end{figure}

\begin{lemma}\emph{\cite[Section~2.3]{arnaud2013lower}, see also \cite{bialy2004symplectic}}. Suppose that the sequence $(x_k)_{k\in\mathbb{Z}}$ is locally minimizing and denote $p_k:=-D_1S(x_k,x_{k+1})$ and $z_k:=(\operatorname{pr}(x_k),p_k)$ for $k\in\mathbb Z$. Then for any $k\in\mathbb Z$ and $r\in\mathbb{Z}\setminus\{0\}$, $G_r(z_k)$ is transversal to $\mathcal {V}(z_k)$. Moreover, for any $k\in\mathbb Z$ and $r\geq 1$, we have  $$G_1(z_k)>\cdots >G_r(z_k)>G_{r+1}(z_k)>\cdots>G_{-r-1}(z_k)>G_{-r}(z_k)>\cdots>G_{-1}(z_k).$$
\end{lemma}
The two Green bundles are therefore defined by
\[
G_+(z_k):=\lim_{r\to\infty}G_r(z_k),
\qquad
G_-(z_k):=\lim_{r\to\infty}G_{-r}(z_k).
\]

\begin{proposition}\emph{\cite{arnaud2013lower,arnaud2016lyapunov,arnaud2008fibres}}
\label{proposition:GreenBundleProperties}
Let $\Lambda\subset\mathbb A^d$ be a compact $F$-invariant set
whose lifted configuration sequences are locally minimizing.
The following properties hold:

\begin{enumerate}
\item[(i)] \emph{Invariance.}
For every $z\in\Lambda$,
\[
DF(z)\,G_\pm(z)=G_\pm(Fz).
\]

\item[(ii)] \emph{Transversality and bounds.}
The subspaces $G_\pm(z)$ are Lagrangian and transverse to
$\mathcal V(z)$, and
\[
G_{-r}(z)<G_-(z)\leq G_+(z)<G_r(z),
\qquad r\geq1.
\]
Writing
\[
G_\pm(z)=\operatorname{graph}(L^\pm(z)),
\qquad L^\pm(z)=L^\pm(z)^{T},
\]
we have
\[
\sup_{z\in\Lambda}
\max\{\|L^-(z)\|,\|L^+(z)\|\}<\infty.
\]
In particular, both Green bundles are uniformly transverse
to the vertical on $\Lambda$.

\item[(iii)] \emph{Semicontinuity.}
The maps $L^+$ and $L^-$ are respectively upper and lower
semicontinuous in the Loewner order.
More precisely, for every $z\in\Lambda$ and $\varepsilon>0$,
there exists a neighborhood $U$ of $z$ such that
\[
L^-(z)-\varepsilon I_d
\preceq L^-(z')
\preceq L^+(z')
\preceq L^+(z)+\varepsilon I_d,
\qquad z'\in U\cap\Lambda.
\]
Consequently, $G_\pm$ are Borel measurable.
If $G_-(z)=G_+(z)$, then both Green bundles are continuous
at $z$, relative to $\Lambda$.

\item[(iv)] \emph{Dynamical criterion.}
For every $z\in\Lambda$ and $v\in T_z\mathbb A^d$,
\[
\liminf_{n\to+\infty}
\bigl\|D(\pi_1\circ F^n)(z)v\bigr\|<+\infty
\quad\Longrightarrow\quad
v\in G_-(z),
\]
and
\[
\liminf_{n\to+\infty}
\bigl\|D(\pi_1\circ F^{-n})(z)v\bigr\|<+\infty
\quad\Longrightarrow\quad
v\in G_+(z).
\]

\item[(v)] \emph{Hyperbolicity criterion.}
The set $\Lambda$ is uniformly hyperbolic if and only if
\[
G_-(z)\cap G_+(z)=\{0\},
\qquad \forall z\in\Lambda.
\]
In this case, the hyperbolic splitting is given by
\[
T_z\mathbb A^d=G_-(z)\oplus G_+(z),
\qquad
E^s(z)=G_-(z),
\qquad
E^u(z)=G_+(z).
\]
In particular, both Green bundles are continuous on $\Lambda$.
\end{enumerate}
\end{proposition}

\begin{lemma}
\label{lemma:UniqueMinimizingSegment}
Suppose that $(x_k)_{k\in\mathbb Z}$ is globally minimizing.
Then, for any $k\in\mathbb Z$ and  $r\geq1$,
the segment $(x_k,\ldots,x_{k+r})$ is the unique minimizing
configuration in the definition of $A_r(x_k,x_{k+r})$.
\end{lemma}
\begin{proof}
Let $(w_0,\ldots,w_r)$ be any minimizing configuration
with the same endpoints.
Replacing the original segment preserves the action,
so $(x_{k-1},w_0,\ldots,w_r)$ is minimizing and hence
stationary.
It shares its first pair with
$(x_{k-1},x_k,\ldots,x_{k+r})$.
The generating equations \eqref{eq:GeneratingEquationsOriginal}
and uniqueness of forward iteration under $\widetilde F$
therefore imply
\[
w_i=x_{k+i},\qquad 0\leq i\leq r.\qedhere
\]
\end{proof}

\begin{lemma}\label{lemma:DifferentialAr}
Suppose that $(x_k)_{k\in\mathbb Z}$ is globally minimizing, and set
\[
p_k:=-D_1S(x_k,x_{k+1}),
\qquad
z_k:=(\operatorname{pr}(x_k),p_k).
\]
For every $k\in\mathbb Z$ and every integer $r\geq1$, there
exists an open neighborhood $\Omega$ of $(x_k,x_{k+r})$ such that
\[
A_r\in C^2(\Omega),
\qquad
\det D_{12}A_r(x,y)\neq0
\quad\text{for every }(x,y)\in \Omega.
\]
Moreover,
\[
G_{-r}(z_k)
=
\left\{
\bigl(\xi,-D_{11}A_r(x_k,x_{k+r})\xi\bigr):
\xi\in\mathbb R^d
\right\},
\]
and
\[
G_r(z_{k+r})
=
\left\{
\bigl(\xi,D_{22}A_r(x_k,x_{k+r})\xi\bigr):
\xi\in\mathbb R^d
\right\}.
\]
\end{lemma}

\begin{proof}
Fix $k\in\mathbb Z$ and $r\geq1$.
We identify tangent spaces with their lifted coordinates.
For $r=1$, the conclusions follow directly from $A_1=S+c$
and the generating equations \eqref{eq:GeneratingEquationsOriginal}. Assume henceforth that $r\geq2$.

By Lemma~\ref{lemma:UniqueMinimizingSegment}, the reference
segment $(x_k,\ldots,x_{k+r})$ is the unique global minimizer
for its endpoints.
Write
\[
\widetilde F^r(x,p)=\bigl(X_r(x,p),P_r(x,p)\bigr).
\]
The transversality of $G_r(z_{k+r})$ to
$\mathcal V(z_{k+r})$, established above, implies that
$D_pX_r(x_k,p_k)$ is invertible.
Thus the inverse function theorem applied to
\[
\Psi_r(x,p):=\bigl(x,X_r(x,p)\bigr)
\]
gives neighborhoods $N$ of $(x_k,p_k)$ and $\Omega_0$ of
$(x_k,x_{k+r})$ on which the inverse has the form
\[
\Psi_r^{-1}(x,y)=\bigl(x,P(x,y)\bigr),
\qquad P\in C^1(\Omega_0).
\]
In particular,
\[
X_r(x,P(x,y))=y.
\]
For each $(x,y)\in \Omega_0$, define
\[
\overline{w}_i(x,y)
:=\pi_1\bigl(\widetilde F^i(x,P(x,y))\bigr),
\qquad 0\leq i\leq r.
\]
Then
\[
(x,y)\longmapsto
\bigl(\overline{w}_0(x,y),\ldots,\overline{w}_r(x,y)\bigr)
\]
is a $C^1$ map on $\Omega_0$.
These configurations form a
$C^1$ family of stationary configurations with prescribed
endpoints $(x,y)$.

We now identify this family with the global minimizers.
For $\mathbf w=(w_1,\ldots,w_{r-1})\in\mathbb{R}^{d(r-1)}$, define
\[
\Phi((x,y),\mathbf w)
:=\sum_{i=0}^{r-1}S(w_i,w_{i+1})+rc,
\qquad w_0=x,\quad w_r=y.
\]
Uniform superlinearity gives a constant $B$ such that
\[
\Phi((x,y),\mathbf w)
\geq
\sum_{i=0}^{r-1}\|w_{i+1}-w_i\|-rB+rc.
\]
Hence $\Phi$ is coercive in $\mathbf w$, uniformly for
endpoints in a bounded neighborhood of $(x_k,x_{k+r})$.
At the reference endpoints its unique minimizer is
\[
\mathbf w_*=(x_{k+1},\ldots,x_{k+r-1}).
\]

Choose a neighborhood $W$ of $\mathbf w_*$ and shrink $\Omega_0$
so that
\[
\bigl(x,-D_1S(x,w_1)\bigr)\in N
\]
whenever $(x,y)\in \Omega_0$ and $\mathbf w\in W$.
Applying Lemma~\ref{lemma:Localization} with parameter
$(x,y)$ and $g\equiv0$, we obtain a neighborhood
$\Omega\subset \Omega_0$ of $(x_k,x_{k+r})$ such that
\[
\varnothing\neq
\operatorname*{argmin}_{\mathbf w}
\Phi((x,y),\mathbf w)
\subset W,
\qquad (x,y)\in \Omega.
\]
Every such minimizer satisfies the Euler-Lagrange equations \eqref{eq:E-L},
so it is generated by $\widetilde F$ from an initial phase
point in $N$.
The uniqueness of $\Psi_r^{-1}$ forces its initial momentum
to be $P(x,y)$.
Consequently, the global minimizer is unique and coincides
with the $C^1$ family constructed above:\[
\operatorname*{argmin}_{\mathbf w}
\Phi((x,y),\mathbf w)=\left\{
\bigl(\bar w_1(x,y),\ldots,\bar w_{r-1}(x,y)\bigr)
\right\}.
\]
Hence, $$A_r(x,y)=
\sum_{i=0}^{r-1}
S\bigl(\bar w_i(x,y),\bar w_{i+1}(x,y)\bigr)+rc,\quad \forall (x,y)\in \Omega.$$
Differentiating $A_r$, the interior terms cancel by
stationarity, yielding
\begin{equation}\label{eq:GeneratingEquationFiniteTime}
	D_1A_r(x,y)=-P(x,y),
\qquad
D_2A_r(x,y)=P_r(x,P(x,y)).
\end{equation}
Both right-hand sides are $C^1$, hence $A_r\in C^2(\Omega)$.
Differentiating $X_r(x,P(x,y))=y$ with respect to $y$ gives
\[D_pX_r(x,P(x,y))D_2P(x,y)=\mathbb I_d.\]
Hence 
\[
D_{12}A_r(x,y)
=-D_2P(x,y)
\] is invertible throughout $\Omega$.

Finally, the endpoint generating equations read
\[
\widetilde F^r\bigl(x,-D_1A_r(x,y)\bigr)
=\bigl(y,D_2A_r(x,y)\bigr).
\]
Differentiating with respect to each endpoint at
$(x_k,x_{k+r})$ for any direction $\xi\in\mathbb{R}^d$ gives
\[
D\widetilde F^r(x_k,p_k)
\begin{pmatrix}
\xi\\
-D_{11}A_r(x_k,x_{k+r})\,\xi
\end{pmatrix}
=
\begin{pmatrix}
0\\
D_{21}A_r(x_k,x_{k+r})\,\xi
\end{pmatrix},
\]
and
\[
D\widetilde F^r(x_k,p_k)
\begin{pmatrix}
0\\
-D_{12}A_r(x_k,x_{k+r})\,\xi
\end{pmatrix}
=
\begin{pmatrix}
\xi\\
D_{22}A_r(x_k,x_{k+r})\,\xi
\end{pmatrix}.
\]
Since $D_{12}A_r$ and $D_{21}A_r$ are invertible,
these identities give the asserted graph representations
of $G_{-r}(z_k)$ and $G_r(z_{k+r})$.
The representing matrices are symmetric because $A_r$ is $C^2$.
\end{proof}

\begin{lemma}\label{lemma:GreenSemiconcave}
Let $u\in C^0(\mathbb T^d)$
 be a weak K.A.M. solution for $S$ and let $(x_k)_{k\in\mathbb{Z}}$ be calibrated by $u$. Denote $p_k:=-D_1S(x_k,x_{k+1})$ and $z_k:=(\operatorname{pr}(x_k),p_k)$ for $k\in\mathbb Z$. Fix $k\in\mathbb Z$ and write
\[
G_+(z_k)
=
\left\{(\xi,L_k^+\xi):\xi\in\mathbb R^d\right\},
\qquad
L_k^+=(L_k^+)^T.
\]
Then, for every $\kappa>0$, there exists an open convex
neighborhood $W$ of $x_k$ such that
\[
x\longmapsto
u(x)-\frac12x^T(L_k^++\kappa\mathbb I_d)x
\]
is concave on $W$.
\end{lemma}

\begin{proof}
Fix $\kappa>0$.
By Lemma~\ref{lemma:DifferentialAr},
$D_{22}A_r(x_{k-r},x_k)$ represents $G_r(z_k)$, and hence
\[
D_{22}A_r(x_{k-r},x_k)\longrightarrow L_k^+
\qquad\text{as }r\to\infty.
\]
Choose $r\geq1$ such that
\[
D_{22}A_r(x_{k-r},x_k)
\preceq L_k^++\frac{\kappa}{2}\mathbb I_d.
\]
The same lemma and continuity of the second derivatives
provide bounded open convex neighborhoods
$I\ni x_{k-r}$ and $J\ni x_k$ such that
$A_r\in C^2(I\times J)$ and
\begin{equation}\label{eq:sharp-semiconcavity-action-bound}
D_{22}A_r(a,y)\preceq L_k^++\kappa\mathbb I_d,
\qquad (a,y)\in I\times J.
\end{equation}
Applying Lemma~\ref{lemma:LocalizationCalibrated} (i) to the
$u$-calibrated sequence
$(x_{k-r},\ldots,x_k,x_{k+1})$,
and shrinking $J$ to an open convex neighborhood $W$ of $x_k$,
we obtain
\[
u(y)=\inf_{a\in I}\{u(a)+A_r(a,y)\},
\qquad y\in W.
\]
For each $a\in I$, define
\[
f_a(y):=u(a)+A_r(a,y)-\frac12y^T(L_k^++\kappa\mathbb I_d)y,
\qquad y\in W.
\]
By \eqref{eq:sharp-semiconcavity-action-bound},
\[
D^2f_a(y)=D_{22}A_r(a,y)-(L_k^++\kappa\mathbb I_d)\preceq0.
\]
Thus every $f_a$ is concave on the convex set $W$.
Since
\[
u(y)-\frac12y^T(L_k^++\kappa\mathbb I_d)y=\inf_{a\in I}f_a(y)
\]
is finite, it is also concave.
\end{proof}

\begin{lemma}\emph{\cite[Propositions~3.3.1 and~3.3.10]{cannarsa2004semiconcave}}
\label{lemma:SemiconcaveInequality}
Let $W\subset\mathbb R^d$ be open and convex, and let
$K\in\operatorname{Sym}_d(\mathbb{R})$ be a symmetric $d\times d$ real matrix.
Suppose that $f\in C^0(W)$ and
\[
y\longmapsto f(y)-\frac12 y^TKy
\]
is concave on $W$.
Then, for $x\in W$ and $p\in\mathbb R^d$,
\[
p\in D^+f(x)
\quad\Longleftrightarrow\quad
f(y)\leq f(x)+\langle p,y-x\rangle
+\frac12(y-x)^TK(y-x),
\quad\forall y\in W.
\]
Consequently, if $p_j\in D^+f(y_j)$ for $j=1,2$, then
\[
\langle p_2-p_1,y_2-y_1\rangle
\leq (y_2-y_1)^TK(y_2-y_1).
\]
\end{lemma}

\begin{lemma}
\label{lemma:LipschitzForward}
Let $U,W\subset\mathbb R^d$ be open and convex, and let
\[
A\in C^2(U\times W),\qquad
u\in C^0(W),\qquad K\in\operatorname{Sym}_d(\mathbb{R}).
\]
Suppose that
\[
y\longmapsto u(y)-\frac12y^TKy
\]
is concave on $W$, and that there exist $\kappa>0$ and
$M\geq0$ such that
\[
D_{22}A(x,y)-K\succeq\kappa\mathbb I_d,
\qquad
\|D_{21}A(x,y)\|_{\mathrm{op}}\leq M
\]
for every $(x,y)\in U\times W$.

Assume that, for every $x\in U$, the supremum
\[
\sup_{y\in W}\{u(y)-A(x,y)\}
\]
is attained in $W$.

\begin{enumerate}
	\item [(i)] The maximizing point $$\operatorname*{argmax}_{y\in W}\{u(y)-A(x,y)\}$$  is unique. Denoting it by
$Y(x)$, we have
\[
\|Y(x_2)-Y(x_1)\|
\leq\frac{M}{\kappa}\|x_2-x_1\|,
\qquad x_1,x_2\in U.
\]
	\item [(ii)] The maximizing value is denoted by
\[
v(x):=\max_{y\in W}\{u(y)-A(x,y)\}.
\]
Then $v\in C_{\mathrm{loc}}^{1,1}(U)$ and
\begin{equation}
Dv(x)=-D_1A(x,Y(x)).
\label{eq:pinching-envelope-gradient}
\end{equation}
Moreover, for almost every $x\in U$,
\begin{equation}
\begin{aligned}
-D_{11}A
\preceq D^2v(x)
\preceq
-D_{11}A
+D_{12}A(D_{22}A-K)^{-1}D_{21}A,
\end{aligned}
\label{eq:pinching-envelope-hessian}
\end{equation}
where all derivatives of $A$ are evaluated at $(x,Y(x))$. If, in addition, there exists $N\geq0$ such that
\[
\|D_{11}A(x,y)\|_{\mathrm{op}}\leq N,
\qquad (x,y)\in U\times W,
\]
then $v\in C^{1,1}(U)$ and
\[
\|Dv(x_2)-Dv(x_1)\|
\leq
\left(N+\frac{M^2}{\kappa}\right)\|x_2-x_1\|,
\qquad x_1,x_2\in U.
\] \end{enumerate}

 \end{lemma}

\begin{proof}[Proof of (i).]
For fixed $x\in U$, the function
\[
u(y)-A(x,y)
=
\left(u(y)-\frac12y^TKy\right)
-
\left(A(x,y)-\frac12y^TKy\right)
\]
is strongly concave. Hence its maximizing point is unique.

Fix $x_1,x_2\in U$, and write
$
y_j=Y(x_j)$.
The maximizing property gives
\[
u(y)-u(y_j)\leq A(x_j,y)-A(x_j,y_j),
\qquad y\in W,
\]
so $D_2A(x_j,y_j)\in D^+u(y_j)$.
Lemma~\ref{lemma:SemiconcaveInequality} therefore yields
\begin{equation}
\langle D_2A(x_2,y_2)-D_2A(x_1,y_1),y_2-y_1\rangle
\leq(y_2-y_1)^TK(y_2-y_1).
\label{eq:pinching-supergradient}
\end{equation}
On the other hand, convexity of $W$ gives
\[
\begin{aligned}
&\left\langle
D_2A(x_2,y_2)-D_2A(x_2,y_1)-K(y_2-y_1),(y_2-y_1)
\right\rangle\\
&\qquad=
\int_0^1
(y_2-y_1)^T\bigl(D_{22}A(x_2,y_1+t(y_2-y_1))-K\bigr)(y_2-y_1)
\d t
\geq\kappa\|y_2-y_1\|^2.
\end{aligned}
\]
Combining this with \eqref{eq:pinching-supergradient},
we obtain
\[
\kappa\|y_2-y_1\|^2
\leq
-\left\langle
D_2A(x_2,y_1)-D_2A(x_1,y_1),y_2-y_1
\right\rangle.
\]
By convexity of $U$ and the bound on $D_{21}A$,
\[
\kappa\|y_2-y_1\|^2
\leq M\|x_2-x_1\|\,\|y_2-y_1\|.
\]
The asserted Lipschitz estimate follows.
\end{proof}

\begin{proof}[Proof of (ii).]
By (i),  the maximizing map
$Y$ is Lipschitz.
For $x,x+\xi\in U$, the maximizing inequalities give
\[
\begin{aligned}
-A(x+\xi,Y(x))+A(x,Y(x))
&\leq v(x+\xi)-v(x)\\
&\leq
-A(x+\xi,Y(x+\xi))+A(x,Y(x+\xi)).
\end{aligned}
\]
Since $A$ is $C^2$ and $Y$ is Lipschitz, both bounds equal
\[
-D_1A(x,Y(x))\cdot\xi+O(\|\xi\|^2)
\]
locally at $x$. This proves
\eqref{eq:pinching-envelope-gradient}.
Its right-hand side is locally Lipschitz, so
$v\in C_{\mathrm{loc}}^{1,1}(U)$.

We next establish the Hessian bounds.
Fix $x\in U$. In the following pointwise estimates,
all derivatives of $A$ are evaluated at $(x,Y(x))$.
We have
\[
D_{22}A-K\succ0,
\qquad
\|Y(x+\xi)-Y(x)\|=O(\|\xi\|).
\]
Since $D_2A\in D^+u(Y(x))$,
Lemma~\ref{lemma:SemiconcaveInequality} gives
\[
\begin{aligned}
u(Y(x+\xi))-u(Y(x))
\leq{}&
\langle D_2A,Y(x+\xi)-Y(x)\rangle\\
&+\frac12
[Y(x+\xi)-Y(x)]^TK[Y(x+\xi)-Y(x)].
\end{aligned}
\]

Using $D_{21}A=(D_{12}A)^T$ and completing the square,
we obtain
\begin{equation}\label{eq:pinching-matrix-energy}
\begin{aligned}
&-\xi^TD_{12}A[Y(x+\xi)-Y(x)]\\
&\quad\quad\quad\quad\quad-\frac12[Y(x+\xi)-Y(x)]^T
(D_{22}A-K)[Y(x+\xi)-Y(x)]\\
&\leq
\frac12\xi^TD_{12}A(D_{22}A-K)^{-1}D_{21}A\,\xi.
\end{aligned}
\end{equation}
Combining these inequalities with the Taylor expansion
of $A(x+\xi,Y(x+\xi))$ yields
\[
\begin{aligned}
v(x+\xi)-v(x)
\leq{}&
Dv(x)\cdot\xi+\frac12\xi^T
\bigl[-D_{11}A
+D_{12}A(D_{22}A-K)^{-1}D_{21}A\bigr]\xi+o(\|\xi\|^2).
\end{aligned}
\]
Using the fixed competitor $Y(x)$ gives
\[
\begin{aligned}
v(x+\xi)-v(x)
&\geq -A(x+\xi,Y(x))+A(x,Y(x))\\
&=Dv(x)\cdot\xi
-\frac12\xi^TD_{11}A\,\xi+o(\|\xi\|^2).
\end{aligned}
\]
Since $Dv$ is locally Lipschitz,, by Rademacher's theorem \cite[Section~3.1.2]{evans2015measure},  $v$ is twice
differentiable almost everywhere.
Comparing these bounds at such points proves
\eqref{eq:pinching-envelope-hessian}.
Finally, if $\|D_{11}A\|_{\mathrm{op}}\leq N$ on $U\times W$, then \eqref{eq:pinching-envelope-gradient} and the Lipschitz estimate for $Y$ imply
\[ \|Dv(x_2)-Dv(x_1)\| \leq \left(N+\frac{M^2}{\kappa}\right)\|x_2-x_1\|. \] This proves the last assertion.
\end{proof}

\begin{lemma}
\label{lemma:GreenRiccati}
Suppose that $(x_k)_{k\in\mathbb Z}$ is globally minimizing, and set
\[
p_k:=-D_1S(x_k,x_{k+1}),
\qquad
z_k:=(\operatorname{pr}(x_k),p_k).
\]
Write
\[
G_\pm(z_k)=\operatorname{graph}(L_k^\pm).
\]
Then, for every $r\geq1$,
\begin{align}
D_{11}A_r(x_k,x_{k+r})+L_k^-
&\succ0,
\label{eq:pinching-initial-gap}\\
D_{22}A_r(x_k,x_{k+r})-L_{k+r}^+
&\succ0.
\label{eq:pinching-terminal-gap}
\end{align}
Moreover, for each $\sigma\in\{-,+\}$,
\begin{equation}
L_k^\sigma
=
-D_{11}A_r
+
D_{12}A_r
\bigl(D_{22}A_r-L_{k+r}^\sigma\bigr)^{-1}
D_{21}A_r.
\label{eq:pinching-green-identity}
\end{equation}
Or equivalently, \begin{equation}
L_{k+r}^\sigma
=D_{22}A_r
-
D_{21}A_r
\bigl(D_{11}A_r+L_{k}^\sigma\bigr)^{-1}
D_{12}A_r,
\label{eq:pinching-green-identity-inverse}
\end{equation}
where all derivatives are evaluated at $(x_k,x_{k+r})$.
\end{lemma}

\begin{proof}
By Lemma~\ref{lemma:DifferentialAr},
$-D_{11}A_r(x_k,x_{k+r})$ represents $G_{-r}(z_{k})$.
The strict inequality $G_{-r}(z_{k})<G_-(z_{k})$
gives \eqref{eq:pinching-initial-gap}. By Lemma~\ref{lemma:DifferentialAr},
$D_{22}A_r(x_k,x_{k+r})$ represents $G_r(z_{k+r})$.
The strict inequality $G_+(z_{k+r})<G_r(z_{k+r})$
gives \eqref{eq:pinching-terminal-gap}. 
Since $L_{j}^-\preceq L_{j}^+$ for every $j\in\mathbb Z$, the matrices
$D_{22}A_r-L_{k+r}^\sigma$ and $ D_{11}A_r+L_{k}^\sigma $ are positive definite for
either choice of $\sigma$.

Fix $\sigma\in\{-,+\}$. Define the linear map $J:\mathbb R^d\to\mathbb R^d$ by
\[
J\xi
:=
D\pi_1(z_{k+r})\,DF^r(z_k)
\binom{\xi}{L_k^\sigma\xi}.
\]
By the invariance of $G_\sigma$,
\[
DF^r(z_k)
\binom{\xi}{L_k^\sigma\xi}
=
\binom{J\xi}
      {L_{k+r}^\sigma J\xi}.
\]
Differentiating the generating equations \eqref{eq:GeneratingEquationFiniteTime}: \[
p_k=-D_1A_r(x_k,x_{k+r}),
\qquad
p_{k+r}=D_2A_r(x_k,x_{k+r}).
\] yields\[
\begin{cases}
\delta p_k
=-D_{11}A_r\,\delta x_k-D_{12}A_r\,\delta x_{k+r},\\[2mm]
\delta p_{k+r}
=D_{21}A_r\,\delta x_k+D_{22}A_r\,\delta x_{k+r}.
\end{cases}
\]
Then,
\[
L_k^\sigma=-D_{11}A_r-D_{12}A_rJ,
\qquad
L_{k+r}^\sigma J=D_{21}A_r+D_{22}A_rJ.
\]
Thus
\[
J=
-\bigl(D_{22}A_r-L_{k+r}^\sigma\bigr)^{-1}D_{21}A_r.
\]
Substitution into the first identity proves
\eqref{eq:pinching-green-identity}. The proof of \eqref{eq:pinching-green-identity-inverse} is analogous.
\end{proof}

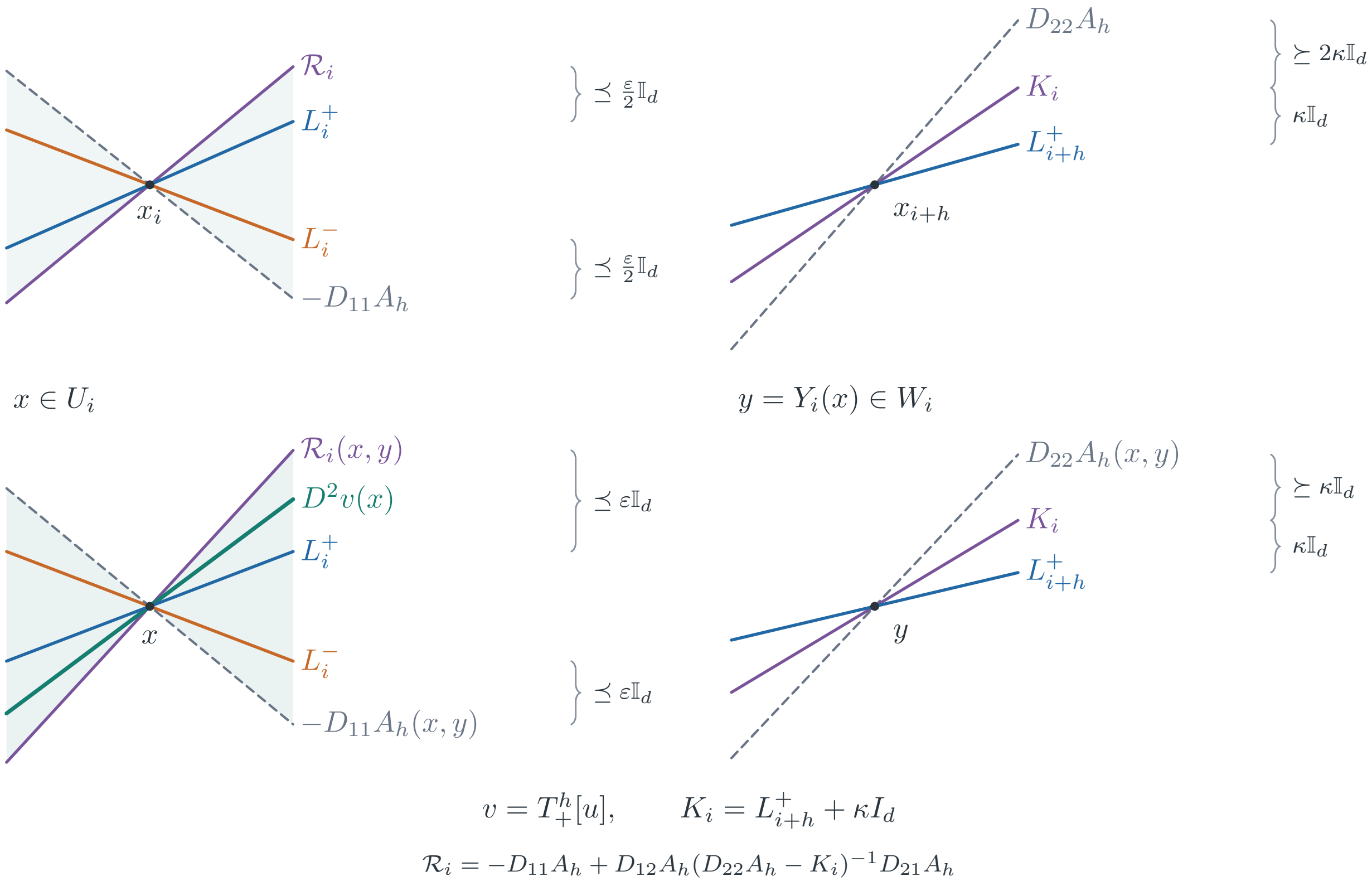
\begin{figure}[htbp]
\centering

\definecolor{pinplus}{HTML}{2268A5}
\definecolor{pinminus}{HTML}{C76828}
\definecolor{pinactual}{HTML}{157E71}
\definecolor{pinupper}{HTML}{79549B}
\definecolor{pinfinite}{HTML}{697586}
\definecolor{pintext}{HTML}{29343D}

\begin{adjustbox}{max width=\linewidth}
\begin{tikzpicture}[
  x=1cm,
  y=1cm,
  >=Stealth,
  line cap=round,
  every node/.style={
    font=\footnotesize,
    text=pintext,
    inner sep=2pt
  },
  pinplusline/.style={
    draw=pinplus,
    line width=1.05pt
  },
  pinminusline/.style={
    draw=pinminus,
    line width=1.05pt
  },
  pinfiniteline/.style={
    draw=pinfinite,
    line width=.8pt,
    densely dashed
  },
  pinupperline/.style={
    draw=pinupper,
    line width=1pt
  },
  pinactualline/.style={
    draw=pinactual,
    line width=1.35pt
  },
  pingap/.style={
    draw=pinfinite!80,
    line width=.55pt,
    decorate,
    decoration={brace,mirror,amplitude=3pt}
  }
]

\path[use as bounding box]
  (0,-8.5) rectangle (17,2.3);

\begin{scope}[shift={(2,0)}]
  \fill[pinactual!7]
    (0,0)--(1.7,1.4)--(1.7,-1.35)--cycle;
  \fill[pinactual!7]
    (0,0)--(-1.7,-1.4)--(-1.7,1.35)--cycle;

  \draw[pinupperline]
    (-1.7,-1.4)--(1.7,1.4)
    node[right,text=pinupper] {$\mathcal R_i$};

  \draw[pinplusline]
    (-1.7,-.75)--(1.7,.75)
    node[right,text=pinplus] {$L_i^+$};

  \draw[pinminusline]
    (-1.7,.65)--(1.7,-.65)
    node[right,text=pinminus] {$L_i^-$};

  \draw[pinfiniteline]
    (-1.7,1.35)--(1.7,-1.35)
    node[right,text=pinfinite] {$-D_{11}A_h$};

  \fill[pintext] (0,0) circle (1.5pt);
  \node[below=5pt] at (0,0) {$x_i$};
\end{scope}

\draw[pingap] (7,.75)--(7,1.4)
  node[midway,right=5pt,font=\scriptsize]
  {$\preceq\frac{\varepsilon}{2}\mathbb{I}_d$};

\draw[pingap] (7,-1.35)--(7,-.65)
  node[midway,right=5pt,font=\scriptsize]
  {$\preceq\frac{\varepsilon}{2}\mathbb{I}_d$};

\begin{scope}[shift={(10.6,0)}]
  \draw[pinfiniteline]
    (-1.7,-1.95)--(1.7,1.95)
    node[right,text=pinfinite] {$D_{22}A_h$};

  \draw[pinupperline]
    (-1.7,-1.15)--(1.7,1.15)
    node[right,text=pinupper] {$K_i$};

  \draw[pinplusline]
    (-1.7,-.48)--(1.7,.48)
    node[right,text=pinplus] {$L_{i+h}^+$};

  \fill[pintext] (0,0) circle (1.5pt);
  \node[below right=4pt] at (0,0) {$x_{i+h}$};
\end{scope}

\draw[pingap] (15.3,1.15)--(15.3,1.95)
  node[midway,right=5pt,font=\scriptsize]
  {$\succeq2\kappa \mathbb{I}_d$};

\draw[pingap] (15.3,.48)--(15.3,1.15)
  node[midway,right=5pt,font=\scriptsize]
  {$\kappa \mathbb{I}_d$};

  (8.3,-1.9)--(8.3,-2.6);

\begin{scope}[yshift=.8cm]
  \node[anchor=west] at (.3,-3.35)
    {$x\in U_i$};
  \node[anchor=west] at (8.9,-3.35)
    {$y=Y_i(x)\in W_i$};

  \begin{scope}[shift={(2,-5.8)}]
    \fill[pinactual!9]
      (0,0)--(1.7,1.85)--(1.7,-1.4)--cycle;
    \fill[pinactual!9]
      (0,0)--(-1.7,-1.85)--(-1.7,1.4)--cycle;

    \draw[pinupperline]
      (-1.7,-1.85)--(1.7,1.85)
      node[right,text=pinupper] {$\mathcal R_i(x,y)$};

    \draw[pinactualline]
      (-1.7,-1.27)--(1.7,1.27)
      node[right,text=pinactual] {$D^2v(x)$};

    \draw[pinplusline]
      (-1.7,-.65)--(1.7,.65)
      node[right,text=pinplus] {$L_i^+$};

    \draw[pinminusline]
      (-1.7,.65)--(1.7,-.65)
      node[right,text=pinminus] {$L_i^-$};

    \draw[pinfiniteline]
      (-1.7,1.4)--(1.7,-1.4)
      node[right,text=pinfinite] {$-D_{11}A_h(x,y)$};

    \fill[pintext] (0,0) circle (1.5pt);
    \node[below=6pt] at (0,0) {$x$};
  \end{scope}

  \draw[pingap] (7,-5.15)--(7,-3.95)
    node[midway,right=5pt,font=\scriptsize]
    {$\preceq\varepsilon \mathbb{I}_d$};

  \draw[pingap] (7,-7.2)--(7,-6.45)
    node[midway,right=5pt,font=\scriptsize]
    {$\preceq\varepsilon \mathbb{I}_d$};

  \begin{scope}[shift={(10.6,-5.8)}]
    \draw[pinfiniteline]
      (-1.7,-1.8)--(1.7,1.8)
      node[right,text=pinfinite] {$D_{22}A_h(x,y)$};

    \draw[pinupperline]
      (-1.7,-1.02)--(1.7,1.02)
      node[right,text=pinupper] {$K_i$};

    \draw[pinplusline]
      (-1.7,-.4)--(1.7,.4)
      node[right,text=pinplus] {$L_{i+h}^+$};

    \fill[pintext] (0,0) circle (1.5pt);
    \node[below right=4pt] at (0,0) {$y$};
  \end{scope}

  \draw[pingap] (15.3,-4.78)--(15.3,-4)
    node[midway,right=5pt,font=\scriptsize]
    {$\succeq\kappa \mathbb{I}_d$};

  \draw[pingap] (15.3,-5.4)--(15.3,-4.78)
    node[midway,right=5pt,font=\scriptsize]
    {$\kappa \mathbb{I}_d$};
\end{scope}

\node at (8.4,-7.42)
  {$v=T_+^h[u],\qquad K_i=L_{i+h}^++\kappa I_d$};

\node[font=\scriptsize] at (8.4,-8.06)
  {$\mathcal R_i=-D_{11}A_h
    +D_{12}A_h(D_{22}A_h-K_i)^{-1}D_{21}A_h$};

\end{tikzpicture}
\end{adjustbox}

\captionsetup{font=footnotesize,justification=centering}
\caption{Schematic illustration of Lemma~\ref{lemma:pinching}}
\label{fig:pinching}
\end{figure}

\begin{lemma}
\label{lemma:pinching}
Let $u\in C^0(\mathbb T^d)$ be a weak K.A.M.
solution for $S$, and let $(x_k)_{k\in\mathbb Z}$
be calibrated by $u$.
For every $k\in\mathbb Z$, set
\[
p_k:=-D_1S(x_k,x_{k+1}),
\qquad
z_k:=(\operatorname{pr}(x_k),p_k),
\]
and write
\[
G_\pm(z_k)
=
\{(\xi,L_k^\pm\xi):\xi\in\mathbb R^d\},
\qquad
L_k^\pm=(L_k^\pm)^T.
\]For every integer $n\geq 0$ and every $\varepsilon>0$, there exists an integer $h_0=h_0(\varepsilon,n)\geq1$ such that, for every
integer $h\geq h_0$, there are bounded open convex
neighborhoods $U_i$ of $x_i$, $0\leq i\leq n$,
such that the function
\[
v:=T_+^h[u]
\]
is a critical sub-action satisfying\[
v\leq u,
\qquad
v(x_k)=u(x_k),\qquad k\in\mathbb Z,
\]
and
\[
v\in C^{1,1}(U_i),
\qquad
L_i^--\varepsilon\mathbb I_d
\preceq D^2v(x)
\preceq L_i^++\varepsilon\mathbb I_d
\quad\text{for almost every }x\in U_i.
\]
The neighborhoods $U_i$ may depend on $h$.

\end{lemma}

\begin{proof}
By Lemma~\ref{lemma:CalibrationGlobalLocal}, the calibrated sequence is globally minimizing.
By Lemma~\ref{lemma:DifferentialAr} and the definition
of the Green bundles,
\begin{align}
-D_{11}A_r(x_k,x_{k+r})
&\longrightarrow L_k^-,
\label{eq:pinching-green-backward}\\
D_{22}A_r(x_{k-r},x_k)
&\longrightarrow L_k^+
\label{eq:pinching-green-forward}
\end{align}
in operator norm as $r\to+\infty$.

Fix $n\geq 0$ and $\varepsilon>0$.
By \eqref{eq:pinching-green-backward}, choose $h_0\geq1$
such that
\begin{equation}
D_{11}A_h(x_i,x_{i+h})+L_i^-\preceq
\frac{\varepsilon}{2}\mathbb{I}_d,
\qquad \forall \, 0\leq i\leq n\text{ and } h\geq h_0.
\label{eq:pinching-choice-h}
\end{equation}Fix an arbitrary integer $h\geq h_0$ and set
$v:=T_+^h[u]$.
All subsequent choices may depend on $h$. Since $u$ is a critical sub-action and $T_+$ preserves order,
\[
T_+^{h+1}[u]\leq T_+^h[u]\leq u.\]
Thus $v=T_+^h[u]$ is a critical sub-action.
Moreover, calibration gives
\[
u(x_k)
\geq v(x_k)
\geq u(x_{k+h})-A_h(x_k,x_{k+h})
=u(x_k).
\]
Hence
\[
v(x_k)=u(x_k), \qquad \forall  k\in\mathbb Z.
\]

At each reference pair $(x_i,x_{i+h})$,
Lemma~\ref{lemma:GreenRiccati}, with $\sigma=+$, gives
\[
-D_{11}A_h
+D_{12}A_h
(D_{22}A_h-L_{i+h}^+)^{-1}D_{21}A_h
=L_i^+,
\]
where all derivatives are evaluated at $(x_i,x_{i+h})$.
By \eqref{eq:pinching-terminal-gap}, the preceding
identity, and continuity of matrix inversion, we may
choose a common $\kappa>0$ sufficiently small such that,
setting
\[
K_i:=L_{i+h}^++\kappa\mathbb I_d,
\]
we have
\[
D_{22}A_h-K_i\succ 2\kappa I_d
\]
and
\[
-D_{11}A_h
+D_{12}A_h(D_{22}A_h-K_i)^{-1}D_{21}A_h
\prec L_i^++\frac{\varepsilon}{2}\mathbb I_d
\]
at every reference pair $(x_i,x_{i+h})$,
$0\leq i\leq n$.
Such a common choice is possible because the index
set is finite.
Using Lemma~\ref{lemma:DifferentialAr}, continuity,
and \eqref{eq:pinching-choice-h}, we then choose
bounded open convex neighborhoods
\[
O_i\ni x_i,
\qquad
W_i\ni x_{i+h},
\]
whose product closures lie in a region where $A_h$
is $C^2$, such that throughout $O_i\times W_i$,
\[
D_{22}A_h-K_i\succeq\kappa\mathbb I_d,
\]
\[
D_{11}A_h+ L_i^-\preceq\varepsilon\mathbb I_d,
\]
and
\[
-D_{11}A_h
+D_{12}A_h(D_{22}A_h-K_i)^{-1}D_{21}A_h
\preceq L_i^++\varepsilon\mathbb I_d.
\]
By Lemma~\ref{lemma:GreenSemiconcave}, shrinking
$W_i$ if necessary, we also have
\[
y\longmapsto u(y)-\frac12y^TK_i y
\quad\text{concave on }W_i.
\]

For each $0\leq i\leq n$, the sequence
\[
(x_{i-1},x_i,\ldots,x_{i+h})
\]
is calibrated by $u$.
Applying Lemma~\ref{lemma:LocalizationCalibrated}(ii)
with $r=h$ and $J=W_i$, and intersecting the resulting
neighborhood with $O_i$, we obtain a bounded open
convex neighborhood $U_i\subset O_i$ of $x_i$ such
that every sequence attaining $T_+^h[u](x)$,
with $x\in U_i$, has its terminal point in $W_i$.
Consequently,
\begin{equation}
v(x)=\max_{y\in W_i}\{u(y)-A_h(x,y)\},
\qquad x\in U_i.
\label{eq:pinching-local-envelope}
\end{equation}

Apply Lemma~\ref{lemma:LipschitzForward} to
\eqref{eq:pinching-local-envelope}, with $A=A_h$
and $K=K_i$.
Writing $Y_i(x)\in W_i$ for the unique maximizing
point, its Hessian estimate reads
\[
-D_{11}A_h
\preceq D^2v(x)
\preceq
-D_{11}A_h
+D_{12}A_h(D_{22}A_h-K_i)^{-1}D_{21}A_h
\]
for almost every $x\in U_i$, with all derivatives
evaluated at $(x,Y_i(x))$. Since the second derivatives of $A_h$ are bounded
on the chosen product neighborhoods, that lemma gives
$v\in C^{1,1}(U_i)$.
The matrix bounds on $O_i\times W_i$ therefore imply
\[
L_i^--\varepsilon\mathbb I_d
\preceq D^2v(x)
\preceq L_i^++\varepsilon\mathbb I_d
\]
almost everywhere on $U_i$. Since $h\geq h_0$ was arbitrary, the conclusion holds
for every such $h$.
\end{proof}

\begin{figure}[htbp]
\centering

\definecolor{pinplus}{HTML}{2268A5}
\definecolor{pinminus}{HTML}{C76828}
\definecolor{pinactual}{HTML}{157E71}
\definecolor{pinfinite}{HTML}{697586}
\definecolor{pintext}{HTML}{29343D}

\begin{adjustbox}{max width=\linewidth}
\begin{tikzpicture}[
  x=1cm,
  y=1cm,
  >=Stealth,
  line cap=round,
  every node/.style={
    font=\footnotesize,
    text=pintext,
    inner sep=2pt
  },
  pinplusline/.style={
    draw=pinplus,
    line width=1.05pt
  },
  pinminusline/.style={
    draw=pinminus,
    line width=1.05pt
  },
  pinfiniteline/.style={
    draw=pinfinite,
    line width=.8pt,
    densely dashed
  },
  pinactualline/.style={
    draw=pinactual,
    line width=1.35pt
  },
  pingap/.style={
    draw=pinfinite!80,
    line width=.55pt,
    decorate,
    decoration={brace,mirror,amplitude=3pt}
  }
]

\path[use as bounding box]
  (0,-8.55) rectangle (17,2.65);

\begin{scope}[shift={(2,.05)}]
  \fill[pinactual!7]
    (0,0)--(1.7,.95)--(1.7,-.78)--cycle;
  \fill[pinactual!7]
    (0,0)--(-1.7,-.95)--(-1.7,.78)--cycle;

  \draw[pinplusline]
    (-1.7,-.95)--(1.7,.95)
    node[right,text=pinplus] {$L_i^+$};

  \draw[pinactualline]
    (-1.7,-.12)--(1.7,.12)
    node[right,text=pinactual] {$R_i(Q)$};

  \draw[pinminusline]
    (-1.7,.78)--(1.7,-.78)
    node[right,text=pinminus] {$L_i^-$};

  \draw[pinfiniteline]
    (-1.7,1.6)--(1.7,-1.6)
    node[right,text=pinfinite]
    {$-D_{11}A_{n-i}(x_i,x_n)$};

  \fill[pintext] (0,0) circle (1.5pt);
  \node[below=6pt] at (0,0) {$x_i$};
\end{scope}

\begin{scope}[shift={(10.6,.05)}]
  \fill[pinactual!7]
    (0,0)--(1.7,.9)--(1.7,-.75)--cycle;
  \fill[pinactual!7]
    (0,0)--(-1.7,-.9)--(-1.7,.75)--cycle;

  \draw[pinfiniteline]
    (-1.7,-2.15)--(1.7,2.15)
    node[right,text=pinfinite]
    {$D_{22}A_{n-i}(x_i,x_n)$};

  \draw[pinplus!55,densely dashed,line width=.7pt]
    (-1.7,-1.48)--(1.7,1.48)
    node[right,text=pinplus!75!black]
    {$L_n^++\kappa \mathbb{I}_d$};

  \draw[pinplusline]
    (-1.7,-.9)--(1.7,.9)
    node[right,text=pinplus] {$L_n^+$};

  \draw[pinactualline]
    (-1.7,-.08)--(1.7,.08)
    node[right,text=pinactual] {$Q$};

  \draw[pinminusline]
    (-1.7,.75)--(1.7,-.75)
    node[right,text=pinminus] {$L_n^-$};

  \draw[pinminus!55,densely dashed,line width=.7pt]
    (-1.7,1.35)--(1.7,-1.35)
    node[right,text=pinminus!75!black]
    {$L_n^--\kappa \mathbb{I}_d$};

  \fill[pintext] (0,0) circle (1.5pt);
  \node[below=6pt] at (0,0) {$x_n$};
\end{scope}

\draw[->,pintext,line width=.8pt]
  (5.9,1.95)--(8.5,1.95)
  node[midway,above=5pt]
    {$DF^{n-i}(z_i)$}
  node[midway,below=5pt,font=\scriptsize]
    {$\xi\longmapsto J_i(Q)\xi$};

\draw[pingap] (15.35,1.53)--(15.35,2.2)
  node[midway,right=5pt,font=\scriptsize]
  {$\succeq2\kappa \mathbb{I}_d$};

\draw[pingap] (15.35,.95)--(15.35,1.53)
  node[midway,right=5pt,font=\scriptsize]
  {$\kappa \mathbb{I}_d$};

\draw[pingap] (15.35,-1.3)--(15.35,-.7)
  node[midway,right=5pt,font=\scriptsize]
  {$\kappa \mathbb{I}_d$};

\node[anchor=west] at (.3,-2.9)
  {$x\in U_i$};

\begin{scope}[shift={(2,-5.35)}]
  \draw[pinplusline]
    (-1.7,-.95)--(1.7,.95)
    node[right,text=pinplus] {$L_i^+$};

  \draw[pinminusline]
    (-1.7,.78)--(1.7,-.78)
    node[right,text=pinminus] {$L_i^-$};

  \fill[pintext] (0,0) circle (1.5pt);
  \node[below=6pt] at (0,0) {$x$};
\end{scope}

\draw[->,pintext,line width=.8pt]
  (5.9,-5.35)--(8.5,-5.35)
  node[midway,above=5pt] {$T_i$};

\node[anchor=west] at (8.9,-2.9)
  {$y=T_i(x)\in W$};

\begin{scope}[shift={(10.6,-5.35)}]
  \fill[pinactual!7]
    (0,0)--(1.7,1.48)--(1.7,-1.35)--cycle;
  \fill[pinactual!7]
    (0,0)--(-1.7,-1.48)--(-1.7,1.35)--cycle;

  \draw[pinfiniteline]
    (-1.7,-2.15)--(1.7,2.15)
    node[right,text=pinfinite]
    {$D_{22}A_{n-i}(x,y)$};

  \draw[pinplus!55,densely dashed,line width=.7pt]
    (-1.7,-1.48)--(1.7,1.48)
    node[right,text=pinplus!75!black]
    {$L_n^++\kappa \mathbb{I}_d$};

  \draw[pinplusline]
    (-1.7,-.9)--(1.7,.9)
    node[right,text=pinplus] {$L_n^+$};

  \draw[pinactualline]
    (-1.7,-.12)--(1.7,.12)
    node[right,text=pinactual]
    {$D^2v(y)\ \text{(a.e.)}$};

  \draw[pinminusline]
    (-1.7,.75)--(1.7,-.75)
    node[right,text=pinminus] {$L_n^-$};

  \draw[pinminus!55,densely dashed,line width=.7pt]
    (-1.7,1.35)--(1.7,-1.35)
    node[right,text=pinminus!75!black]
    {$L_n^--\kappa \mathbb{I}_d$};

  \fill[pintext] (0,0) circle (1.5pt);
  \node[below=6pt] at (0,0) {$y$};
\end{scope}

\draw[pingap] (15.35,-3.87)--(15.35,-3.2)
  node[midway,right=5pt,font=\scriptsize]
  {$\succeq\kappa \mathbb{I}_d$};

\draw[pingap] (15.35,-4.45)--(15.35,-3.87)
  node[midway,right=5pt,font=\scriptsize]
  {$\kappa \mathbb{I}_d$};

\draw[pingap] (15.35,-6.7)--(15.35,-6.1)
  node[midway,right=5pt,font=\scriptsize]
  {$\kappa \mathbb{I}_d$};

\node[font=\scriptsize] at (8.4,-8.13)
  {$J_i(Q)=-(D_{22}A_{n-i}-Q)^{-1}D_{21}A_{n-i},
    \qquad
    R_i(Q)=-D_{11}A_{n-i}-D_{12}A_{n-i}J_i(Q)$};

\end{tikzpicture}
\end{adjustbox}

\captionsetup{font=footnotesize,justification=centering}
\caption{Schematic illustration of Proposition~\ref{prop:RelativeSecants}.}
\label{fig:relative-secants}
\end{figure}
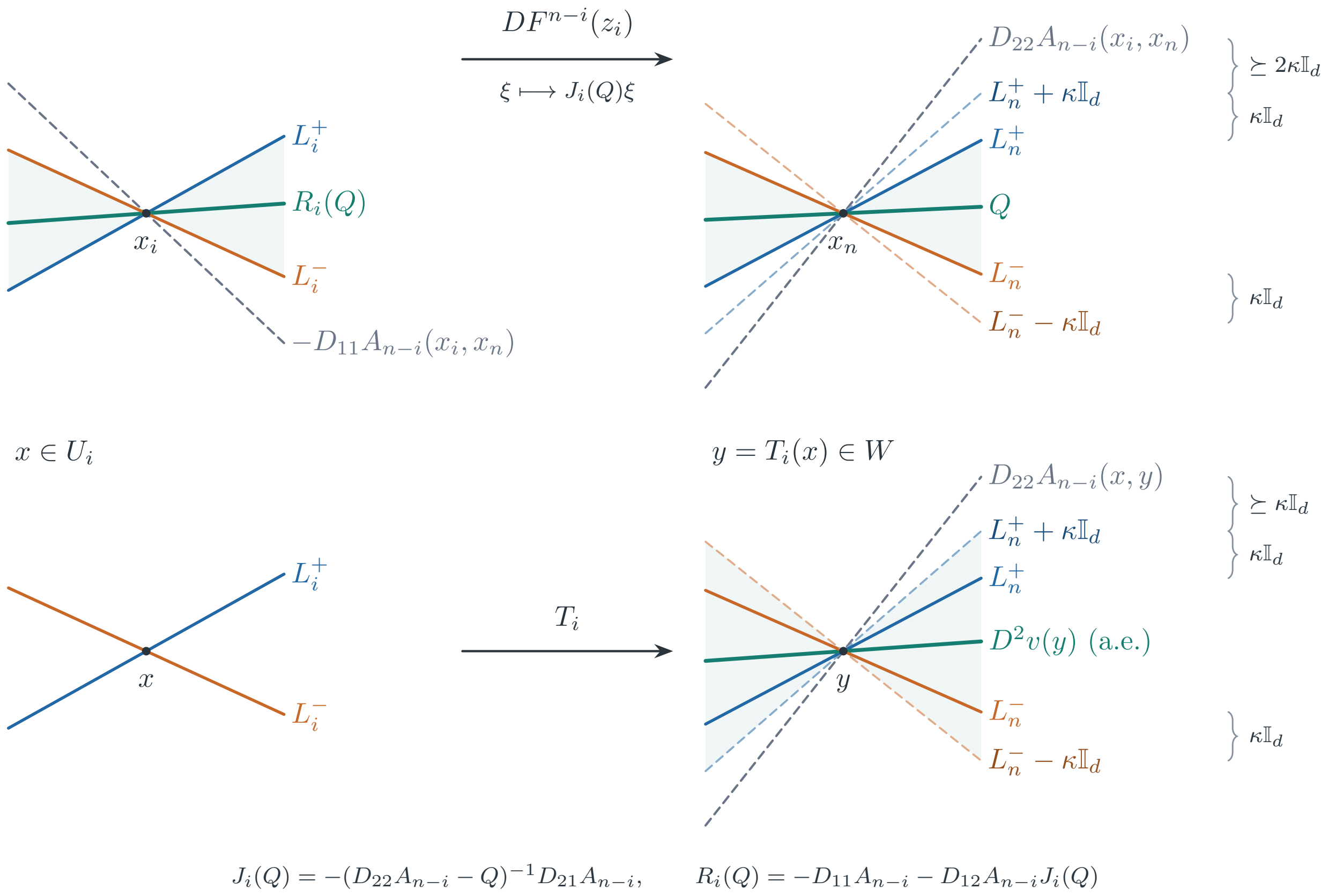

\begin{proposition}
\label{prop:RelativeSecants}
Let $u\in C^0(\mathbb T^d)$ be a backward weak K.A.M.
solution for $S$, and let $(x_k)_{k\in\mathbb Z}$
be calibrated by $u$.
For every $k\in\mathbb Z$, set
\[
p_k:=-D_1S(x_k,x_{k+1}),
\qquad
z_k:=(\operatorname{pr}(x_k),p_k),
\]
and write
\[
G_\pm(z_k)=\operatorname{graph}(L_k^\pm),
\qquad
L_k^\pm=(L_k^\pm)^T.
\]

For $n\geq1$, we set
\[
\mathcal K_n
:=
\left\{
Q\in\operatorname{Sym}_d(\mathbb R):
L_n^-\preceq Q\preceq L_n^+
\right\}.
\]
For $Q\in\mathcal K_n$ and $0\leq i<n$, define
\[
J_i(Q)
:=
-\bigl(D_{22}A_{n-i}(x_i,x_n)-Q\bigr)^{-1}
D_{21}A_{n-i}(x_i,x_n).
\]
These matrices are well defined and invertible.
In particular,
\[
\lambda_i
:=
\min_{\substack{Q\in\mathcal K_n\\ \|\xi\|=1}}
\|J_i(Q)\xi\|>0,
\qquad
M_i
:=
\max_{Q\in\mathcal K_n}
\|J_i(Q)\|_{\mathrm{op}}<\infty.
\]

For every integer $n\geq 1$ and every $0<\theta<1$, there exists an integer
$h_1=h_1(\theta,n)\geq1$ such that, for every integer $h\geq h_1$,
there are bounded open convex neighborhoods
$W$ of $x_n$ and $U_i$ of $x_i$, $0\leq i<n$,
such that the function 
\[
v:=T_+^h[u]
\]
is a critical sub-action satisfying
\[
v\leq u,
\qquad
v(x_k)=u(x_k),
\qquad k\in\mathbb Z,
\]
and
\[
v\in C^{1,1}(W),
\qquad
T_+^{n-i}[v]\in C^{1,1}(U_i),
\qquad 0\leq i<n.
\]

For each $0\leq i<n$ and $x\in U_i$, there is a
unique maximizing point $T_i(x)\in W$ such that
\[
\{T_i(x)\}
=
\operatorname*{argmax}_{y\in\mathbb R^d}
\{v(y)-A_{n-i}(x,y)\}.
\]
Moreover,
\[
T_i(x_i)=x_n,
\]
and
\[
\widetilde F^{n-i}
\bigl(x,D(T_+^{n-i}[v])(x)\bigr)
=
\bigl(T_i(x),Dv(T_i(x))\bigr),
\qquad x\in U_i.
\]

For every $x,x'\in U_i$, there exists
$Q\in\mathcal K_n$ such that
\[
\|T_i(x)-T_i(x')-J_i(Q)(x-x')\|
\leq
\theta\lambda_i\|x-x'\|.
\]
Consequently,
\[
(1-\theta)\lambda_i\|x-x'\|
\leq
\|T_i(x)-T_i(x')\|
\leq
(M_i+\theta\lambda_i)\|x-x'\|.
\]
The neighborhoods $W$ and $U_i$ may depend on $h$.
\end{proposition}

\begin{proof}
Fix $n\geq1$ and $0<\theta<1$.
For $0\leq i<n$, by Lemmas~\ref{lemma:DifferentialAr}
and~\ref{lemma:GreenRiccati},
\[
\det D_{21}A_{n-i}(x_i,x_n)\neq0,
\qquad
D_{22}A_{n-i}(x_i,x_n)-L_n^+\succ0.
\]
Thus
\[
J_i(Q)=-(D_{22}A_{n-i}(x_i,x_n)-Q)^{-1}D_{21}A_{n-i}(x_i,x_n)
\]
is well defined and invertible for every
$Q\in\mathcal K_n$.
Compactness of $\mathcal K_n$ gives
$\lambda_i>0$ and $M_i<\infty$.
We claim that there exists $\kappa>0$ sufficiently small so that \begin{enumerate}
	\item [(a)] $D_{22}A_{n-i}(x_i,x_n)-L_n^+\succeq 3\kappa\mathbb{I}_d$;
	\item [(b)] for any $C\in \operatorname{Mat}_{d}(\mathbb{R})$, $E\in \operatorname{Sym}_{d}(\mathbb{R})$ and $Q^\prime\in \operatorname{Sym}_{d}(\mathbb{R})$ satisfying $$\|D_{21}A_{n-i}(x_i,x_n)-C\|_{\mathrm{op}}<\kappa,$$ $$\|D_{22}A_{n-i}(x_i,x_n)-E\|_{\mathrm{op}}<\kappa,$$
	and $$L_n^--\kappa\mathbb I_d
\preceq Q^\prime\preceq
L_n^++\kappa\mathbb I_d,$$
there exists  $Q\in\mathcal K_n$ such that  \begin{equation}
\left\|
-(E-Q^\prime)^{-1}C-J_i(Q)
\right\|_{\mathrm{op}}
\leq\theta\lambda_i.
\label{eq:relative-secants-delta}
\end{equation}
\end{enumerate}


Part (a) is immediate. Under (a) and the assumptions in (b), we have
\[
E-Q^\prime
\succeq
D_{22}A_{n-i}(x_i,x_n)-L_n^+
-2\kappa\mathbb I_d
\succeq\kappa\mathbb I_d.
\]
Thus the inverse appearing in (b) is well defined. Fix $0\leq i<n$.
We show that (b) holds for all sufficiently small
$\kappa>0$. Suppose otherwise.
There would exist a sequence $\kappa_j\downarrow0$ and matrices
$C_j,E_j,Q_j$ satisfying 
$$\|D_{21}A_{n-i}(x_i,x_n)-C_j\|_{\mathrm{op}}<\kappa_j,$$ 
$$\|D_{22}A_{n-i}(x_i,x_n)-E_j\|_{\mathrm{op}}<\kappa_j,$$
	and 
	$$L_n^--\kappa_j\mathbb I_d
\preceq Q_j\preceq
L_n^++\kappa_j\mathbb I_d,$$
but
\[
\left\|
-(E_j-Q_j)^{-1}C_j-J_{i}(Q)
\right\|_{\mathrm{op}}
>\theta\lambda_{i}
\qquad\text{for every }Q\in\mathcal K_n.
\]
Since there are only finitely many indices, we can let $i$ be fixed.
Then
\[
C_j\longrightarrow D_{21}A_{n-i}(x_i,x_n),
\qquad
E_j\longrightarrow D_{22}A_{n-i}(x_i,x_n).
\]
And $(Q_j)_{j\in\mathbb N}$ is bounded.
Passing to a subsequence, we may assume that
$Q_j\to Q_*$. Then $Q_*\in\mathcal K_n$.

Continuity of matrix inversion yields
\[
-(E_j-Q_j)^{-1}C_j
\longrightarrow
-(D_{22}A_{n-i}(x_i,x_n)-Q_*)^{-1}D_{21}A_{n-i}(x_i,x_n)=
J_i(Q_*).
\]
This contradicts the preceding strict inequality
with $Q=Q_*$, because $\theta\lambda_i>0$. Since there are only finitely many indices, we may
choose a common $\kappa>0$ such that both (a) and (b)
hold for every $0\leq i<n$.

Apply Lemma~\ref{lemma:pinching} with $(x_{n+k})_{k\in\mathbb{Z}}$ in place of $(x_k)_{k\in\mathbb{Z}}$, $\kappa$ in
place of $\varepsilon$ and $0$ in
place of $n$, and let $h_0(\kappa, 0)$ be the resulting
integer. Set $h_1(\theta,n):=h_0(\kappa,0)$.
Fix any integer $h\geq h_1(\theta,n)$ and set
\[
v:=T_+^h[u].
\]
Then $v$ is a critical sub-action with $v\leq u$, and on some
bounded open convex neighborhood $\mathcal{U}_0$ of $x_n$,
\begin{equation}\label{eq:HessianBound}
	v\in C^{1,1}(\mathcal{U}_0),
\qquad
L_n^--\kappa\mathbb I_d
\preceq D^2v(x)
\preceq L_n^++\kappa\mathbb I_d
\quad\text{for almost every }x\in \mathcal{U}_0.
\end{equation}
And $v(x_k)=u(x_k)$ for every $k$, so the reference
sequence is also calibrated by $v$.

By Lemma~\ref{lemma:DifferentialAr} and continuity,
choose bounded open convex neighborhoods
\[
O_i\ni x_i,
\qquad
W\ni x_n,
\qquad
W\subset \mathcal{U}_0,
\]
whose product closures lie in the corresponding
$C^2$ neighborhoods of $A_{n-i}$, such that
\begin{equation}\label{eq:LocalBound}
\|D_{21}A_{n-i}(x,y)-D_{21}A_{n-i}(x_{i},x_n)\|_{\mathrm{op}}<\kappa,
\qquad
\|D_{22}A_{n-i}(x,y)-D_{22}A_{n-i}(x_i,x_n)\|_{\mathrm{op}}<\kappa	
\end{equation}
throughout $O_i\times W$.
We have
\[
D_{22}A_{n-i}(x,y)
-(L_n^++\kappa\mathbb I_d)
\succeq\kappa\mathbb I_d
\qquad\text{on }O_i\times W.
\]
The Hessian bound \eqref{eq:HessianBound} on $v$ also implies that
\[
y\longmapsto
v(y)-\frac12y^T(L_n^++\kappa\mathbb I_d)y
\]
is concave on $W$.

Apply Lemma~\ref{lemma:LocalizationCalibrated}(ii)
to $v$ and the calibrated sequence
$(x_{i-1},x_i,\ldots,x_n)$.
After intersecting the resulting neighborhood with
$O_i$, we obtain a bounded open convex neighborhood
$U_i$ of $x_i$ such that every maximizing terminal
point lies in $W$.
Consequently,
\[
T_+^{n-i}[v](x)
=
\max_{y\in W}\{v(y)-A_{n-i}(x,y)\},
\qquad x\in U_i.
\]
Lemma~\ref{lemma:LipschitzForward} gives a unique
Lipschitz maximizing map $T_i:U_i\to W$ and
\[
D(T_+^{n-i}[v])(x)
=
-D_1A_{n-i}(x,T_i(x)).
\]
Since the second derivatives of $A_{n-i}$ are bounded
on $O_i\times W$, the final assertion of the same
lemma yields
\[
T_+^{n-i}[v]\in C^{1,1}(U_i).
\]
Calibration by $v$ and uniqueness imply $T_i(x_i)=x_n$.
Since $v$ is differentiable on $W$, the maximizing
condition yields 
\begin{equation}\label{eq:MaximizingCondition}
	Dv(T_i(x))
=
D_2A_{n-i}(x,T_i(x)).
\end{equation}
The generating equations therefore give
\[
\widetilde F^{n-i}
\bigl(x,D(T_+^{n-i}[v])(x)\bigr)
=
\bigl(T_i(x),Dv(T_i(x))\bigr).
\]

Fix $x,x'\in U_i$.
By Lemma~\ref{lemma:MatrixSecants}, there exists
$Q^\prime$ satisfying $$L_n^--\kappa\mathbb I_d
\preceq Q^\prime\preceq
L_n^++\kappa\mathbb I_d$$ such that
\begin{equation}
Dv(T_i(x))-Dv(T_i(x'))
=
Q^\prime\bigl(T_i(x)-T_i(x')\bigr).
\label{eq:relative-secants-graph}
\end{equation}
Using the maximizing condition \eqref{eq:MaximizingCondition}
and integrating the differential of $D_2A_{n-i}$
along the segment joining
$(x',T_i(x'))$ to $(x,T_i(x))$, we obtain
\[
Q^\prime\bigl(T_i(x)-T_i(x')\bigr)
=
C(x-x')+E\bigl(T_i(x)-T_i(x')\bigr),
\]
where $C$ and $E$ are the averages of
$D_{21}A_{n-i}$ and $D_{22}A_{n-i}$ along this segment.
Since $U_i\times W$ is convex, the segment lies in
$U_i\times W$.
The local bounds \eqref{eq:LocalBound} on these derivatives therefore
ensure that $C$ and $E$ satisfy the conditions
preceding \eqref{eq:relative-secants-delta}.

In particular, $E-Q^\prime$ is positive definite, and
\[
T_i(x)-T_i(x')
=
-(E-Q^\prime)^{-1}C(x-x').
\]
Applying \eqref{eq:relative-secants-delta}, we find
$Q\in\mathcal K_n$ such that
\[
\|T_i(x)-T_i(x')-J_i(Q)(x-x')\|
\leq\theta\lambda_i\|x-x'\|.
\]
The two-sided Lipschitz estimate follows from the
triangle inequality and the definitions of
$\lambda_i$ and $M_i$.
\end{proof}

\subsection{Miscellaneous}

We collect several auxiliary facts used in the localization,
regularity, and orbit-selection arguments below.

\paragraph*{Localization of minimizers.}
We first record the stability of a unique global minimizer
under small changes in the parameter and uniformly small
perturbations of the objective function.

\begin{lemma}
\label{lemma:Localization}
Let $O\subset\mathbb R^d$ be open, let $x_*\in O$, and let
\[
\Phi:O\times\mathbb R^m\longrightarrow\mathbb R
\]
be continuous.
Assume that $\Phi(x,y)$ is coercive in $y$, uniformly for
$x$ in a neighborhood $O_0$ of $x_*$:
\[
\lim_{R\to+\infty}
\inf_{\substack{x\in O_0\\ |y|\geq R}}
\Phi(x,y)=+\infty.
\]
Suppose that $y_*$ is the unique global minimizer of
$\Phi(x_*,\cdot)$.

Then, for every open neighborhood $W$ of $y_*$, there
exist a neighborhood $U$ of $x_*$ and $\eta>0$ such that
\[
\varnothing\neq
\operatorname*{argmin}_{y\in\mathbb R^m}
\{\Phi(x,y)+g(y)\}
\subset W
\]
whenever $x\in U$ and $g$ is continuous with
$\|g\|_\infty<\eta$.
\end{lemma}

\begin{proof}
Coercivity and continuity imply that the minimum is attained
for every $x$ sufficiently close to $x_*$ and every bounded
continuous $g$.

Suppose that the assertion is false. Then there exist sequences
\[
x_\nu\longrightarrow x_*,
\qquad
\|g_\nu\|_\infty\longrightarrow0,
\]
and global minimizers $y_\nu\notin W$ of
\[
y\longmapsto\Phi(x_\nu,y)+g_\nu(y).
\]
Comparison with $y_*$ gives
\[
\Phi(x_\nu,y_\nu)
\leq
\Phi(x_\nu,y_*)+2\|g_\nu\|_\infty.
\]
The right-hand side is bounded. Uniform coercivity therefore
implies that $(y_\nu)$ is bounded.
After passing to a subsequence, we may assume that
\[
y_\nu\longrightarrow\bar y.
\]
Passing to the limit in the preceding inequality yields
\[
\Phi(x_*,\bar y)\leq\Phi(x_*,y_*).
\]
Thus $\bar y$ is a global minimizer of $\Phi(x_*,\cdot)$.
By uniqueness, $\bar y=y_*$.
Since $W$ is an open neighborhood of $y_*$, this
contradicts $y_\nu\notin W$.
\end{proof}

\paragraph*{Matrix secants.}
The following lemma is a consequence of the generalized
mean value theorem for locally Lipschitz mappings; see
\cite[p.~230]{dontchev2014implicit}.
We include a short proof by mollification.

\begin{lemma}
\label{lemma:MatrixSecants}
Let $W\subset\mathbb R^d$ be open and convex, and let
$\mathcal K\subset\operatorname{Sym}_d(\mathbb R)$ be
nonempty, compact, and convex.
Suppose that $f\in C_{\mathrm{loc}}^{1,1}(W)$ and
\[
D^2f(x)\in\mathcal K
\qquad\text{for almost every }x\in W.
\]
Then, for every $x,x'\in W$, there exists
$Q\in\mathcal K$ such that
\[
Df(x)-Df(x')=Q(x-x').
\]
\end{lemma}

\begin{proof}
Mollify $f$ in a neighborhood of the compact segment
$[x',x]\subset W$.
Since $\mathcal K$ is closed and convex, the
mollifications satisfy
\[
D^2f_\epsilon(z)\in\mathcal K,
\qquad z\in[x',x],
\]
for every sufficiently small $\epsilon>0$.
Consequently,
\[
Df_\epsilon(x)-Df_\epsilon(x')
=Q_\epsilon(x-x'),
\qquad
Q_\epsilon
:=
\int_0^1D^2f_\epsilon(x'+t(x-x'))\,dt
\in\mathcal K.
\]
By compactness, a subsequence of $Q_\epsilon$ converges
to some $Q\in\mathcal K$.
Since $Df_\epsilon\to Df$ locally uniformly, passing
to the limit proves the assertion.
\end{proof}

\paragraph*{Selecting an isolated pair.}
The next lemma selects two points of a finite subset of the line
and an interval containing exactly those points, while remaining
inside a prescribed neighborhood. This lemma is a variant of
\cite[Lemma~5.2]{Contreras2015Generic} ; see also
\cite[Remarque~6.3.3]{Arnaud1998}.
We include a short proof allowing the inner radius
to be $\rho/3$ instead of $\rho/12$.

\begin{lemma}
\label{lemma:FiniteReturn}
Let $Y\subset\mathbb R^m$ be finite, let $\rho>0$, and
suppose that $Y\cap B(0,\rho/3)$ contains at least two
distinct points.
Then there are distinct $a,b\in Y$ such that, setting
$d:=\|a-b\|$ and
\[
\mathcal U
:=
\left\{
z\in\mathbb R^m:
\operatorname{dist}(z,[a,b])<\frac d3
\right\},
\]
we have
\[
\mathcal U\subset B(0,\rho),
\qquad
\mathcal U\cap Y=\{a,b\}.
\]
\end{lemma}

\begin{proof}
Choose $a_0,b_0\in Y\cap B(0,\rho/3)$ with $a_0\neq b_0$,
and set $d_0:=\|a_0-b_0\|<2\rho/3$.
Given a pair $a_k,b_k$ of distance $d_k$, stop if its
associated tubular neighborhood contains no third
point of $Y$.
Otherwise, choose such a point $c$ and replace the
pair by $c$ and the nearer endpoint.

Orthogonal projection onto $[a_k,b_k]$ gives
\[
0<d_{k+1}
<
\sqrt{\frac14+\frac19}\,d_k
=
\frac{\sqrt{13}}6\,d_k
<
\frac23d_k.
\]
Indeed, if the projection lies in the interior of the
segment, its distance to the nearer endpoint is at most
$d_k/2$, while the perpendicular distance is less than
$d_k/3$.
If the projection is an endpoint, the distance to that
endpoint is less than $d_k/3$.
Since only finitely many positive distances occur
between points of $Y$, the process terminates at some
step $N$.

By convexity of the $d_k/3$-neighborhood of $[a_k,b_k]$, each new segment lies in the
$d_k/3$-neighborhood of the preceding segment.
Since $[a_0,b_0]\subset B(0,\rho/3)$, induction gives
\[
[a_k,b_k]
\subset
B\left(
0,\frac{\rho}{3}+\frac13\sum_{j=0}^{k-1}d_j
\right).
\]
Consequently, the final tubular neighborhood satisfies
\[
\mathcal U
\subset
B\left(
0,\frac{\rho}{3}+\frac13\sum_{k=0}^{N}d_k
\right)
\subset
B\left(0,\frac{\rho}{3}+d_0\right)
\subset B(0,\rho),
\]
where we used
\[
\frac13\sum_{k=0}^{N}d_k
\leq
\frac{d_0}{3}\sum_{k=0}^{\infty}
\left(\frac23\right)^k
=d_0.
\]
The stopping condition gives
$\mathcal U\cap Y=\{a_N,b_N\}$, completing the proof.
\end{proof}

\paragraph*{An almost-everywhere chain rule.}
We also record a chain rule for a locally Lipschitz function
composed with a continuously differentiable map satisfying
an almost-everywhere full-rank condition.

\begin{lemma}
\label{lemma:ChainRule}
Let $\Omega\subset\mathbb R^m$ and $U\subset\mathbb R^n$
be open sets, with $m\ge n$.
Suppose that $f:U\to\mathbb R^k$ is locally Lipschitz
and that $\Xi:\Omega\to U$ is of class $C^1$, with
\[
\operatorname{rank}D\Xi(z)=n
\qquad\text{for almost every }z\in\Omega.
\]
Then $f\circ\Xi$ is locally Lipschitz and
\[
D(f\circ\Xi)(z)=Df(\Xi(z))D\Xi(z)
\qquad\text{for almost every }z\in\Omega.
\]
\end{lemma}

\begin{proof}
By the coarea formula and the full-rank assumption,
the inverse image under $\Xi$ of any Lebesgue-null subset
of $U$ is a Lebesgue-null subset of $\Omega$.
Combining this observation with Rademacher's theorem
and the ordinary chain rule proves the derivative formula;
see \cite[Section~3.1.2, Theorem~2, and
Section~3.4.2, Theorem~1]{EvansGariepy1992}.
The local Lipschitz continuity of $f\circ\Xi$ follows
from that of $f$ and the $C^1$ regularity of $\Xi$.
\end{proof}

\paragraph*{Excluding short returns.}
Finally, the absence of a return to a point during a fixed finite
time interval persists on a sufficiently small neighborhood.
This gives a lower bound on the time between two visits
to that neighborhood.

\begin{lemma}
\label{lemma:NoShortReturns}
Let $F:X\to X$ be a continuous map on a Hausdorff space.
Let $z\in X$ and $n\ge1$ satisfy
\[
F^k(z)\ne z,
\qquad 1\le k\le n.
\]
Then there exists an open neighborhood $\mathcal O$ of $z$
such that
\[
\mathcal O\cap F^k(\mathcal O)=\varnothing,
\qquad 1\le k\le n.
\]
Consequently, if two points on the same forward orbit satisfy
\[
F^\ell(\zeta),F^j(\zeta)\in\mathcal O,
\qquad 0\le\ell<j,
\]
then $j-\ell>n$.
\end{lemma}

\begin{proof}
Fix $1\le k\le n$.
Since $z\ne F^k(z)$ and $X$ is Hausdorff, there exist
disjoint open neighborhoods $A_k$ of $z$ and $B_k$ of
$F^k(z)$.
Set
\[
\mathcal O_k:=A_k\cap(F^k)^{-1}(B_k).
\]
Continuity of $F^k$ implies that $\mathcal O_k$ is an
open neighborhood of $z$.
Moreover,
\[
\mathcal O_k\subset A_k,
\qquad
F^k(\mathcal O_k)\subset B_k,
\]
and hence
\[
\mathcal O_k\cap F^k(\mathcal O_k)=\varnothing.
\]

The finite intersection
\[
\mathcal O:=\bigcap_{k=1}^{n}\mathcal O_k
\]
is an open neighborhood of $z$.
For every $1\le k\le n$,
\[
\mathcal O\cap F^k(\mathcal O)
\subset
\mathcal O_k\cap F^k(\mathcal O_k)
=\varnothing.
\]

Finally, suppose that
$F^\ell(\zeta),F^j(\zeta)\in\mathcal O$ with $\ell<j$.
If $1\le j-\ell\le n$, then
\[
F^j(\zeta)
=
F^{j-\ell}\bigl(F^\ell(\zeta)\bigr)
\in
\mathcal O\cap F^{j-\ell}(\mathcal O),
\]
a contradiction.
Therefore $j-\ell>n$.
\end{proof}

\newpage
\section{Proof of (B1): $M^1\setminus H^1\subset\overline{Q^1}$}

\begin{longtable}{@{}p{0.20\textwidth}p{0.63\textwidth}@{}}
\toprule
\textbf{Notation} & \textbf{Meaning}\\
\midrule

$z_k=(x_k,p_k)$
& The selected nonperiodic Aubry orbit, recurrent on the cylinder,
with $x_k$ denoting a coherent lift.\\

$L_k$
& The common slope of $G_+(z_k)=G_-(z_k)$.\\

$\mathcal E$
& A fixed neighborhood given by Lemma \ref{lemma:PrioriCompactness}, compact modulo
diagonal integer translations.\\

$M$
& A uniform bound for the second derivatives of $S$ on $\mathcal E$.\\

$\beta$
& A uniform lower bound for the negative mixed second derivatives of $S$ on $\mathcal E$.\\

$K_0$
& A common Lipschitz constant for the induced configuration map
on the Aubry set and its inverse.\\

$\omega$
& A common modulus of continuity of the second derivatives
of $S$ on $\mathcal E$.\\

$n$
& The number of edges in the connecting segment, with $n\ge4$.\\

$R$
& An upper bound for
$|(x,y)-(x_i,x_{i+1})|$ on each $U_i\times U_{i+1}$.\\

$v$
& A periodic function dominated by $S+c$ and belonging to
$C^{1,1}(U_i)$ for every $0\le i\le n$.\\

$U_i$
& Small intervals containing $x_i$, with pairwise disjoint
projections to $\mathbb T$.\\

$\eta$
& A uniform $C^0$-perturbation threshold around $v$ ensuring
that all forward maximizers for $x\in U_i$ lie in $U_{i+1}$.\\

$l,j$
& The selected return indices, satisfying $n\le l<j$ and $j-l>n$.\\

$k_a,k_b$
& Integer translations placing the two lifted orbit segments
in the intervals $U_i$.\\

$a_i$
& The first lifted orbit segment,
$a_i=x_{l-n+i}-k_a$, for $0\le i\le n$.\\

$b_i$
& The second lifted orbit segment,
$b_i=x_{j-n+i}-k_b$, for $0\le i\le n$.\\

$C_i$
& The buffered interval
$(\min\{a_i,b_i\}-d_i/4,\max\{a_i,b_i\}+d_i/4)$,
for $1\le i<n$.\\

$d_i$
& The separation $d_i=|a_i-b_i|>0$, for $0\le i\le n$.\\

$e_i$
& The incoming error
$e_i=S_2(q_{i-1},q_i)-v'(q_i)$, for $1\le i\le n$.\\

$o_i$
& The outgoing error
$o_i=v'(q_i)+S_1(q_i,q_{i+1})$, for $0\le i<n$.\\

$q_i$
& The constructed periodic sequence, consisting of the
interpolated segment and the retained original orbit segment.\\

$P$
& The period of the constructed periodic sequence,
$P=j-l>n$.\\

\bottomrule
\end{longtable}

Fix an exact conservative twist map of the cylinder $F:\mathbb{A}\rightarrow\mathbb{A}$ with the generating function $S\in C^2(\mathbb{R}^2)$. Suppose that the Aubry set $\mathcal{A}$ associated with $S$ is minimal but not hyperbolic. Our aim is to show that, for every $\varepsilon>0$, there exists $V\in C^\infty(\mathbb T)$ with $\|V\|_{C^2}<\varepsilon$ such that the Aubry set $\mathcal{A}_V$ associated with the perturbed generating function  $S(x,y)-V(x)$ contains  a periodic orbit.

If $\mathcal A$ is a periodic orbit, taking $V=0$ proves the claim. We therefore assume that $\mathcal A$ is not a periodic orbit.

We use Lemma \ref{lemma:critical-cycle} to prove (B1). Fix $\varepsilon>0$, if we can find $V\in C^\infty(\mathbb{T})$, $w\in C^0(\mathbb{T})$ and a finite chain $(q_k)_{0\leq k\leq P}$ satisfying
\begin{align}
w(y)-w(x)&\le S_V(x,y)+c\quad \forall x,y\in\mathbb R,
\\
w(q_{k+1})-w(q_k)&=S_V(q_k,q_{k+1})+c
\quad\forall 0\le k\leq P-1,\\
q_P&=q_0+m,\qquad m\in\mathbb Z,\notag
\end{align}
and $\|V\|_{C^2(\mathbb{T})}<C^\prime\varepsilon$, where $C^\prime$ is a constant depending only on $S$, then we end the proof. The construction of $(q_k)_{0\leq k\leq P}$ is contained in Subsection \ref{subsection:connection}. The construction of $w$ is contained in Subsection \ref{subsection:subaction}. The construction of $V$ is contained in Subsection \ref{subsection:potential}. As a warm-up, let us first define some quantities that will be needed later.

Since $\mathcal{A}$ is not hyperbolic, it follows from $d=1$ and the item (v) of Proposition \ref{proposition:GreenBundleProperties} (see also \cite[Theorem 18]{arnaud2011link}) that there exists a point $z\in\mathcal{A}$ such that the Green bundles coincide at $z$: $$G_+(z)=G_-(z).$$ By minimality of $\mathcal A$, the point $z$ is positively recurrent under $F$ on the cylinder: there are integers $k_j\rightarrow+\infty$ such that $F^{k_j}(z)\rightarrow z$ in $\mathbb A$.
Choose a lift $z_0\in\mathbb R^2$ of $z$ and let $\widetilde F$ be the lift of $F$ generated by $S$. Write $$z_k:=(x_k,p_k):=\widetilde F^k(z_0), \quad \forall k\in\mathbb{Z}.$$ Invariance of the Green bundles, lifted to $\mathbb R^2$, implies $$G_+(z_k)=G_-(z_k).$$ Denote their common slope by $L_k$ for any $k\in\mathbb{Z}$.
Let $$\mathcal E:=\{(x,y)\in\mathbb R^2: |y-x|\leq C+1\},$$ where $C$ is given by Lemma \ref{lemma:PrioriCompactness}.
Then $$\mathcal E+(1,1)=\mathcal E, \qquad \mathcal E/\mathbb{Z}(1,1)\text{ is compact,}$$
and the $2$-Aubry set $\widehat{\mathcal A}\subset \mathcal E.$ Let $$M:=\sup_{\mathcal E}\{1, |D_{12}S|, |D_{21}S|, |D_{11}S|, |D_{22}S|\}.$$ Let \[
\beta:=\min_{\mathcal E}(-D_{12}S)>0.
\]
Let $\omega:[0,+\infty)\rightarrow\mathbb{R}$ be the modulus of continuity of $D_{ij}S$ on $\mathcal E$, that is, $$|D_{ij}S(X)-D_{ij}S(Y)|\leq \omega(\|X-Y\|)$$
for any $X,Y\in \mathcal E$ and $i,j\in\{1,2\}$ and $\omega$ is increasing with $$\lim_{t\to 0^+}\omega(t)=0, \quad \text{ and } \quad \lim_{t\to+\infty}\omega(t)=+\infty.$$
 Let $K:=\pi_1\mathcal{A}\subset\mathbb T$. Let $\widetilde{K}$ its lift on $\mathbb{R}$. By the Aubry graph and order properties, the dynamics $F$ on $\mathcal A$ induces an order-preserving homeomorphism $T$ on $K$.  In fact, $$T(x)=\pi_1\circ F(x,p(x))$$
 and $$T^{-1}(x)=\pi_1\circ F^{-1}(x,p(x)),$$
 where $p$ the momentum defining the Aubry graph for $x\in K$. Let $K_0\geq 1$ be a common Lipschitz constant of $T$ and $T^{-1}$ on $K$.
Notice that all of  $\mathcal E$, $M$, $\omega$ and $K_0$ are depending only on the generating function $S$.

\subsection{The connection $q_i$}\label{subsection:connection}

Fix $\varepsilon>0$, we choose \begin{align*}
	n&:=\max \left\{4, \left[\frac{1}{\varepsilon}\right]+3\right\},\\ 
	R&:=\omega^{-1}(\varepsilon).
\end{align*}

Our aim in this section is to prove the following Proposition~\ref{prop:connection}. Recall that the lifted orbit $(x_k,p_k)_{k\in\mathbb Z}$ is fixed and $L_k$ is the common slope of Green bundles along the orbit. 
\begin{proposition}\label{prop:connection}
	Fix $\varepsilon>0$ and let $n=\max \left\{4, \left[\frac{1}{\varepsilon}\right]+3\right\}$ and $R=\omega^{-1}(\varepsilon)$. Then there exist neighborhoods $ x_i\in U_i\subset \mathbb{R}$ for $0\leq i\leq n$, a Lipschitz periodic function $v\in C^0(\mathbb{T})$, $\eta>0$, $\ell, j\in \mathbb{N}$, $k_a, k_b\in\mathbb{Z}$ such that\begin{enumerate}
		\item [(i)] $v\in C^{1,1}(U_i)$ and $\|v''-L_i\|_{L^\infty(U_i)}\leq \varepsilon,$ for $0\leq i\leq n$,
		\item [(ii)] $\|X-(x_{i}, x_{i+1})\|\leq R$, for any $X\in U_{i}\times U_{i+1}$, for $0\leq i\leq n-1,$
		\item [(iii)] $U_i\times U_{i+1}\subset \mathcal E$, for $0\leq i\leq n-1,$
		\item [(iv)] for any $0\leq i\leq n-1,$ if $x\in U_i$ and $\|w-v\|_\infty<\eta$, then every global maximizer of \[ y\longmapsto w(y)-S(x,y)-c \] lies in $U_{i+1}$,
		\item [(v)] $n\leq\ell <j$ and $j-\ell>n$,
		\item [(vi)] For any $0\leq i\leq n$, define $$a_i:=x_{\ell-n+i}-k_a, \quad\text{ and }\quad  b_i:=x_{j-n+i}-k_b,$$
		then $d_i:=|a_i-b_i|>0$ and $$C_i:=(\min\{a_i,b_i\}-d_i/4,\max\{a_i,b_i\}+d_i/4)\subset U_i,$$
		\item [(vii)] For any $n\leq k\leq j-\ell$, define $$q_k:=x_{\ell-n+k}-k_a, $$
		then $$\operatorname{pr}(C_i)\cap \{\operatorname{pr}(q_k) : n\leq k\leq j-\ell\}=\emptyset$$
		for any $1\leq i\leq n-1$. 
	\end{enumerate} 
\end{proposition}

 We prove Proposition~\ref{prop:connection} in three steps.
\begin{itemize}
    \item First, apply Lemma~\ref{lemma:pinching},
    Proposition~\ref{prop:RelativeSecants}, and
    Lemma~\ref{lemma:Localization} to obtain a periodic
    critical sub-action $v\in C^0(\mathbb T)$, neighborhoods $U_i$,
    and a localization threshold $\eta>0$.
    Shrinking the neighborhoods if necessary, we arrange
    that properties \textup{(i)--(iv)} hold.

    \item Next, apply Lemma~\ref{lemma:NoShortReturns}
    to choose a neighborhood of $z_n$ such that any two
    distinct visits to this neighborhood are separated
    by more than $n$ iterates. This ensures that the time window available for constructing the connecting segment is at least \(n\) iterates long.

    \item Finally, choose $\rho>0$ sufficiently small
    and apply Lemma~\ref{lemma:FiniteReturn} to a suitable
    finite set of lifted return points in
    $(x_n-\rho,x_n+\rho)$.
    This selects the return parameters
    $\ell,j,k_a,k_b$, for which we verify
    properties \textup{(v)--(vii)}.
\end{itemize}

If Proposition~\ref{prop:connection} has been proved, then we define 
\[ P:=j-l, \qquad m:=k_b-k_a. \]
Define the interpolation parameters by
\[ t_0=0, \qquad t_i=\frac{i-1}{n-2}\quad(1\le i\le n-1), \qquad t_n=1, \]
and define the connecting segment by
\begin{equation}\label{eq:connecting-segment}
q_i:=(1-t_i)b_i+t_i a_i,
\qquad 0\le i\le n.
\end{equation}
Complete this segment by retaining the original orbit:
$$q_k:=x_{\ell-n+k}-k_a, \qquad n\leq k\leq P.$$
This is the construction of the finite chain $(q_k)_{0\leq k\leq P}$ we use in Lemma \ref{lemma:critical-cycle}. Notice that the segment from $q_n$ to $q_P$
is a configuration segment of the original Aubry orbit, it is called the retained original segment.

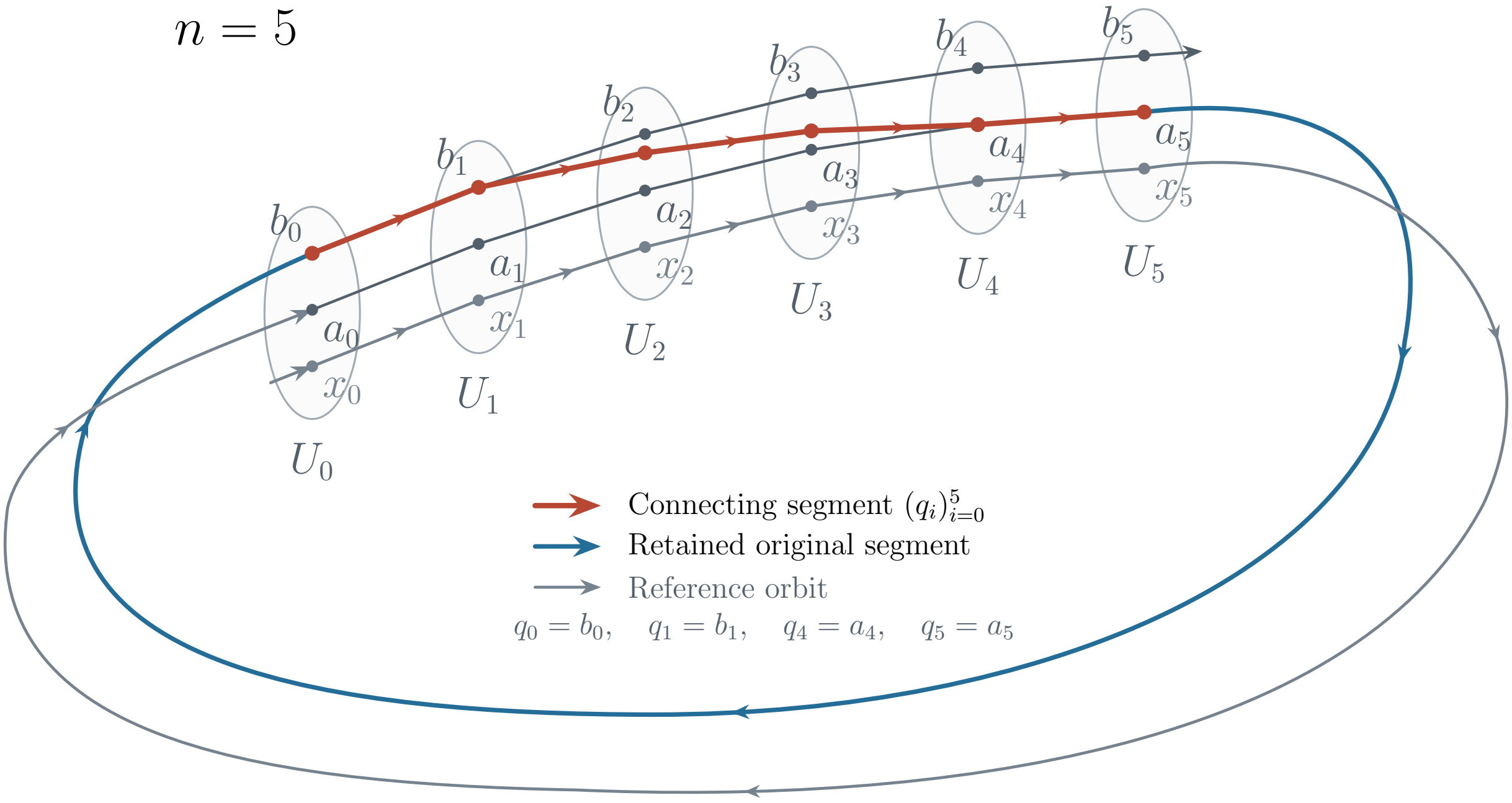
\begin{figure}[htbp]
\centering
\resizebox{\linewidth}{!}{%
\begin{tikzpicture}[
  x=.86cm,y=.86cm,
  line cap=round,
  line join=round,
  >=Stealth,
  every node/.style={
    font=\fontsize{16}{19}\selectfont
  },
  chart/.style={
    draw=chartborder,
    line width=.75pt,
    fill=black!1.5
  },
  original/.style={
    draw=track,
    line width=1.05pt
  },
  refpath/.style={
    draw=reference,
    line width=1.15pt
  },
  connect/.style={
    draw=connecting,
    line width=2.1pt
  },
  return/.style={
    draw=retained,
    line width=1.75pt
  },
  pointlabel/.style={
    inner sep=1.4pt
  },
  flow/.style={
    postaction={decorate},
    decoration={
      markings,
      mark=at position .58 with {
        \arrow{Stealth[length=6pt,width=5pt]}
      }
    }
  },
  returnflow/.style={
    postaction={decorate},
    decoration={
      markings,
      mark=at position .19 with {
        \arrow{Stealth[length=7pt,width=5.6pt]}
      },
      mark=at position .53 with {
        \arrow{Stealth[length=7pt,width=5.6pt]}
      },
      mark=at position .88 with {
        \arrow{Stealth[length=7pt,width=5.6pt]}
      }
    }
  },
  refflow/.style={
    postaction={decorate},
    decoration={
      markings,
      mark=at position .16 with {
        \arrow{Stealth[length=6pt,width=5pt]}
      },
      mark=at position .53 with {
        \arrow{Stealth[length=6pt,width=5pt]}
      },
      mark=at position .90 with {
        \arrow{Stealth[length=6pt,width=5pt]}
      }
    }
  }
]

\foreach \i/\xx/\yy in {
  0/0/0,
  1/2.65/1.05,
  2/5.30/1.90,
  3/7.95/2.55,
  4/10.60/2.95,
  5/13.25/3.15
}{
  \coordinate (x\i) at (\xx,\yy);
  \coordinate (a\i) at (\xx,{\yy+.90});
  \coordinate (b\i) at (\xx,{\yy+1.80});

  \draw[chart]
    (\xx,{\yy+.85})
    ellipse [x radius=.76,y radius=1.69];

  \node[text=track,below]
    at (\xx,{\yy-1.02}) {$U_{\i}$};
}

\node[
  anchor=west,
  font=\fontsize{20}{24}\selectfont
] at (-2.4,5.40) {$n=5$};

\foreach \i/\j in {0/1,1/2,2/3,3/4,4/5}{
  \draw[original] (a\i)--(a\j);
  \draw[original] (b\i)--(b\j);
  \draw[refpath,flow] (x\i)--(x\j);
}

\draw[refpath,->]
  ($(x0)!-.25!(x1)$)--(x0);

\draw[original,->]
  (b5)--($(b5)!-.35!(b4)$);

\foreach \i/\tt in {
  0/0,
  1/0,
  2/{1/3},
  3/{2/3},
  4/1,
  5/1
}{
  \coordinate (q\i) at ($(b\i)!\tt!(a\i)$);
}

\foreach \i/\j in {0/1,1/2,2/3,3/4,4/5}{
  \draw[connect,flow] (q\i)--(q\j);
}

\draw[return,returnflow]
  (a5)
  .. controls (16.65,4.45) and (17.85,2.90)
  .. (17.40,.40)
  .. controls (16.95,-3.25) and (11.65,-5.55)
  .. (5.45,-5.55)
  .. controls (.25,-5.55) and (-4.60,-4.80)
  .. (-3.65,-1.10)
  .. controls (-3.35,.15) and (-1.30,1.24)
  .. (b0);

\draw[refpath,refflow,->]
  (x5)
  .. controls (17.60,3.85) and (20.00,.65)
  .. (18.65,-2.20)
  .. controls (16.60,-6.10) and (10.00,-7.00)
  .. (4.20,-6.75)
  .. controls (-1.25,-6.65) and (-5.35,-5.85)
  .. (-4.85,-2.25)
  .. controls (-4.50,-.80) and (-2.20,.03)
  .. (a0);

\foreach \i in {0,...,5}{
  \fill[reference] (x\i) circle (2.3pt);
  \fill[track] (a\i) circle (2.3pt);
  \fill[track] (b\i) circle (2.3pt);

  \node[
    pointlabel,
    text=reference,
    anchor=north west
  ] at ($(x\i)+(.10,-.12)$) {$x_{\i}$};

  \node[
    pointlabel,
    text=track,
    anchor=north west
  ] at ($(a\i)+(.10,-.13)$) {$a_{\i}$};

  \node[
    pointlabel,
    text=track,
    anchor=south east
  ] at ($(b\i)+(-.08,.13)$) {$b_{\i}$};
}

\foreach \i in {0,...,5}{
  \fill[connecting] (q\i) circle (2.9pt);
}

\begin{scope}[shift={(3.55,-2.22)}]
  \draw[connect,->] (0,0)--(1.05,0);
  \node[
    anchor=west,
    font=\fontsize{12}{15}\selectfont
  ] at (1.28,0)
    {Connecting segment $(q_i)_{i=0}^{5}$};

  \draw[return,->] (0,-.65)--(1.05,-.65);
  \node[
    anchor=west,
    font=\fontsize{12}{15}\selectfont
  ] at (1.28,-.65)
    {Retained original segment};

  \draw[refpath,->] (0,-1.30)--(1.05,-1.30);
  \node[
    anchor=west,
    text=track,
    font=\fontsize{12}{15}\selectfont
  ] at (1.28,-1.30)
    {Reference orbit};
\end{scope}

\node[
  text=track,
  font=\fontsize{12}{15}\selectfont
] at (7.2,-4.15) {
  $q_0=b_0,\quad q_1=b_1,\quad
   q_4=a_4,\quad q_5=a_5$
};

\end{tikzpicture}%
}
\caption{The connecting construction for $n=5$.}
\label{fig:discrete-connection}
\end{figure}

\begin{proof}[Proof of Proposition~\ref{prop:connection}]

Let $h_0$ be the threshold provided by
Lemma~\ref{lemma:pinching} for the parameters
$n$ and $\varepsilon$, and let $h_1$ be the threshold
provided by Proposition~\ref{prop:RelativeSecants}
for $n$ and $\theta=1/8$.
Fix an integer
\[
h\geq\max\{h_0,h_1\},
\qquad
v:=T_+^h[u].
\]
Both results therefore apply to this same function $v$.

Taking intersections of the resulting neighborhoods,
we obtain open intervals $U_i\ni x_i$, $0\leq i\leq n$,
on which
\[
v\in C^{1,1}(U_i),
\qquad
\|v''-L_i\|_{L^\infty(U_i)}\leq\varepsilon.
\]
Moreover, $v$ is a critical sub-action, $v\leq u$, and
$v=u$ on the projected Aubry set.

For $0\leq i<n$, let $T_i$ denote the unique maximizing
map supplied by Proposition~\ref{prop:RelativeSecants}:
\[
\{T_i(x)\}
=
\operatorname*{argmax}_{y\in\mathbb R}
\{v(y)-A_{n-i}(x,y)\}.
\]
Since $T_i$ is continuous and $T_i(x_i)=x_n$, after
shrinking the source intervals we may assume that
\[
T_i(U_i)\subset U_n,
\qquad 0\leq i<n.
\]
We may also choose these intervals with pairwise
disjoint projections and such that
\[
U_i\times U_{i+1}\subset\mathcal E,
\qquad
\|X-(x_i,x_{i+1})\|\leq R
\quad\text{for every }X\in U_i\times U_{i+1},
\qquad 0\leq i<n.
\]

For $x\in\widetilde K\cap U_i$, the Aubry orbit through
$(x,p(x))$ is calibrated by $v$.
Uniqueness of the maximizing point therefore gives
\[
T_i(x)
=
\widetilde\pi_1\circ\widetilde F^{n-i}(x,p(x)),
\qquad x\in\widetilde K\cap U_i,
\]
where $\widetilde\pi_1(x,p)=x$.

Since the Green bundles coincide,
$\mathcal K_n=\{L_n\}$.
By Lemma~\ref{lemma:GreenRiccati}, writing
\[
D_i
:=
D\pi_1\,DF^{n-i}(z_i)(1,L_i)
=
J_i(L_n)>0,
\]
we have $\lambda_i=M_i=D_i$.
Here positivity follows from the one-dimensional
positive twist condition and the Green-bundle bounds.
Proposition~\ref{prop:RelativeSecants} thus yields
\begin{equation}
\label{eq:connection-relative-secants}
|T_i(x)-T_i(x')-D_i(x-x')|
\leq\frac{D_i}{8}|x-x'|,
\end{equation}
for all $x,x'\in\widetilde K\cap U_i$.
In particular,
\begin{equation}
\label{eq:ConnectionDistortion}
\frac78D_i|x-x'|
\leq |T_i(x)-T_i(x')|
\leq\frac98D_i|x-x'|.
\end{equation}

Apply Lemma~\ref{lemma:Localization} to
\[ \Phi(x,y):=S(x,y)+c-v(y). \]
Since $v$ is bounded and $S$ is uniformly superlinear, $\Phi$ is coercive in $y$, uniformly for $x$ in bounded neighborhoods of the reference configurations.
For each $0\leq i<n$, the unique global minimizer of
$\Phi(x_i,\cdot)$ is $x_{i+1}$.
Indeed, domination and calibration give
\[
\Phi(x_i,y)\geq-v(x_i)
\quad\text{for all }y,
\qquad
\Phi(x_i,x_{i+1})=-v(x_i).
\]
If equality holds at some $y$, the nonnegative function
\[
x\longmapsto v(x)+S(x,y)+c-v(y)
\]
vanishes at $x_i$.
Differentiating there yields
\[
v'(x_i)+D_1S(x_i,y)=0.
\]
The twist condition $D_{12}S<0$ makes $y\mapsto D_1S(x_i,y)$ strictly
decreasing, so $y=x_{i+1}$.

So we can use Lemma~\ref{lemma:Localization} at
$(x_{n-1},x_n)$, with target neighborhood $U_{n}$. Then we obtain open interval $J_{n-1}\subset U_{n-1}$ and a number $\eta_{n-1}>0$ such that \begin{equation}
\operatorname*{argmin}_{y\in\mathbb R}
\{S(x,y)+c-w(y)\}
\subset U_{n}
\end{equation}
whenever $x\in J_{n-1}$ and $w$ is continuous with
$\|w-v\|_\infty<\eta_{n-1}$. Shrinking the interval $U_{n-1}$ to $J_{n-1}$ and use Lemma~\ref{lemma:Localization} again  at
$(x_{n-2},x_{n-1})$, with target neighborhood $J_{n-1}$ and then going on. Since there are only finitely many indices, we obtain
open intervals
\[
x_i\in U_i,
\qquad 0\leq i\leq n-1,
\]
and a common number $\eta>0$
such that
\begin{equation}\label{eq:connection-localization}
\operatorname*{argmin}_{y\in\mathbb R}
\{S(x,y)+c-w(y)\}
\subset U_{i+1}
\end{equation}
whenever $x\in U_i$ and $w$ is continuous with
$\|w-v\|_\infty<\eta$.

Apply Lemma~\ref{lemma:NoShortReturns} to the projection
of $z_n$ onto the cylinder.
Since this point is nonperiodic, we obtain an open
neighborhood $\mathcal O$ of $\operatorname{pr} (z_n)$ such that
\[
\mathcal O\cap F^k(\mathcal O)=\varnothing,
\qquad 1\le k\le n.
\]
Set \[
r_{\mathcal O}
:=
\operatorname{dist}_{\mathbb A}
\bigl(\operatorname{pr} (z_n),\mathbb A\setminus\mathcal O\bigr)>0,
\]
\[r_U:=\min_{0\leq i\leq n}
\operatorname{dist}(x_i,\mathbb R\setminus U_i)>0,\]
\[
\Lambda:=4+2K_0+MK_0.
\]
Choose $\rho>0$ so small that
\begin{equation}\label{eq:connection-rho-choice}
\rho<
\min\left\{
\frac12,\,
\frac{r_U}{2K_0^n},\,
\left(
\frac{\eta}
     {3\Lambda\varepsilon K_0^{2n}}
\right)^{1/2}, \frac{r_{\mathcal O}}{\sqrt{1+(M+\varepsilon)^2}}
\right\}.
\end{equation}

\begin{remark}
The additional restriction
\begin{equation}\label{eq:RhoEta}
	\rho<
\left(
\frac{\eta}{3\Lambda\varepsilon K_0^{2n}}
\right)^{1/2}
\end{equation}
will be used in Proposition~\ref{prop:ForwardContact}
to ensure that the modified critical sub-action $w$ satisfies
\[
\|w-v\|_{C^0(\mathbb{T})}<\eta.\]
Although this restriction is not needed for the conclusions
of the present proposition, we impose it before choosing
the return times, since the subsequent constructions
throughout this section use the orbit segments selected here.	
\end{remark}

We consider the interval $(x_n-\rho,x_n+\rho)$.
Then for every $y\in (\pi_1\mathcal A)\cap (x_n-\rho,x_n+\rho)$, since $K_0$ is the Lipschitz constant of $T^{-1}$, we have, 
\[\left| T^{-(n-i)}(y)-x_i \right| < \frac{r_U}{2}, \qquad 0\le i\le n, \]
and in particular, $T^{-(n-i)}(y)\in U_i$, for any $ 0\le i\le n$.

Since\[
\rho<
\frac{r_{\mathcal O}}{\sqrt{1+(M+\varepsilon)^2}}
\]
and $p=v'$ on the lifted Aubry set and
$|v''|\le M+\varepsilon$ almost everywhere on $U_n$,
every Aubry point whose lifted position coordinate belongs to
$(x_n-\rho,x_n+\rho)$ lies in $\mathcal O$.
Consequently, if two distinct times correspond to visits to $(x_n-\rho,x_n+\rho)$,
their difference is greater than $n$.

The projection of $z_n$ onto the cylinder is positively recurrent under $F$.
We can therefore choose $J>n$ and an integer $k_J$ such that
\[ x_J-k_J \in \left(x_n-\frac{\rho}{3},x_n+\frac{\rho}{3}\right). \]
Let
\[ Y:= \left\{ x_t-k: n\le t\le J,\ k\in\mathbb Z,\ x_t-k\in (x_n-\rho,x_n+\rho) \right\}. \]
Since $\rho<1/2$, each time contributes at most
one point to $Y$, so $Y$ is finite.
Moreover, $x_n$ and $x_J-k_J$ are two distinct points of
\[
Y\cap
\left(x_n-\frac{\rho}{3},x_n+\frac{\rho}{3}\right).
\]

Apply Lemma~\ref{lemma:FiniteReturn} to $Y-x_n$.
Label the two selected points according to their visiting times:
\[
a_n=x_\ell-k_a,\qquad b_n=x_j-k_b,
\qquad n\le \ell<j\le J.
\]
There is no requirement that $a_n<b_n$. Denote $$[a,b]_{\mathrm{sp}}:=[\min\{a,b\},\max\{a,b\}].$$ Writing $d_n:=|a_n-b_n|$, the selected points satisfy
\[
C_n^*
:=
[a_n,b_n]_{\mathrm{sp}}
+\left(-\frac{d_n}{3},\frac{d_n}{3}\right)
\subset (x_n-\rho,x_n+\rho)
\]
and
\begin{equation}\label{eq:tower-terminal-isolation}
Y\cap C_n^*=\{a_n,b_n\}.
\end{equation}
The exclusion of short returns gives
\[
P:=j-\ell>n.
\]

Propagate $a_n$ and $b_n$ backward.
Their
configuration coordinates are precisely
\[
a_i=x_{l-n+i}-k_a,
\qquad
b_i=x_{j-n+i}-k_b,
\qquad 0\le i\le n.
\]
The choice of $\rho$ gives
\[
|a_i-x_i|<\frac{r_U}{2},
\qquad
|b_i-x_i|<\frac{r_U}{2}.
\]
In particular,
\[
d_i<r_U.
\]
It follows from $a_n\ne b_n$ that $a_i\ne b_i$ and thus $d_i>0$ for every $i$.
For $0\le i\le n$, the preceding bounds imply \begin{align*}
	C_i&=[a_i,b_i]_{\mathrm{sp}}+\left(-d_i/4,d_i/4\right)\\
&\subset
\left(x_i-\frac{3r_U}{4},
      x_i+\frac{3r_U}{4}\right) \subset
U_i.
\end{align*}
Since the projections of the $U_i$ are pairwise disjoint, the
projections of the $C_i$ are pairwise disjoint as well.

We next prove that these intervals avoid the retained orbit segment.
By \eqref{eq:ConnectionDistortion}
\[ \frac{7}{8}|D_i| d_i \le d_n \le \frac{9}{8}|D_i| d_i. \]
The order preserving property implies that $T_i$ is strictly increasing on
$\pi_1\mathcal A\cap U_i$.
Fix $0\le i\le n$ and take $y\in\pi_1\mathcal A\cap C_i$.
If $y\in[a_i,b_i]_{\mathrm{sp}}$, monotonicity gives
\[
T_i(y)\in[a_n,b_n]_{\mathrm{sp}}.
\]
Otherwise, let $e$ be the endpoint of $[a_i,b_i]_{\mathrm{sp}}$ nearest to $y$. Then $|y-e|<d_i/4$, and 
\[
\begin{aligned}
\operatorname{dist}
\bigl(T_i(y),[a_n,b_n]_{\mathrm{sp}}\bigr)
&=
|T_i(y)-T_i(e)|\\
&\le
\frac{9}{8}|D_i|\cdot
|y-e|\\
&<
\frac{9}{8}|D_i|\cdot \frac{d_i}{4}\\
&\le
\frac{9}{28}d_n
<
\frac{d_n}{3}.
\end{aligned}
\]
Thus
\begin{equation}\label{eq:tower-image-inclusion}
T_i(\mathcal \pi_1\mathcal A\cap C_i)\subset C_n^*,
\qquad 0\le i\le n.
\end{equation}

Suppose, for a contradiction, that some retained configuration
belongs to the projection of $C_i$. Since
\[
\{\operatorname{pr}(q_k):n\le k\le P\}
=
\{\operatorname{pr}(x_t):l\le t\le j-n\},
\]
there exist an integer $t$ with $l\le t\le j-n$ and an integer $h$
such that
\[
x_t-h\in C_i.
\]
By 
\eqref{eq:tower-image-inclusion},
\[
T_i(x_t-h)=x_{t+n-i}-h\in C_n^*\subset (x_n-\rho, x_n+\rho).
\]
Set $s:=t+n-i$. Since $1\le i\le n-1$, we have
\[
l+1\le s\le j-1.
\]
In particular, $n\le s\le J$, so $x_s-h\in Y$.
Its visiting time is different from both $l$ and $j$.
Since distinct visiting times give distinct points of $Y$,
\[
x_s-h\notin\{a_n,b_n\}.
\]
This contradicts \eqref{eq:tower-terminal-isolation}.
The required avoidance follows.
\end{proof}

\subsection{The modified critical sub-action $w$}\label{subsection:subaction}

For convenience, put
\[
\Lambda:=4+2K_0+MK_0,
\]
which is a constant depending only on the generating function $S$.

On the connecting sequence, we define the incoming error and the outgoing error:\[
e_i:=D_2S(q_{i-1},q_i)-v'(q_i),
\qquad 1\le i\le n,
\]
\[
o_i:=v'(q_i)+D_1S(q_i,q_{i+1}),
\qquad 0\le i\leq n-1.
\]

\begin{lemma}\label{lemma:errors}
	Fix $0<\varepsilon<1$ and let $n=\max \left\{4, \left[\frac{1}{\varepsilon}\right]+3\right\}$ and $R=\omega^{-1}(\varepsilon)$.
Then we have
\[
|e_i|\le \Lambda\varepsilon d_i\leq \Lambda\varepsilon^2,
\qquad \forall 1\le i\le n,
\]
and
\[
|o_i|\le \Lambda\varepsilon d_i\leq \Lambda\varepsilon^2,
\qquad \forall 0\le i\leq n-1.
\]
Moreover,
\[
e_1=e_n=o_0=o_{n-1}=0.
\]
\end{lemma}

\begin{proof}
Recall that \[ t_0=0, \qquad t_i=\frac{i-1}{n-2}\quad(1\le i\le n-1), \qquad t_n=1. \]
For $0\le i\le n$, set
\[
\Delta_i:=a_i-b_i, \qquad \xi_i(t):=b_i+t\Delta_i, \qquad 0\le t\le1, \qquad 
\]
Thus
\[|\Delta_i|=d_i, \qquad \xi_i(0)=b_i, \qquad \xi_i(1)=a_i, \qquad q_i=\xi_i(t_i). \]
Since $U_i$ is an interval containing both $a_i$ and $b_i$,
the entire segment $\xi_i([0,1])$ is contained in $U_i$.

We first estimate the incoming errors.
Fix $1\le i\le n$ and define
\[
H_i(t)
:=
D_2S\bigl(\xi_{i-1}(t),\xi_i(t)\bigr)
-
v'\bigl(\xi_i(t)\bigr).
\]
Both $(b_{i-1},b_i)$ and $(a_{i-1},a_i)$ are edges of the original
Aubry orbit. Since the derivative of $v$ at an Aubry configuration
equals its momentum, the generating equations give
\[
D_2S(b_{i-1},b_i)=v'(b_i),
\qquad
D_2S(a_{i-1},a_i)=v'(a_i).
\]
Consequently,
\[
H_i(0)=H_i(1)=0.
\]

Since $v'$ is
Lipschitz on $U_i$, the  chain rule Lemma~\ref{lemma:ChainRule} and the Hessian estimate for $v$ apply
for almost every $t\in[0,1]$, giving
\[\begin{aligned}
H_i'(t) = D_{21}S\bigl(\xi_{i-1}(t),\xi_i(t)\bigr)\Delta_{i-1}+ \left[ D_{22}S\bigl(\xi_{i-1}(t),\xi_i(t)\bigr) - v''\bigl(\xi_i(t)\bigr) \right]\Delta_i.
\end{aligned}\]

Define the constant
\[ c_i := D_{21}S(x_{i-1},x_i)\Delta_{i-1} + \bigl[D_{22}S(x_{i-1},x_i)-L_i\bigr]\Delta_i. \]
Subtracting this constant from $H_i'(t)$ and estimating each
coefficient separately, we obtain, for almost every $t$,
\[
\begin{aligned}
|H_i'(t)-c_i|
\le{}&
\left|
D_{21}S\bigl(\xi_{i-1}(t),\xi_i(t)\bigr)
-
D_{21}S(x_{i-1},x_i)
\right|d_{i-1}\\
&+
\left|
D_{22}S\bigl(\xi_{i-1}(t),\xi_i(t)\bigr)
-
D_{22}S(x_{i-1},x_i)
\right|d_i\\
&+
\left|v''\bigl(\xi_i(t)\bigr)-L_i\right|d_i\\
\le{}&
\omega(R)d_{i-1}+\omega(R)d_i+\varepsilon d_i
\end{aligned}
\]
Recall that $K_0$ is the common Lipschitz constant for the induced configuration map on Aubry set and its inverse. So $d_{i-1}\leq K_0 d_i$. Then $$|H_i'(t)-c_i|\leq (2+K_0)\varepsilon d_i$$

Since $H_i$ is absolutely continuous and its endpoint values are both zero,
\[
\int_0^1H_i'(t)\,dt=H_i(1)-H_i(0)=0.
\]
Because $c_i$ is independent of $t$, it follows that
\[ \begin{aligned}
|c_i|= \left| \int_0^1 \bigl(c_i-H_i'(t)\bigr)\,dt \right|\le(2+K_0)\varepsilon d_i.
\end{aligned}
\]
Therefore,
\[
|H_i'(t)|
\le
|H_i'(t)-c_i|
+
|c_i|
\le(4+2K_0)\varepsilon d_i\]
for almost every $t$.
Integrating from $0$ to $t$ and using $H_i(0)=0$, we obtain
\[
|H_i(t)|
=
\left|\int_0^tH_i'(s)\,ds\right|
\le(4+2K_0)\varepsilon d_i,
\qquad 0\le t\le1.
\]

We calculate that 
\[ \begin{aligned}
e_i-H_i(t_i)= D_2S\bigl(\xi_{i-1}(t_{i-1}),\xi_i(t_i)\bigr)- D_2S\bigl(\xi_{i-1}(t_i),\xi_i(t_i)\bigr). \end{aligned} \]
Both first-coordinate values lie in $U_{i-1}$, and the second
coordinate lies in $U_i$. The segment between the two argument
pairs is therefore contained in
$U_{i-1}\times U_i$. Since  $U_{i-1}\times U_i\subset\mathcal E$, the bound $|D_{21}S|\le M$ gives
\[
\begin{aligned}
|e_i-H_i(t_i)|\le M\left| \xi_{i-1}(t_{i-1})-\xi_{i-1}(t_i) \right|\le \frac{M}{n-2}d_{i-1}\leq MK_0\varepsilon d_i.
\end{aligned}
\]
Consequently,
\[
\begin{aligned}
|e_i| \le |H_i(t_i)|+|e_i-H_i(t_i)|\leq (4+2K_0+MK_0)\varepsilon d_i\end{aligned}
\]
The proof for estimating the outgoing errors $|o_i|\leq (4+2K_0+MK_0)\varepsilon d_i$ is similar. Notice that $d_i=|a_i-b_i|$, $a_i,b_i\in U_i$ and $\operatorname{diam}(U_i)\leq 2R\leq \varepsilon$. So we have $d_i<\varepsilon$.
Finally, the first and last connecting edges are unchanged:
\[
(q_0,q_1)=(b_0,b_1),
\qquad
(q_{n-1},q_n)=(a_{n-1},a_n).
\]
Their generating equations give
\[
\begin{aligned}
e_1
&=D_2S(b_0,b_1)-v'(b_1)=0,\\
e_n
&=D_2S(a_{n-1},a_n)-v'(a_n)=0,\\
o_0
&=v'(b_0)+D_1S(b_0,b_1)=0,\\
o_{n-1}
&=v'(a_{n-1})+D_1S(a_{n-1},a_n)=0.
\end{aligned}\]
This completes the proof.
\end{proof}
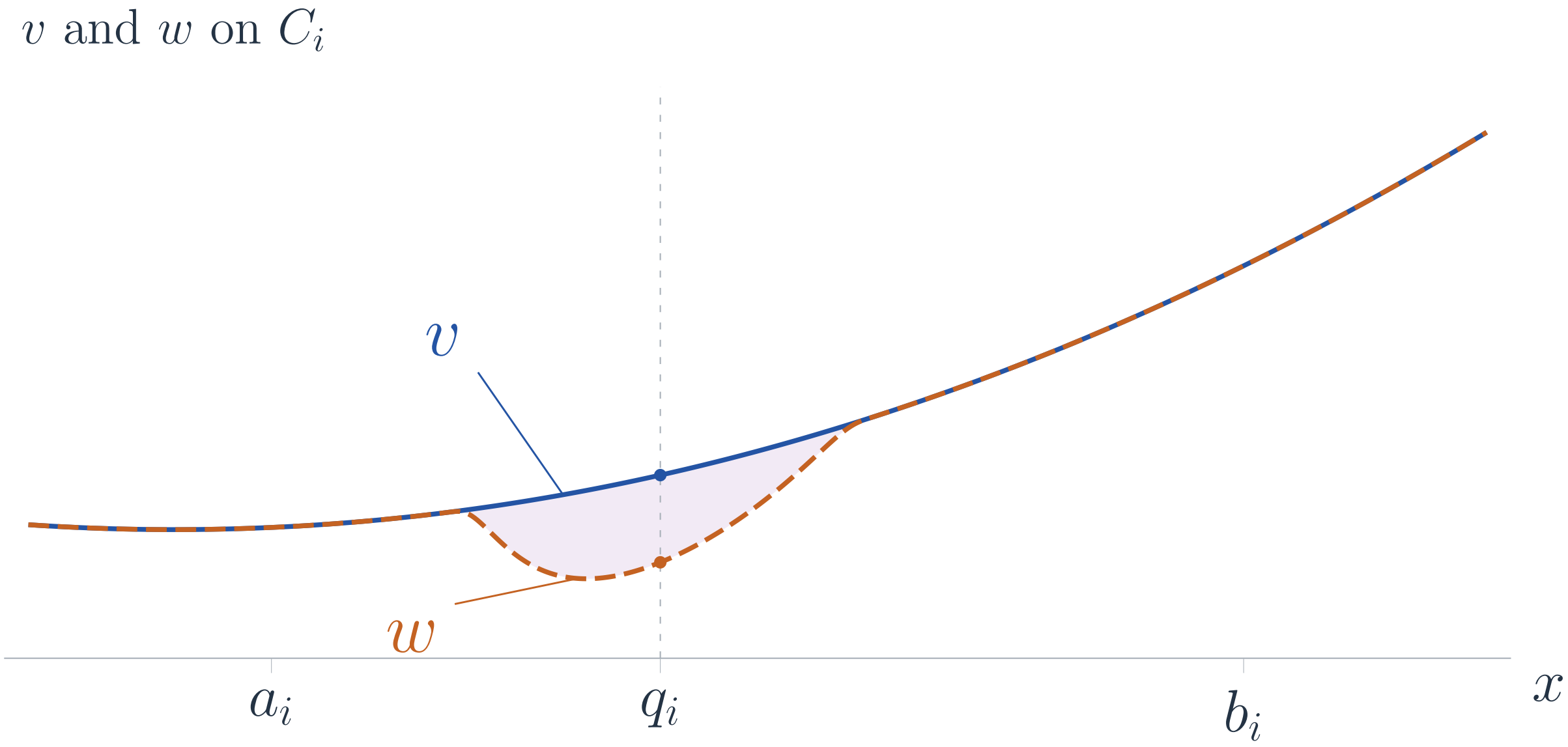
\begin{figure}[htbp]
\centering
\begin{tikzpicture}
\begin{axis}[
  gb axis,
  height=5.8cm,
  xmin=.425,xmax=1.975,
  ymin=1.79,ymax=2.445,
  domain=.45:1.95,
  xtick={.7,1.1,1.7},
  xticklabels={$a_i$,$q_i$,$b_i$}
]
  \node[anchor=west,text=gbInk]
    at (rel axis cs:0,1.10)
    {$v$ and $w$ on $C_i$};

  \addplot[name path=gbUpper,draw=none] {gbv(x)};
  \addplot[name path=gbLower,draw=none] {gbw(x)};
  \addplot[
    fill=gbPurple,
    fill opacity=.12,
    draw=none
  ] fill between[of=gbUpper and gbLower];

  \draw[gbGray,dash pattern=on 2pt off 3pt]
    (axis cs:1.1,1.79)--(axis cs:1.1,2.445);

  \addplot[gbBlue,line width=1.4pt]
    {gbv(x)};
  \addplot[
    gbOrange,
    line width=1.4pt,
    dash pattern=on 6pt off 2.5pt
  ] {gbw(x)};

  \fill[gbBlue]
    (axis cs:1.1,2) circle[radius=1.8pt];
  \fill[gbOrange]
    (axis cs:1.1,1.9) circle[radius=1.8pt];

  \node[gbBlue,font=\Large,anchor=west] (vlabel)
    at (axis cs:.84,2.155) {$v$};
  \draw[gbBlue,line width=.55pt]
    (vlabel.south east)--(axis cs:1,{gbv(1)});

  \node[gbOrange,font=\Large,anchor=west] (wlabel)
    at (axis cs:.80,1.815) {$w$};
  \draw[gbOrange,line width=.55pt]
    (wlabel.north east)--(axis cs:1.015,{gbw(1.015)});
\end{axis}
\end{tikzpicture}
\caption{The local modification $w=v+\psi_i$ on $C_i$.}
\label{fig:local-subaction}
\end{figure}

For $1\leq i\leq n-1$, we define $$\psi_i(x)=\chi\left(\frac{x-q_i}{d_i/4}\right)\left[e_i(x-q_i)-|e_i|\frac{d_i}{2}\right], \quad x\in U_i,$$
where $\chi$ is a $C^\infty$ bump function with $$\operatorname{supp}\chi\subset (-1,1), \quad 0\leq \chi\leq 1, \quad \chi(0)=1,  \quad \chi'(0)=0.$$
Extend the function $\psi_i$ by zero on the circle and then periodically to $\mathbb{R}$. Since $\chi$ is a smooth function with compact support, the quantities $\|\chi^\prime\|_\infty$ and  $\|\chi^{\prime\prime}\|_\infty$ are finite and  independent of the dynamics. Put
\[
\psi:=\sum_{i=1}^{n-1}\psi_i.
\]

\begin{lemma}\label{lemma:psi} Fix $\varepsilon>0$ and let $n=\max \left\{4, \left[\frac{1}{\varepsilon}\right]+3\right\}$ and $R=\omega^{-1}(\varepsilon)$.
	For $1\leq i\leq n-1$, we have \begin{enumerate}
		\item [(i)]  $\psi\leq 0$, $\psi'(q_i)=e_i,$
		\item [(ii)] $\|\psi_i\|_{\infty}\leq \frac{3}{4}\Lambda\varepsilon d_i^2,$
		\item [(iii)] $\|\psi^\prime_i\|_{\infty}\leq (3\|\chi^\prime\|_\infty+1)\Lambda\varepsilon d_i,$
		\item [(iv)]$\|\psi^{\prime\prime}_i\|_{\infty}\leq (12\|\chi^{\prime\prime}\|_\infty+8\|\chi^\prime\|_\infty)\Lambda\varepsilon.$
	\end{enumerate}
	\end{lemma}
	
	\begin{proof}
		A direct calculation yields. Notice that the projected supports of $\psi_i$ are
pairwise disjoint and Lemma \ref{lemma:errors} says \[|e_i|\le \Lambda\varepsilon d_i.\qedhere\]
	\end{proof}
Recall that $v$ is a critical sub-action given in Proposition~\ref{prop:connection}. Set  $$
 w=v+ \psi.
$$
By Lemma~\ref{lemma:psi}, the function $w$ is periodic and Lipschitz, and it is $C^{1,1}$ on each $U_i$. We have $$w\leq v\quad \text{ and }\quad w'(q_i)=D_2S(q_{i-1},q_i),~ \forall 1\leq i\leq n.$$

\begin{proposition}\label{prop:ForwardContact}
There exists $\varepsilon_0>0$, depending only on $S$
and the fixed bump function $\chi$, such that if $0<\varepsilon\leq\varepsilon_0$, then  \[
T_+w(q_k)
=
w(q_{k+1})-S(q_k,q_{k+1})-c,
\qquad \forall 0\leq k\leq P-1.
\]
In fact, we can choose
\[
\varepsilon_0
:=
\min\left\{
1,\frac{\beta^2}{4M(2+\left(
12\|\chi''\|_\infty+8\|\chi'\|_\infty
\right)\Lambda)}
\right\}.
\]
\end{proposition}

\begin{proof}
Recall that 
\[
\beta:=\min_{\mathcal E}(-D_{12}S)>0,
\]and $$M:=\sup_{\mathcal E}\{1, |D_{12}S|, |D_{21}S|, |D_{11}S|, |D_{22}S|\}.$$ 
For any $k\in\mathbb{Z}$, Lemma~\ref{lemma:GreenRiccati} imply
\[
-D_{11}S(x_k,x_{k+1})<L_k<D_{22}S(x_{k-1},x_k).
\]
Hence
\[
|L_k|\leq M,\qquad 0<D_{11}S(x_k,x_{k+1})+L_k\leq2M.
\]
Again by Lemma~\ref{lemma:GreenRiccati}, we have \[
D_{22}S(x_k,x_{k+1})-L_{k+1}
=
\frac{\bigl(D_{12}S(x_k,x_{k+1})\bigr)^2}
     {D_{11}S(x_k,x_{k+1})+L_k}
\geq\frac{\beta^2}{2M}.
\]
Choose
\[
\varepsilon_0
:=
\min\left\{
1,\frac{\beta^2}{4M(2+\left(
12\|\chi''\|_\infty+8\|\chi'\|_\infty
\right)\Lambda)}
\right\}.
\]

Fix $0<\varepsilon\leq\varepsilon_0$. Then the fact $a_n,b_n\in (x_n-\rho,x_n+\rho)$ and  the backward Lipschitz
estimates give
\[
|a_i-x_i|<K_0^n\rho,
\qquad
|b_i-x_i|<K_0^n\rho, \qquad \forall 0\leq i\leq n.
\]
Since $q_i$ lies between $a_i$ and $b_i$, we have
\[
q_i\in U_i,
\qquad 0\leq i\leq n.
\]
Furthermore,
\[
d_i<2K_0^n\rho.
\]
Consequently, Lemma~\ref{lemma:psi} and
\eqref{eq:RhoEta} imply
\[
\|\psi\|_\infty
\leq
\frac34\Lambda\varepsilon
\max_{1\leq i<n}d_i^2
<
3\Lambda\varepsilon K_0^{2n}\rho^2
<
\eta.
\]
Then item (iv) of Proposition \ref{prop:connection}  therefore applies to $w$. Every global maximizer of
\[
y\longmapsto w(y)-S(q_i,y)-c
\]
lies in $U_{i+1}$.

We next identify this maximizer. For each $0\le i<n$, define
\[
\Phi_i(y):=w(y)-S(q_i,y)-c.
\]
We first show that
\begin{equation}\label{eq:forward-contact-stationarity}
\Phi_i'(q_{i+1})=0,
\qquad 0\le i<n.
\end{equation}
If $0\le i<n-1$, we can calculate that,
\[
w'(q_{i+1})= v'(q_{i+1})+\psi'(q_{i+1})=v'(q_{i+1})+e_{i+1}=D_2S(q_i,q_{i+1}),
\]
which proves \eqref{eq:forward-contact-stationarity}
for these indices.
For $i=n-1$, recall that
\[
q_{n-1}=a_{n-1},
\qquad q_n=a_n.
\]
And $(a_{n-1},a_n)$ belongs to the 2-Aubry set, so
\[
v'(q_n)=D_2S(q_{n-1},q_n).
\]
Since $w=v$ on $U_n$, we have
\[
w'(q_n)=D_2S(q_{n-1},q_n),
\]
which proves \eqref{eq:forward-contact-stationarity}
also for $i=n-1$.

We next establish strict concavity on $U_{i+1}$. Lemma~\ref{lemma:psi} gives
\[
\|\psi''\|_\infty
\le
\left(
12\|\chi''\|_\infty+8\|\chi'\|_\infty
\right)\Lambda\varepsilon.
\]
Together with the estimate for $v''$, this yields
\[
w''(y)
\le
L_{i+1}
+
\left[
1+
\left(
12\|\chi''\|_\infty+8\|\chi'\|_\infty
\right)\Lambda
\right]\varepsilon
\]
for almost every $y\in U_{i+1}$.

By the item (ii) of Proposition \ref{prop:connection} and  $R=\omega^{-1}(\varepsilon)$, we also have
\[
\left|
D_{22}S(q_i,y)-D_{22}S(x_i,x_{i+1})
\right|
\le\varepsilon,
\qquad y\in U_{i+1}.
\]
Therefore, for almost every $y\in U_{i+1}$,
\[
\begin{aligned}
\Phi_i''(y)
&=w''(y)-D_{22}S(q_i,y)\\
&\le
L_{i+1}-D_{22}S(x_i,x_{i+1})\\
&\quad+
\left[
2+
\left(
12\|\chi''\|_\infty+8\|\chi'\|_\infty
\right)\Lambda
\right]\varepsilon\\
&\le
-\frac{\beta^2}{2M}
+
\left[
2+
\left(
12\|\chi''\|_\infty+8\|\chi'\|_\infty
\right)\Lambda
\right]\varepsilon\\
&\le -\frac{\beta^2}{4M},
\end{aligned}
\]
where the last inequality follows from
$\varepsilon\le\varepsilon_0$.

Since $\Phi_i\in C^{1,1}(U_{i+1})$, integrating this
inequality and using
\eqref{eq:forward-contact-stationarity} gives
\[
\Phi_i(y)
\le
\Phi_i(q_{i+1})
-\frac{\beta^2}{8M}|y-q_{i+1}|^2,
\qquad y\in U_{i+1}.
\]
Thus $q_{i+1}$ is the unique maximizer of $\Phi_i$
on $U_{i+1}$.
Every global maximizer lies in this interval, so
$q_{i+1}$ is also its unique global maximizer.
It follows that
\begin{equation}\label{eq:forward-contact-connecting}
T_+w(q_i)
=
w(q_{i+1})-S(q_i,q_{i+1})-c,
\qquad 0\le i<n.
\end{equation}

It remains to consider the retained edges, indexed by
$n\le k<P$.
By construction,
\[
q_k=x_{\ell-n+k}-k_a,
\qquad n\le k\le P,
\]
so these points belong to the original projected Aubry set.
Since $v$ agrees with the backward weak K.A.M. solution $u$
on the projected Aubry set, they are calibrated by $v$:
\[
v(q_{k+1})-v(q_k)
=
S(q_k,q_{k+1})+c,
\qquad n\le k<P.
\]

The supports of the $\psi$ avoid all the retained
vertices, including $q_P=q_0+m$.
Hence
\[
\psi(q_k)=0,
\qquad
w(q_k)=v(q_k),
\qquad n\le k\le P.
\]
Furthermore, every correction is nonpositive, so
$w\le v$ on $\mathbb R$.
The monotonicity of $T_+$ and that $v$ is a critical sub-action
therefore imply
\[
T_+w(q_k)\le T_+v(q_k)\le v(q_k).
\]
Combining these facts, we obtain
\[
\begin{aligned}
T_+w(q_k)
&\le v(q_k)\\
&=v(q_{k+1})-S(q_k,q_{k+1})-c\\
&=w(q_{k+1})-S(q_k,q_{k+1})-c\\
&\le T_+w(q_k).
\end{aligned}
\]
The last inequality follows by taking $y=q_{k+1}$
in the supremum defining $T_+w(q_k)$.
All the inequalities are therefore equalities, proving
the desired identity for $n\le k<P$.
Together with \eqref{eq:forward-contact-connecting},
this proves the proposition.
\end{proof}

\subsection{The potential perturbation $V$}
\label{subsection:potential}
Our aim in this section is to construct $V\in C^\infty(\mathbb{T})$ such that \begin{enumerate}
	\item [(a)]$w(y)-w(x)\le S_V(x,y)+c,\quad \forall x,y\in\mathbb R,$
	\item [(b)] $w(q_{k+1})-w(q_k)=S_V(q_k,q_{k+1})+c,
\quad\forall 0\le k\leq P-1,$
	\item [(c)]$\|V\|_{C^2(\mathbb{T})}\leq C^\prime\varepsilon.$
\end{enumerate}
Recall the definition of forward Lax--Oleinik operator $$T_+f(x):=\sup_{y\in\mathbb R}
\bigl\{f(y)-S(x,y)-c\bigr\}.$$
By Proposition~\ref{prop:ForwardContact}, if $0<\varepsilon\le\varepsilon_0$, then we can replace (a) and (b) by
\begin{enumerate}
	\item [(a$^\prime$)] $V(x)\leq (w-T_+w)(x), \quad \forall x\in\mathbb{R},$
	\item [(b$^\prime$)] $V(q_k)=(w-T_+w)(q_k), \quad \forall 0\le k\leq P-1,$
\end{enumerate}where \[
\varepsilon_0
:=
\min\left\{
1,\frac{\beta^2}{4M(2+\left(
12\|\chi''\|_\infty+8\|\chi'\|_\infty
\right)\Lambda)}
\right\}.
\]
Fix $0<\varepsilon\le\varepsilon_0$. Set
\[
C_\psi:=
\left(
12\|\chi''\|_\infty+8\|\chi'\|_\infty
\right)\Lambda
\]
\[
C_*:=
2+\frac{8M^2(3+C_\psi)}{\beta^2}.
\]

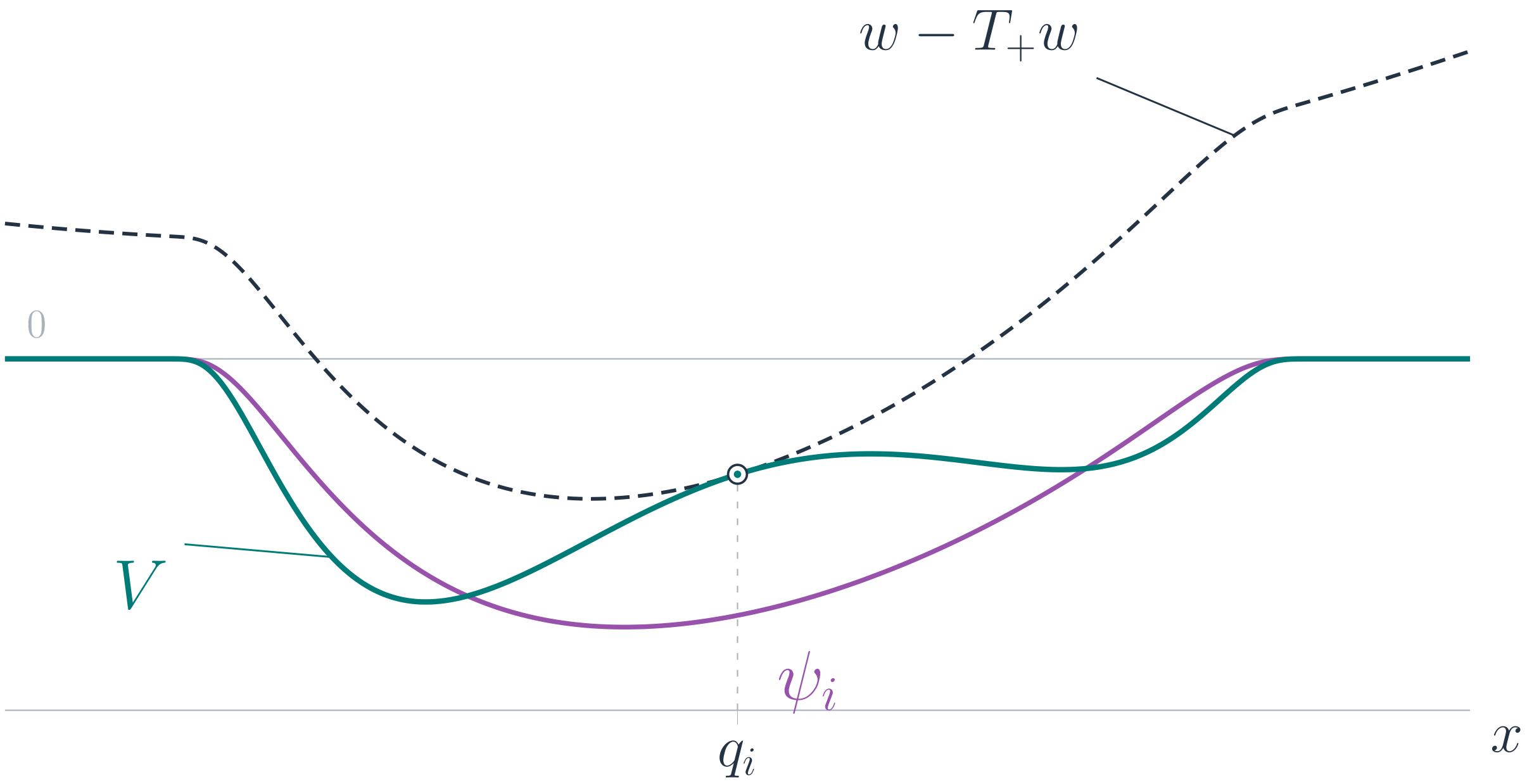
\begin{figure}[htbp]
\centering
\begin{tikzpicture}
\begin{axis}[
  gb axis,
  height=7.5cm,
  xmin=.82,xmax=1.38,
  ymin=-.137,ymax=.143,
  domain=.82:1.38,
  xtick={1.1},
  xticklabels={$q_i$}
]
  \draw[gbGray,line width=.4pt]
    (axis cs:.82,0)--(axis cs:1.38,0);
  \node[anchor=south west,text=gbGray,font=\small]
    at (axis cs:.822,.002) {$0$};

  \draw[gbGray,dash pattern=on 2pt off 3pt]
    (axis cs:1.1,-.137)--(axis cs:1.1,-.045);

  \addplot[
    gbInk,
    line width=1.1pt,
    dash pattern=on 4.5pt off 2.5pt
  ] {gbD(x)};
  \addplot[gbPurple,line width=1.4pt]
    {gbpsi(x)};
  \addplot[gbTeal,line width=1.6pt]
    {gbV(x)};

  \filldraw[fill=white,draw=gbInk,line width=.7pt]
    (axis cs:1.1,-.045) circle[radius=2.8pt];
  \fill[gbTeal]
    (axis cs:1.1,-.045) circle[radius=1.1pt];

  \node[gbInk,font=\large,anchor=west] (Dlabel)
    at (axis cs:1.14,.126) {$w-T_+w$};
  \draw[gbInk,line width=.55pt]
    (Dlabel.south east)--(axis cs:1.29,{gbD(1.29)});

  \node[gbTeal,font=\Large,anchor=west] (Vlabel)
    at (axis cs:.855,-.088) {$V$};
  \draw[gbTeal,line width=.55pt]
    (Vlabel.north east)--(axis cs:.945,{gbV(.945)});

  \node[gbPurple,font=\Large]
    at (axis cs:1.127,-.126) {$\psi_i$};
\end{axis}
\end{tikzpicture}
\caption{The potential satisfies $V\leq w-T_+w$,
with tangential contact at $q_i$.}
\label{fig:local-potential}
\end{figure}

 For $1\le i\leq n-1$, define
\[
Q_i(x)
:=
(w-T_+w)(q_i)+(e_i+o_i)(x-q_i)
-\frac{C_*\varepsilon}{2}(x-q_i)^2,
\]
and
\begin{equation}\label{eq:simple-V-definition}
V_i(x):=
\chi\!\left(\frac{x-q_i}{d_i/4}\right)Q_i(x).
\end{equation}
Extend each $V_i$ by zero to the circle and then
periodically to $\mathbb R$, and set
\[
V:=\sum_{i=1}^{n-1}V_i.
\]
So $V\in C^\infty(\mathbb{T})$ and \[
\operatorname{supp}V
\subset
\bigcup_{i=1}^{n-1}\operatorname{pr}(C_i).
\]

\begin{lemma}
	$V\le w-T_+w.$ 
\end{lemma}

\begin{proof}
	Fix $1\le i<n$ and define
\[
G(x,y):=v(x)+S(x,y)+c-w(y),
\qquad (x,y)\in U_i\times U_{i+1}.
\]
This function is $C^{1,1}$ on the rectangle. The almost everywhere Hessian of $G$ is $$D^2G=\begin{pmatrix}
a & b\\
b & d
\end{pmatrix}:=\begin{pmatrix}
 v''(x)+D_{11}S(x,y) & D_{12}S(x,y)\\
 D_{21}S(x,y) & D_{22}S(x,y)-w''(y)
\end{pmatrix}.$$
The corresponding reference matrix is
\[\begin{pmatrix}
a_0 & b_0\\
b_0 & d_0
\end{pmatrix}:=\begin{pmatrix}
 L_i+D_{11}S(x_i,x_{i+1}) & D_{12}S(x_i,x_{i+1})\\
 D_{21}S(x_i,x_{i+1}) & D_{22}S(x_i,x_{i+1})-L_{i+1}
\end{pmatrix}
\]
By Lemma~\ref{lemma:GreenRiccati},
\begin{equation}\label{eq:simple-reference-matrix}
a_0=\frac{b_0^2}{d_0},
\qquad
0<a_0\le2M, \qquad d_0\geq \frac{\beta^2}{2M}.
\end{equation}
So \begin{equation}\label{eq:b_0^2/d_0}
	0<\frac{b_0^2}{d_0}\leq 2M.
\end{equation} 
Since $\varepsilon\le\varepsilon_0$, we have \begin{equation}\label{eq:varepsilon0}
	(2+C_\psi)\varepsilon\le\frac{\beta^2}{4M}.
\end{equation}
In fact, the item (i) of Proposition~\ref{prop:connection}, Lemma~\ref{lemma:psi},
and $R=\omega^{-1}(\varepsilon)$ give
\[
|a-a_0|\le2\varepsilon,
\qquad
|b-b_0|\le\varepsilon,
\qquad
|d-d_0|\le(2+C_\psi)\varepsilon.
\]
Combining \eqref{eq:simple-reference-matrix}, \eqref{eq:varepsilon0} and $|d-d_0|\le(2+C_\psi)\varepsilon$, we get \begin{equation}\label{eq:d}
	d\geq \frac{\beta^2}{4M}.
\end{equation}
Moreover, $|b+b_0|\le 2M$, so
\[
\begin{aligned}
\left|\frac{b^2}{d}-\frac{b_0^2}{d_0}\right|
&\le
\frac{|b^2-b_0^2|}{d}
+
\frac{b_0^2}{d_0}\frac{|d-d_0|}{d}\\
&\le
\frac{2M\cdot\varepsilon}{\beta^2/4M}
+
2M\cdot \frac{(2+C_\psi)\varepsilon}{\beta^2/4M}\\
&=
\frac{8M(3+C_\psi)}{\beta^2}\varepsilon.
\end{aligned}
\]
Therefore, \begin{align*}
	a-\frac{b^2}{d}=\left(a_0-\frac{b_0^2}{d_0}\right)+(a-a_0)+\left(\frac{b_0^2}{d_0}-\frac{b^2}{d}\right)\geq -C_*\varepsilon. 
\end{align*}
Consider
\[
\widetilde G_i(x,y)
:=
G(x,y)+\frac{C_*\varepsilon}{2}(x-q_i)^2.
\]
Its almost-everywhere Hessian is
\[
D^2\widetilde G_i
=
\begin{pmatrix}
a+C_*\varepsilon & b\\
b & d
\end{pmatrix}.
\]
The matrix is positive semideﬁnite. Since $\widetilde G_i\in C^{1,1}$, its distributional
Hessian is represented by its almost-everywhere Hessian,
which is positive semidefinite.
Therefore, $\widetilde G_i$ is convex by
\cite[Theorem 3.1, page 163]{dudley1977second}. So $\widetilde G_i$ is  convex on $U_i\times U_{i+1}$.

By Proposition~\ref{prop:ForwardContact}, we have $$G(q_i,q_{i+1})=v(q_i)-T_+w(q_i).$$The definitions of $o_i$ and the derivatives of $w$ give
\[
D_1G(q_i,q_{i+1})=o_i,
\qquad
D_2G(q_i,q_{i+1})=0.
\]
The supporting-plane inequality for $\widetilde G_i$
therefore yields
\begin{equation}\label{eq:simple-two-variable-support}
G(x,y)
\ge
v(q_i)-T_+w(q_i)+o_i(x-q_i)
-\frac{C_*\varepsilon}{2}(x-q_i)^2
\end{equation}
for every $(x,y)\in U_i\times U_{i+1}$. By the item (iv) in
Proposition~\ref{prop:connection} for $w$,
\[
v(x)-T_+w(x)=\min_{y\in U_{i+1}}G(x,y),
\qquad x\in U_i.
\]
Taking the minimum in
\eqref{eq:simple-two-variable-support} gives
\begin{equation}\label{eq:simple-H-support}
v(x)-T_+w(x)
\ge
v(q_i)-T_+w(q_i)+o_i(x-q_i)
-\frac{C_*\varepsilon}{2}(x-q_i)^2,
\qquad x\in U_i.
\end{equation}
No differentiability of $T_+w$ is needed for this
inequality.

We now prove $V\le w-T_+w$.
At $q_i$, the definition of $\psi_i$ gives
\[
\psi(q_i)=-\frac{|e_i|d_i}{2}.
\]
For brevity, write
\[
\chi_i(x):=\chi\!\left(\frac{x-q_i}{d_i/4}\right).
\]
Using the original formula for $\psi_i$, we obtain
the exact identity
\[
V_i(x)-\psi_i(x)
=
\chi_i(x)
\left[
v(q_i)-T_+w(q_i)+o_i(x-q_i)
-\frac{C_*\varepsilon}{2}(x-q_i)^2
\right].
\]
On the support of $\chi_i$,
\eqref{eq:simple-H-support} and $v\geq w\geq  T_+w$ imply
\[
V_i(x)-\psi_i(x)
\le\chi_i(x)(v-T_+w)(x)
\le (v-T_+w)(x), \quad \forall x\in\mathbb{R}.
\]
The periodic supports are pairwise disjoint.
Thus at every point at most one summand in
$\sum_i(V_i-\psi_i)$ is nonzero.
Outside their union the sum is zero.
Consequently,
\[
V-\psi\le v-T_+w
\quad\text{on }\mathbb R.\qedhere
\]
\end{proof}

\begin{lemma}
	$V(q_k)=(w-T_+w)(q_k), \ \forall 0\leq k\leq P-1$.
\end{lemma}

\begin{proof}

For $1\le k<n$, the identity $\chi(0)=1$ immediately
gives
\[
V(q_k)=Q_k(q_k)=(w-T_+w)(q_k).
\]
At every retained position $q_k$, $n\le k\le P$, the item (vii) of Proposition \ref{prop:connection} gives
\[
V(q_k)=\psi(q_k)=0.
\]

For $n\le k<P$, the calibration and
Proposition~\ref{prop:ForwardContact} therefore imply
\[
\begin{aligned}
w(q_k)-T_+w(q_k)
&=w(q_k)-w(q_{k+1})+S(q_k,q_{k+1})+c\\
&=v(q_k)-v(q_{k+1})+S(q_k,q_{k+1})+c\\
&=0=V(q_k).
\end{aligned}
\]

Finally, for $k=0$, the disjointness of the supports
gives
\[
V(q_0)=0.
\]
Notice that $q_0=b_0$, $q_1=b_1$ and the pair $(b_0,b_1)$ is calibrated by $v$,
so the same computation gives
\[
w(q_0)-T_+w(q_0)=0=V(q_0).\qedhere
\]
\end{proof}

\begin{lemma}
	$\|V\|_{C^2(\mathbb{T})}\leq C^\prime \varepsilon.$
\end{lemma}

\begin{proof}
For $1\leq i\leq n-1$, Evaluate \eqref{eq:simple-two-variable-support}
at $(a_i,a_{i+1})$.
Since $(a_i,a_{i+1})$ is calibrated by $v$,
\[
G(a_i,a_{i+1})=-\psi(a_{i+1}).
\]
Therefore
\[
v(q_i)-T_+w(q_i)
\le
-\psi(a_{i+1})
+|o_i|\,|a_i-q_i|
+\frac{C_*\varepsilon}{2}|a_i-q_i|^2.
\]
Using
\[
|a_i-q_i|\le d_i,
\qquad
|o_i|\le\Lambda\varepsilon d_i,
\qquad
d_{i+1}\le K_0d_i,
\]
and item (ii) of Lemma~\ref{lemma:psi},
we obtain
\begin{equation}\label{eq:simple-H-value}
0\le v(q_i)-T_+w(q_i)\le \left(\frac34\Lambda K_0^2+\Lambda+\frac{C_*}{2}\right)\varepsilon d_i^2.
\end{equation}
So \begin{equation}
-\frac{3}{4}\Lambda \varepsilon d_i^2\le w(q_i)-T_+w(q_i)\le \left(\frac34\Lambda K_0^2+\Lambda+\frac{C_*}{2}\right)\varepsilon d_i^2.
\end{equation}
It follows that
\[
|w(q_i)-T_+w(q_i)|\le\left(\frac34\Lambda K_0^2+\Lambda+\frac{C_*}{2}\right)\varepsilon d_i^2.
\]
Also,
\[
|e_i+o_i|\le2\Lambda\varepsilon d_i.
\]

On $|x-q_i|\le d_i/4$, these estimates give
\[
|Q_i(x)|\le \left(\frac{3}{4}\Lambda (K_0^2+2)+\frac{17}{32}C_*\right)\varepsilon d_i^2,
\qquad
|Q_i'(x)|\le \left(2\Lambda+\frac{C_*}{4}\right)
\varepsilon d_i,
\qquad
|Q_i''(x)|=C_*\varepsilon.
\]
The product rule applied to
\eqref{eq:simple-V-definition} yields
\[
\|V_i\|_\infty
\le \left(\frac{3}{4}\Lambda (K_0^2+2)+\frac{17}{32}C_*\right)\varepsilon d_i^2,
\]
\[
\|V_i'\|_\infty
\le
\left(
4\|\chi'\|_\infty\left(\frac{3}{4}\Lambda (K_0^2+2)+\frac{17}{32}C_*\right)+\left(2\Lambda+\frac{C_*}{4}\right)
\right)\varepsilon d_i,
\]
and
\[
\|V_i''\|_\infty
\le
\left(
16\|\chi''\|_\infty\left(\frac{3}{4}\Lambda (K_0^2+2)+\frac{17}{32}C_*\right)
+8\|\chi'\|_\infty \left(2\Lambda+\frac{C_*}{4}\right)
+C_*
\right)\varepsilon.
\]
Because $d_i\le\varepsilon\le1$ and the periodic
supports are pairwise disjoint, these estimates imply
\[
\|V\|_{C^2}\le C^\prime\varepsilon,
\]
where, for the sum convention of the $C^2$ norm,
one may take
\[
\begin{aligned}
C^\prime:={}&
\left(
1+4\|\chi'\|_\infty+16\|\chi''\|_\infty
\right)\left(\frac{3}{4}\Lambda (K_0^2+2)+\frac{17}{32}C_*\right)\\
&+
\left(1+8\|\chi'\|_\infty\right)\left(2\Lambda+\frac{C_*}{4}\right)
+C_*.
\end{aligned}
\]
This constant $C^\prime$ is only depending on $S$ and $\chi$.
\end{proof}

\section{Proof of (B2$^\prime$): $HM^1\subset\overline{Q^1}$}

Fix an exact conservative twist map of the cylinder $F:\mathbb{A}\rightarrow\mathbb{A}$ with the generating function $S\in C^2(\mathbb R^{2})$. Suppose that the Aubry set $\mathcal{A}$ associated with $S$ is minimal and hyperbolic. Our aim is to show that, there exists $\{V_j\}_{j\in\mathbb{N}}\subset C^\infty(\mathbb T)$ with $V_j\rightarrow 0$ in the $C^\infty$ topology such that the Aubry set $\mathcal{A}_{V_j}$ associated with the perturbed generating function  $S(x,y)-V_j(x)$ contains a periodic orbit.

If $\mathcal A$ contains a periodic orbit, there is nothing to prove. We therefore assume that $\mathcal A$  contains no periodic orbit. Let $K=:\pi_1\mathcal{A}\subset\mathbb T$. By the Aubry graph and order properties, the dynamics $F$ on $\mathcal A$ induces a cyclic-order-preserving homeomorphism $T$ on $K$ by topological conjugacy. Its lift
\[ \widetilde{T}:\widetilde{K}\longrightarrow\widetilde {K}, \qquad \widetilde K=\{x\in\mathbb R:\operatorname{pr}(x)\in K\}, \] is strictly increasing and satisfies \[ \widetilde{T}(x+1)=\widetilde{T}(x)+1. \]
Then Lemma~\ref{lemma:ExtensionCircle} provides an orientation-preserving circle
homeomorphism $f$ extending $T$.

\begin{lemma}\label{lemma:irrational}
	If $\mathcal A$  is minimal and hyperbolic and contains no periodic orbit. Then the rotation number of $\widetilde{T}$ is irrational and $K\ne \mathbb{T}$.
\end{lemma}

\begin{proof}
The dynamics $T$ on $K$ is minimal. Since \(T\) is minimal and \(K\) contains no periodic orbit, it follows from Lemma~\ref{lemma:RationalRotationNumber} that $\rho(\widetilde{T})\notin\mathbb Q.$

Moreover, the dynamics $F$ on the compact hyperbolic set $\mathcal A$ is expansive. Expansivity is preserved by topological conjugacy on compact spaces, so $T|_K$ is expansive. Lemma \ref{lemma:MinimalExpansive} therefore gives $ K\subsetneq\mathbb T.$
\end{proof}
We work on the space 
\[\mathscr E=\mathbb R^2/\mathbb Z(1,1).\]
The elements in $\mathscr E$ is denoted by the equivalence class $[x,y]$.
The $C^1$-diffeomorphism  Legendre transform $\mathcal L$:
\[
[x,y]\longmapsto (\operatorname{pr}(x),-D_1S(x,y))
\]
identifies $\mathscr E$ with $\mathbb T\times\mathbb R$. 
Recall that $$\mathcal{L}^{-1}( \mathcal A)=\widehat{\mathcal A}=\{(x, \widetilde{T}(x)):x\in\widetilde{K}\}/\mathbb Z(1,1)\subset\mathscr E$$
is the $2$-Aubry set, see Definition \ref{def:Aubry}. The function
\[
\tau([x,y]):=y-x
\]
is well defined on $\mathscr E$. For $u\in C^0(\mathbb T)$, define
\[
\delta u([x,y]):=u(y)-u(x).
\]
This is a coboundary on $\mathscr E$. We shall construct a smooth potential $\varphi\in C^\infty(\mathbb{T})$ whose pullback to the space $\mathscr E$ differs from the function $\tau$ by a coboundary near $\widehat{\mathcal A}$.

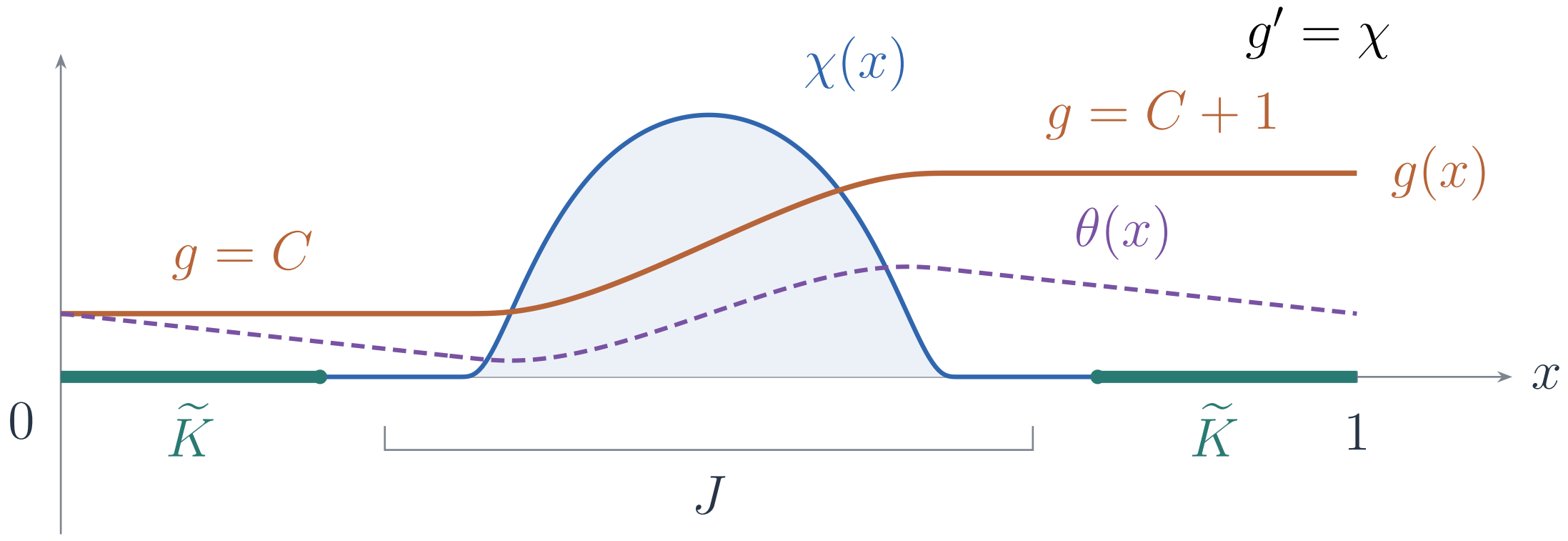
\begin{figure}[htbp]
    \centering
\begingroup
\definecolor{ink}{HTML}{263445}
\definecolor{kcolor}{HTML}{297A72}
\definecolor{chicolor}{HTML}{3066AE}
\definecolor{gcolor}{HTML}{B76438}
\definecolor{thetacolor}{HTML}{7952A3}
\begin{tikzpicture}[x=12cm,y=1.3cm,
  every node/.style={font=\normalsize},
  axis/.style={draw=ink!60,line width=.5pt,-{Stealth[length=4pt]}}]

\draw[axis] (0,0)--(1.12,0) node[right] {\textcolor{ink}{$x$}};
\draw[axis] (0,-1.12)--(0,2.30);
\node[below left=2pt] at (0,0) {\textcolor{ink}{$0$}};
\draw[ink!60,line width=.5pt] (1,-.04)--(1,.04);
\node[below=5pt] at (1,0) {\textcolor{ink}{$1$}};

\begin{scope}[yscale=.45]
\fill[chicolor!9] (.3,0)--plot coordinates {
  (0.300000,0.000000) (0.302500,0.000000) (0.305000,0.000000) (0.307500,0.000014)
  (0.310000,0.000396) (0.312500,0.002919) (0.315000,0.011053) (0.317500,0.028600)
  (0.320000,0.058322) (0.322500,0.101473) (0.325000,0.157980) (0.327500,0.226857)
  (0.330000,0.306597) (0.332500,0.395482) (0.335000,0.491776) (0.337500,0.593840)
  (0.340000,0.700196) (0.342500,0.809548) (0.345000,0.920784) (0.347500,1.032963)
  (0.350000,1.145302) (0.352500,1.257155) (0.355000,1.367994) (0.357500,1.477396)
  (0.360000,1.585022) (0.362500,1.690605) (0.365000,1.793939) (0.367500,1.894868)
  (0.370000,1.993279) (0.372500,2.089090) (0.375000,2.182251) (0.377500,2.272732)
  (0.380000,2.360521) (0.382500,2.445625) (0.385000,2.528059) (0.387500,2.607848)
  (0.390000,2.685027) (0.392500,2.759634) (0.395000,2.831714) (0.397500,2.901312)
  (0.400000,2.968478) (0.402500,3.033261) (0.405000,3.095714) (0.407500,3.155887)
  (0.410000,3.213832) (0.412500,3.269600) (0.415000,3.323240) (0.417500,3.374801)
  (0.420000,3.424332) (0.422500,3.471878) (0.425000,3.517485) (0.427500,3.561196)
  (0.430000,3.603053) (0.432500,3.643096) (0.435000,3.681364) (0.437500,3.717894)
  (0.440000,3.752722) (0.442500,3.785881) (0.445000,3.817404) (0.447500,3.847320)
  (0.450000,3.875660) (0.452500,3.902450) (0.455000,3.927716) (0.457500,3.951482)
  (0.460000,3.973772) (0.462500,3.994607) (0.465000,4.014007) (0.467500,4.031990)
  (0.470000,4.048574) (0.472500,4.063773) (0.475000,4.077604) (0.477500,4.090078)
  (0.480000,4.101208) (0.482500,4.111004) (0.485000,4.119475) (0.487500,4.126630)
  (0.490000,4.132474) (0.492500,4.137014) (0.495000,4.140254) (0.497500,4.142197)
  (0.500000,4.142844) (0.502500,4.142197) (0.505000,4.140254) (0.507500,4.137014)
  (0.510000,4.132474) (0.512500,4.126630) (0.515000,4.119475) (0.517500,4.111004)
  (0.520000,4.101208) (0.522500,4.090078) (0.525000,4.077604) (0.527500,4.063773)
  (0.530000,4.048574) (0.532500,4.031990) (0.535000,4.014007) (0.537500,3.994607)
  (0.540000,3.973772) (0.542500,3.951482) (0.545000,3.927716) (0.547500,3.902450)
  (0.550000,3.875660) (0.552500,3.847320) (0.555000,3.817404) (0.557500,3.785881)
  (0.560000,3.752722) (0.562500,3.717894) (0.565000,3.681364) (0.567500,3.643096)
  (0.570000,3.603053) (0.572500,3.561196) (0.575000,3.517485) (0.577500,3.471878)
  (0.580000,3.424332) (0.582500,3.374801) (0.585000,3.323240) (0.587500,3.269600)
  (0.590000,3.213832) (0.592500,3.155887) (0.595000,3.095714) (0.597500,3.033261)
  (0.600000,2.968478) (0.602500,2.901312) (0.605000,2.831714) (0.607500,2.759634)
  (0.610000,2.685027) (0.612500,2.607848) (0.615000,2.528059) (0.617500,2.445625)
  (0.620000,2.360521) (0.622500,2.272732) (0.625000,2.182251) (0.627500,2.089090)
  (0.630000,1.993279) (0.632500,1.894868) (0.635000,1.793939) (0.637500,1.690605)
  (0.640000,1.585022) (0.642500,1.477396) (0.645000,1.367994) (0.647500,1.257155)
  (0.650000,1.145302) (0.652500,1.032963) (0.655000,0.920784) (0.657500,0.809548)
  (0.660000,0.700196) (0.662500,0.593840) (0.665000,0.491776) (0.667500,0.395482)
  (0.670000,0.306597) (0.672500,0.226857) (0.675000,0.157980) (0.677500,0.101473)
  (0.680000,0.058322) (0.682500,0.028600) (0.685000,0.011053) (0.687500,0.002919)
  (0.690000,0.000396) (0.692500,0.000014) (0.695000,0.000000) (0.697500,0.000000)
  (0.700000,0.000000)
}--cycle;
\draw[chicolor,line width=1.2pt] (0,0)--(.3,0)
  plot coordinates {
  (0.300000,0.000000) (0.302500,0.000000) (0.305000,0.000000) (0.307500,0.000014)
  (0.310000,0.000396) (0.312500,0.002919) (0.315000,0.011053) (0.317500,0.028600)
  (0.320000,0.058322) (0.322500,0.101473) (0.325000,0.157980) (0.327500,0.226857)
  (0.330000,0.306597) (0.332500,0.395482) (0.335000,0.491776) (0.337500,0.593840)
  (0.340000,0.700196) (0.342500,0.809548) (0.345000,0.920784) (0.347500,1.032963)
  (0.350000,1.145302) (0.352500,1.257155) (0.355000,1.367994) (0.357500,1.477396)
  (0.360000,1.585022) (0.362500,1.690605) (0.365000,1.793939) (0.367500,1.894868)
  (0.370000,1.993279) (0.372500,2.089090) (0.375000,2.182251) (0.377500,2.272732)
  (0.380000,2.360521) (0.382500,2.445625) (0.385000,2.528059) (0.387500,2.607848)
  (0.390000,2.685027) (0.392500,2.759634) (0.395000,2.831714) (0.397500,2.901312)
  (0.400000,2.968478) (0.402500,3.033261) (0.405000,3.095714) (0.407500,3.155887)
  (0.410000,3.213832) (0.412500,3.269600) (0.415000,3.323240) (0.417500,3.374801)
  (0.420000,3.424332) (0.422500,3.471878) (0.425000,3.517485) (0.427500,3.561196)
  (0.430000,3.603053) (0.432500,3.643096) (0.435000,3.681364) (0.437500,3.717894)
  (0.440000,3.752722) (0.442500,3.785881) (0.445000,3.817404) (0.447500,3.847320)
  (0.450000,3.875660) (0.452500,3.902450) (0.455000,3.927716) (0.457500,3.951482)
  (0.460000,3.973772) (0.462500,3.994607) (0.465000,4.014007) (0.467500,4.031990)
  (0.470000,4.048574) (0.472500,4.063773) (0.475000,4.077604) (0.477500,4.090078)
  (0.480000,4.101208) (0.482500,4.111004) (0.485000,4.119475) (0.487500,4.126630)
  (0.490000,4.132474) (0.492500,4.137014) (0.495000,4.140254) (0.497500,4.142197)
  (0.500000,4.142844) (0.502500,4.142197) (0.505000,4.140254) (0.507500,4.137014)
  (0.510000,4.132474) (0.512500,4.126630) (0.515000,4.119475) (0.517500,4.111004)
  (0.520000,4.101208) (0.522500,4.090078) (0.525000,4.077604) (0.527500,4.063773)
  (0.530000,4.048574) (0.532500,4.031990) (0.535000,4.014007) (0.537500,3.994607)
  (0.540000,3.973772) (0.542500,3.951482) (0.545000,3.927716) (0.547500,3.902450)
  (0.550000,3.875660) (0.552500,3.847320) (0.555000,3.817404) (0.557500,3.785881)
  (0.560000,3.752722) (0.562500,3.717894) (0.565000,3.681364) (0.567500,3.643096)
  (0.570000,3.603053) (0.572500,3.561196) (0.575000,3.517485) (0.577500,3.471878)
  (0.580000,3.424332) (0.582500,3.374801) (0.585000,3.323240) (0.587500,3.269600)
  (0.590000,3.213832) (0.592500,3.155887) (0.595000,3.095714) (0.597500,3.033261)
  (0.600000,2.968478) (0.602500,2.901312) (0.605000,2.831714) (0.607500,2.759634)
  (0.610000,2.685027) (0.612500,2.607848) (0.615000,2.528059) (0.617500,2.445625)
  (0.620000,2.360521) (0.622500,2.272732) (0.625000,2.182251) (0.627500,2.089090)
  (0.630000,1.993279) (0.632500,1.894868) (0.635000,1.793939) (0.637500,1.690605)
  (0.640000,1.585022) (0.642500,1.477396) (0.645000,1.367994) (0.647500,1.257155)
  (0.650000,1.145302) (0.652500,1.032963) (0.655000,0.920784) (0.657500,0.809548)
  (0.660000,0.700196) (0.662500,0.593840) (0.665000,0.491776) (0.667500,0.395482)
  (0.670000,0.306597) (0.672500,0.226857) (0.675000,0.157980) (0.677500,0.101473)
  (0.680000,0.058322) (0.682500,0.028600) (0.685000,0.011053) (0.687500,0.002919)
  (0.690000,0.000396) (0.692500,0.000014) (0.695000,0.000000) (0.697500,0.000000)
  (0.700000,0.000000)
}--(1,0);
\end{scope}
\node[above right=3pt] at (.55,1.82) {\textcolor{chicolor}{$\chi(x)$}};

\def\GapConstant{.45}
\begin{scope}[shift={(0,\GapConstant)}]
\draw[gcolor,line width=1.4pt] (0,0)--(.3,0)
  plot coordinates {
  (0.300000,0.000000) (0.302500,0.000000) (0.305000,0.000000) (0.307500,0.000000)
  (0.310000,0.000000) (0.312500,0.000004) (0.315000,0.000020) (0.317500,0.000067)
  (0.320000,0.000173) (0.322500,0.000370) (0.325000,0.000691) (0.327500,0.001170)
  (0.330000,0.001835) (0.332500,0.002711) (0.335000,0.003818) (0.337500,0.005174)
  (0.340000,0.006791) (0.342500,0.008678) (0.345000,0.010840) (0.347500,0.013282)
  (0.350000,0.016005) (0.352500,0.019008) (0.355000,0.022290) (0.357500,0.025847)
  (0.360000,0.029676) (0.362500,0.033771) (0.365000,0.038127) (0.367500,0.042738)
  (0.370000,0.047599) (0.372500,0.052703) (0.375000,0.058042) (0.377500,0.063612)
  (0.380000,0.069404) (0.382500,0.075412) (0.385000,0.081630) (0.387500,0.088050)
  (0.390000,0.094667) (0.392500,0.101473) (0.395000,0.108463) (0.397500,0.115630)
  (0.400000,0.122967) (0.402500,0.130470) (0.405000,0.138132) (0.407500,0.145947)
  (0.410000,0.153909) (0.412500,0.162014) (0.415000,0.170255) (0.417500,0.178628)
  (0.420000,0.187128) (0.422500,0.195748) (0.425000,0.204486) (0.427500,0.213334)
  (0.430000,0.222290) (0.432500,0.231348) (0.435000,0.240504) (0.437500,0.249753)
  (0.440000,0.259092) (0.442500,0.268516) (0.445000,0.278020) (0.447500,0.287601)
  (0.450000,0.297255) (0.452500,0.306978) (0.455000,0.316766) (0.457500,0.326616)
  (0.460000,0.336523) (0.462500,0.346483) (0.465000,0.356494) (0.467500,0.366552)
  (0.470000,0.376653) (0.472500,0.386794) (0.475000,0.396971) (0.477500,0.407181)
  (0.480000,0.417420) (0.482500,0.427686) (0.485000,0.437974) (0.487500,0.448282)
  (0.490000,0.458606) (0.492500,0.468943) (0.495000,0.479290) (0.497500,0.489643)
  (0.500000,0.500000) (0.502500,0.510357) (0.505000,0.520710) (0.507500,0.531057)
  (0.510000,0.541394) (0.512500,0.551718) (0.515000,0.562026) (0.517500,0.572314)
  (0.520000,0.582580) (0.522500,0.592819) (0.525000,0.603029) (0.527500,0.613206)
  (0.530000,0.623347) (0.532500,0.633448) (0.535000,0.643506) (0.537500,0.653517)
  (0.540000,0.663477) (0.542500,0.673384) (0.545000,0.683234) (0.547500,0.693022)
  (0.550000,0.702745) (0.552500,0.712399) (0.555000,0.721980) (0.557500,0.731484)
  (0.560000,0.740908) (0.562500,0.750247) (0.565000,0.759496) (0.567500,0.768652)
  (0.570000,0.777710) (0.572500,0.786666) (0.575000,0.795514) (0.577500,0.804252)
  (0.580000,0.812872) (0.582500,0.821372) (0.585000,0.829745) (0.587500,0.837986)
  (0.590000,0.846091) (0.592500,0.854053) (0.595000,0.861868) (0.597500,0.869530)
  (0.600000,0.877033) (0.602500,0.884370) (0.605000,0.891537) (0.607500,0.898527)
  (0.610000,0.905333) (0.612500,0.911950) (0.615000,0.918370) (0.617500,0.924588)
  (0.620000,0.930596) (0.622500,0.936388) (0.625000,0.941958) (0.627500,0.947297)
  (0.630000,0.952401) (0.632500,0.957262) (0.635000,0.961873) (0.637500,0.966229)
  (0.640000,0.970324) (0.642500,0.974153) (0.645000,0.977710) (0.647500,0.980992)
  (0.650000,0.983995) (0.652500,0.986718) (0.655000,0.989160) (0.657500,0.991322)
  (0.660000,0.993209) (0.662500,0.994826) (0.665000,0.996182) (0.667500,0.997289)
  (0.670000,0.998165) (0.672500,0.998830) (0.675000,0.999309) (0.677500,0.999630)
  (0.680000,0.999827) (0.682500,0.999933) (0.685000,0.999980) (0.687500,0.999996)
  (0.690000,1.000000) (0.692500,1.000000) (0.695000,1.000000) (0.697500,1.000000)
  (0.700000,1.000000)
}--(1,1);
\node[above=4pt] at (.14,0) {\textcolor{gcolor}{$g=C$}};
\node[above=4pt] at (.85,1) {\textcolor{gcolor}{$g=C+1$}};
\node[right=4pt] at (1,1) {\textcolor{gcolor}{$g(x)$}};
\end{scope}
\node at (.97,2.45) {\textcolor{black}{$g'=\chi$}};

\begin{scope}[shift={(0,\GapConstant)}]
\draw[thetacolor,line width=1.15pt,dash pattern=on 3.5pt off 2pt]
  (0,0)--(.3,-.3) plot coordinates {
  (0.300000,-0.300000) (0.302500,-0.302500) (0.305000,-0.305000) (0.307500,-0.307500)
  (0.310000,-0.310000) (0.312500,-0.312496) (0.315000,-0.314980) (0.317500,-0.317433)
  (0.320000,-0.319827) (0.322500,-0.322130) (0.325000,-0.324309) (0.327500,-0.326330)
  (0.330000,-0.328165) (0.332500,-0.329789) (0.335000,-0.331182) (0.337500,-0.332326)
  (0.340000,-0.333209) (0.342500,-0.333822) (0.345000,-0.334160) (0.347500,-0.334218)
  (0.350000,-0.333995) (0.352500,-0.333492) (0.355000,-0.332710) (0.357500,-0.331653)
  (0.360000,-0.330324) (0.362500,-0.328729) (0.365000,-0.326873) (0.367500,-0.324762)
  (0.370000,-0.322401) (0.372500,-0.319797) (0.375000,-0.316958) (0.377500,-0.313888)
  (0.380000,-0.310596) (0.382500,-0.307088) (0.385000,-0.303370) (0.387500,-0.299450)
  (0.390000,-0.295333) (0.392500,-0.291027) (0.395000,-0.286537) (0.397500,-0.281870)
  (0.400000,-0.277033) (0.402500,-0.272030) (0.405000,-0.266868) (0.407500,-0.261553)
  (0.410000,-0.256091) (0.412500,-0.250486) (0.415000,-0.244745) (0.417500,-0.238872)
  (0.420000,-0.232872) (0.422500,-0.226752) (0.425000,-0.220514) (0.427500,-0.214166)
  (0.430000,-0.207710) (0.432500,-0.201152) (0.435000,-0.194496) (0.437500,-0.187747)
  (0.440000,-0.180908) (0.442500,-0.173984) (0.445000,-0.166980) (0.447500,-0.159899)
  (0.450000,-0.152745) (0.452500,-0.145522) (0.455000,-0.138234) (0.457500,-0.130884)
  (0.460000,-0.123477) (0.462500,-0.116017) (0.465000,-0.108506) (0.467500,-0.100948)
  (0.470000,-0.093347) (0.472500,-0.085706) (0.475000,-0.078029) (0.477500,-0.070319)
  (0.480000,-0.062580) (0.482500,-0.054814) (0.485000,-0.047026) (0.487500,-0.039218)
  (0.490000,-0.031394) (0.492500,-0.023557) (0.495000,-0.015710) (0.497500,-0.007857)
  (0.500000,0.000000) (0.502500,0.007857) (0.505000,0.015710) (0.507500,0.023557)
  (0.510000,0.031394) (0.512500,0.039218) (0.515000,0.047026) (0.517500,0.054814)
  (0.520000,0.062580) (0.522500,0.070319) (0.525000,0.078029) (0.527500,0.085706)
  (0.530000,0.093347) (0.532500,0.100948) (0.535000,0.108506) (0.537500,0.116017)
  (0.540000,0.123477) (0.542500,0.130884) (0.545000,0.138234) (0.547500,0.145522)
  (0.550000,0.152745) (0.552500,0.159899) (0.555000,0.166980) (0.557500,0.173984)
  (0.560000,0.180908) (0.562500,0.187747) (0.565000,0.194496) (0.567500,0.201152)
  (0.570000,0.207710) (0.572500,0.214166) (0.575000,0.220514) (0.577500,0.226752)
  (0.580000,0.232872) (0.582500,0.238872) (0.585000,0.244745) (0.587500,0.250486)
  (0.590000,0.256091) (0.592500,0.261553) (0.595000,0.266868) (0.597500,0.272030)
  (0.600000,0.277033) (0.602500,0.281870) (0.605000,0.286537) (0.607500,0.291027)
  (0.610000,0.295333) (0.612500,0.299450) (0.615000,0.303370) (0.617500,0.307088)
  (0.620000,0.310596) (0.622500,0.313888) (0.625000,0.316958) (0.627500,0.319797)
  (0.630000,0.322401) (0.632500,0.324762) (0.635000,0.326873) (0.637500,0.328729)
  (0.640000,0.330324) (0.642500,0.331653) (0.645000,0.332710) (0.647500,0.333492)
  (0.650000,0.333995) (0.652500,0.334218) (0.655000,0.334160) (0.657500,0.333822)
  (0.660000,0.333209) (0.662500,0.332326) (0.665000,0.331182) (0.667500,0.329789)
  (0.670000,0.328165) (0.672500,0.326330) (0.675000,0.324309) (0.677500,0.322130)
  (0.680000,0.319827) (0.682500,0.317433) (0.685000,0.314980) (0.687500,0.312496)
  (0.690000,0.310000) (0.692500,0.307500) (0.695000,0.305000) (0.697500,0.302500)
  (0.700000,0.300000)
}--(1,0);
\node[above=3pt] at (.82,.17) {\textcolor{thetacolor}{$\theta(x)$}};
\end{scope}

\draw[kcolor,line width=3.2pt] (0,0)--(.20,0);
\draw[kcolor,line width=3.2pt] (.80,0)--(1,0);
\foreach \s in {.20,.80}
  \fill[kcolor] (\s,0) circle (1.9pt);
\node[below=2pt] at (.10,0) {\textcolor{kcolor}{$\widetilde{K}$}};
\node[below=2pt] at (.89,0) {\textcolor{kcolor}{$\widetilde{K}$}};
\draw[ink!60,line width=.5pt] (.25,-.35)--(.25,-.52)--(.75,-.52)--(.75,-.35);
\node[below=2pt] at (.5,-.52) {\textcolor{ink}{$J$}};
\end{tikzpicture}
\endgroup

    \caption{The construction of $\chi$, $g$, and $\theta$.}
    \label{fig:local-coboundary}
\end{figure}

\begin{lemma}\label{lemma:Coboundary}
Suppose that $\mathcal A$ is minimal and hyperbolic and contains no periodic orbit. Then there exist $\varphi,\theta\in C^\infty(\mathbb T)$ and an open neighborhood $\mathcal U$ of $\widehat{\mathcal A}$ such that 
\begin{equation}\label{eq:local-coboundary}
	\varphi\circ \pi_1=\tau+\delta\theta, \qquad \text{ on } \mathcal U.
\end{equation} \end{lemma}

\begin{proof}
Throughout the proof, functions on $\mathbb T$ are identified with their $1$-periodic lifts to $\mathbb R$. By the preceding lemma, $K\subsetneq\mathbb T$. Choose a nonempty open interval $J$ whose closure is contained in $\mathbb T\setminus K$, and choose
\[ \chi\in C^\infty(\mathbb T),\qquad \chi\ge0,\qquad \operatorname{supp}\chi\subset J,\qquad \int_{\mathbb T}\chi(x)\,dx=1. \]
Since $\chi-1$ has zero integral, there exists $\theta\in C^\infty(\mathbb T)$ such that \[ \theta'=\chi-1. \] Set \[ g(x):=x+\theta(x). \] Then \[ g(x+1)=g(x)+1,\qquad g'(x)=\chi(x). \] In particular, $g$ is locally constant on a neighborhood of $\widetilde K$.
Define $\varphi_0:K\to\mathbb R$ by \begin{equation}\label{eq:coboundary} \varphi_0(\operatorname{pr}(x)) :=g(\widetilde T(x))-g(x), \qquad x\in\widetilde K. \end{equation}
This is well defined, since replacing $x$ by $x+k$, $k\in\mathbb Z$, increases both terms on the right-hand side by $k$.

Moreover, $\varphi_0$ is locally constant on $K$. Indeed, on $\widetilde K$,  $g$ is constant near both $x$ and $\widetilde T(x)$, and $\widetilde T$ is continuous. Hence the right-hand side of \eqref{eq:coboundary} is constant when $x$ varies in a sufficiently small neighborhood within $\widetilde K$.
By compactness, $\varphi_0$ takes finitely many values, say $a_1,\ldots,a_N$. The level sets \[ K_j:=\{z\in K:\varphi_0(z)=a_j\}, \qquad 1\le j\le N, \] are pairwise disjoint compact subsets of $\mathbb T$. Choose pairwise disjoint open neighborhoods $U_j$ of $K_j$ and smooth cutoff functions $\eta_j$ supported in $U_j$ and equal to $1$ on a neighborhood of $K_j$. Define \[\varphi:=\sum_{j=1}^N a_j\eta_j. \]
Then $\varphi\in C^\infty(\mathbb T)$, and $\varphi=a_j$ on a neighborhood of each $K_j$. In particular, $\varphi|_K=\varphi_0$, and $\varphi$ is locally constant on a neighborhood of $K$.

Now define \[ \Psi([x,y]):=\tau([x,y])+\delta\theta([x,y])-\varphi\circ \pi_1([x,y]), \qquad [x,y]\in\mathscr E. \]
In fact, its lift $$\widetilde{\Psi}(x,y)=g(y)-g(x)-\varphi(x), \qquad (x,y)\in\mathbb{R}^{2}.$$
 For every $x\in\widetilde K$, equation \eqref{eq:coboundary} gives \[ \Psi([x,\widetilde T(x)])=0. \] Thus $\Psi$ vanishes on $\widehat{\mathcal A}$.  Furthermore, $\Psi$ is locally constant near every point of $\widehat{\mathcal A}$: both endpoints of $[x,\widetilde T(x)]$ belong to $\widetilde K$, where $g$ is locally constant, and $\varphi$ is locally constant near $x$. 
Consequently, \[ \mathcal U := \operatorname{Int}_{\mathscr E}\bigl(\Psi^{-1}(\{0\})\bigr) \] is an open neighborhood of $\widehat{\mathcal A}$. 
On $\mathcal U$, we have $$ \tau+\delta\theta-\varphi\circ \pi_1=0, \qquad \forall \, [x,y]\in\mathcal U. $$ This proves the lemma.
\end{proof}

We next compare the minimizing measures of two perturbation
families. For $t\in\mathbb R$, define \[ S_t(x,y):=S(x,y)-t(y-x), \qquad S_t^\varphi(x,y):=S(x,y)-t\varphi(x). \]
The first family varies the cohomology class, whereas the second family varies only the potential. Let $c(S_t)$ and $c(S_t^\varphi)$ be the critical values associated with $S_t$ and $S_t^\varphi$ respectively. The sets of Mather measures are denoted by $\mathcal{P}_0(S_t)$ and  $\mathcal{P}_0(S_t^\varphi)$ respectively. The $2$-Aubry sets are denoted by $\widehat{\mathcal A}(S_t)$  and $\widehat{\mathcal A}(S_t^\varphi)$ respectively.

\begin{lemma}\label{lemma:CoboundaryTransfer}
There exists $t_*>0$ such that, for every $|t|<t_*$, \[ c(S_t)=c(S_t^\varphi)\quad \text{ and }\quad \mathcal{P}_0(S_t) = \mathcal{P}_0(S_t^\varphi). \] \end{lemma}

\begin{proof} Apply Lemma~\ref{lemma:UpperSemicontinuity}, the upper semicontinuity of minimal Aubry sets, jointly with respect to potential and cohomology.
Since the original Aubry set $\widehat{\mathcal A}$ is minimal, there exists $t_*>0$ such that
\[ \widehat{\mathcal A}(S_t) \cup \widehat{\mathcal A}(S_t^\varphi) \subset\mathcal U, \qquad |t|<t_*. \]
Together with Proposition~\ref{proposition:MinimizingMeasure},  every Mather measure for either perturbed generating function is supported in $\mathcal U$ providing $|t|<t_*$.
By Lemma~\ref{lemma:Coboundary}, \begin{equation}\label{eq:cost-coboundary} 
S_t(x,y)-S_t^\varphi(x,y) =t\,\delta\theta([x,y]), \qquad \forall [x,y]\in\mathcal U.
\end{equation}

Fix $|t|<t_*$ and choose $\mu_t\in \mathcal{P}_0(S_t)$. Using \eqref{eq:cost-coboundary} on its support, Lemma~\ref{lemma:ClosedMeasure} and  Proposition~\ref{proposition:MinimizingMeasure}, we obtain
\begin{align*}
	-c(S_t^\varphi)
&\le \int_{\mathscr E}S_t^\varphi\d\mu_t\\
&=\int_{\mathscr E}S_t\d\mu_t
-t\int_{\mathscr E}\delta\theta\d\mu_t\\
&=-c(S_t).
\end{align*}
Conversely, if
$\nu_t\in \mathcal{P}_0(S_t^\varphi)$, then
\begin{align*}
	-c(S_t)
&\le \int_{\mathscr E}S_t\d\nu_t\\
&=\int_{\mathscr E}S_t^\varphi\d\nu_t
+t\int_{\mathscr E}\delta\theta\d\nu_t\\
&=-c(S_t^\varphi).
\end{align*} 
Thus $c(S_t)=c(S_t^\varphi)$.
The same computation shows that every Mather measure for $S_t$ is minimizing for $S_t^\varphi$, and conversely.
This proves the lemma.
\end{proof}

We now choose the parameters $t$ so that $S_t$ has a periodic Mather measure. Lemma~\ref{lemma:irrational} says that $\rho(\widetilde{T})\notin\mathbb{Q}$.
  It  follows from \cite[Proposition 6.4.4]{zavidovique2025discrete} that for any $\mu\in \mathcal{P}_0(S)$, we have $$\rho(\mu)=\rho(\widetilde{T})\notin\mathbb{Q}.$$
 Consequently,
\[ \beta(\rho(\widetilde{T}))=-c=\min_{\rho\in\mathbb R}\beta(\rho), \]
and hence
\[ 0\in\partial\beta(\rho(\widetilde{T})). \]
Here the notation $\partial$ stands for subgradients of convex functions.
By Mather's differentiability theorem \cite{Mather1990}, the function $\beta$ is differentiable at every irrational rotation number. In particular, since $\rho(\widetilde{T})\notin\mathbb Q$, the function $\beta$ is differentiable at $\rho(\widetilde{T})$:
 \begin{equation}\label{eq:beta-derivative-zero} \beta'(\rho(\widetilde{T}))=0. \end{equation}
Choose rational numbers \[ \rho_j=\frac{p_j}{q_j}\longrightarrow\rho(\widetilde{T}), \qquad q_j\ge1,\qquad \gcd(p_j,q_j)=1, \]
and choose \[ t_j\in\partial\beta(\rho_j). \] By convexity of $\beta$ and
\eqref{eq:beta-derivative-zero},
\begin{equation}\label{eq:parameters-to-zero}
t_j\longrightarrow0.
\end{equation}
Let $\mu_j$ be a closed measure minimizing at
the rotation number $\rho_j$, that is, $$\rho(\mu_j)=\rho_j\quad \text{ and }\quad \int_{\mathscr E}S\d \mu_j=\beta(\rho_j).$$
Then Lemma~\ref{lemma:PartialBetaFunction} implies that
\[
\mu_j\in\mathcal P_0(S_{t_j}).
\]
By 
\cite[Theorem~6.6.11]{zavidovique2025discrete}, see also \cite{bangert1988mather},
for each $j$, for any $[x_0^{(j)},x_1^{(j)}]\in\operatorname{supp} \mu_j$, the associated calibrated configuration $(x_k^{(j)})_{k\in\mathbb Z}$ satisfies \[x_{k+q_j}^{(j)}=x_k^{(j)}+p_j.\]
Define the associated periodic measure by
\[
\nu_j:=\frac1{q_j}\sum_{k=0}^{q_j-1}
\delta_{[x_k^{(j)},x_{k+1}^{(j)}]}.
\]
By the same theorem, $\nu_j\in\mathcal P_0(S_{t_j})$.
 After dropping finitely
many terms we may assume that $|t_j|<t_*$ for every $j$. Lemma~\ref{lemma:CoboundaryTransfer}
therefore yields
\[
\nu_j\in\mathcal P_0(S_{t_j}^{\varphi}).
\]
In particular, by Proposition \ref{proposition:MinimizingMeasure},
\[
[x_k^{(j)},x_{k+1}^{(j)}]
\in\widehat{\mathcal A}(S_{t_j}^{\varphi}),
\qquad \forall \, k\in\mathbb Z.
\]
Then the periodic configuration
$(x_k^{(j)})_{k\in\mathbb Z}$  determines, by the Legendre transform, a periodic Aubry orbit \begin{equation}\label{eq:PeriodicAubryOrbit}
	(x_k^{(j)}, -D_1S_{t_j}^\varphi(x_k^{(j)}, x_{k+1}^{(j)}))_{k\in\mathbb Z}\subset \mathcal A(S_{t_j}^{\varphi})
\end{equation} for the generating function $S_{t_j}^\varphi$.
Finally, set
\[
V_j:=t_j\varphi.
\]
Then $V_j\in C^\infty(\mathbb T)$, and the Aubry set
$\mathcal A_{V_j}$ associated with
\[
S(x,y)-V_j(x)
=
S_{t_j}^\varphi(x,y)
\]
contains the periodic orbit \eqref{eq:PeriodicAubryOrbit}. As $t_j\rightarrow0$, the potentials $V_j\to0$ in the $C^\infty$ topology, as required.

\section{Proof of (A$^\prime$): $C^\infty(\mathbb T^d)\subset\overline{M^d}$}
Fix a symplectic twist map $F:\mathbb{A}^d\rightarrow\mathbb{A}^d$ with the generating function $S\in C^2(\mathbb{R}^{2d})$. Let $\mathcal{A}$ be the Aubry set associated with $S$. By Zorn's lemma, there exists a nonempty minimal compact $F$-invariant subset $\Gamma\subset \mathcal{A}$.  Let $K:=\pi_1\Gamma$. Choose a function $w\in C^\infty(\mathbb{T}^d)$ such that $w|_K=0$ and $w|_{\mathbb{T}^d\setminus K}>0$ and let $V_j:=-e^{-j}w$ for any $j\in\mathbb{N}$. Then $V_j\rightarrow 0$ in the $C^\infty$ topology. By Lemma \ref{lemma:ReduceAubrySet},  $F|_\Gamma=F_{V_j}|_\Gamma$ and  $\mathcal{A}_{V_j}=\Gamma$. Since $\Gamma$ is minimal, we also have $\mathcal{A}_{V_j}$ is minimal with respect to $F_{V_j}$ for any $j\in\mathbb{N}$. 

\section{Proof of (C$^\prime$): $Q^d\subset\overline{P^d}$}

Fix a symplectic twist map $F:\mathbb{A}^d\rightarrow\mathbb{A}^d$ with the generating function $S\in C^2(\mathbb{R}^{2d})$. Suppose that the Aubry set $\mathcal{A}$ associated with $S$ contains a periodic orbit.  Let $\Gamma\subset\mathcal A$ be a periodic orbit.  Let $K:=\pi_1\Gamma$. Choose a function $w\in C^\infty(\mathbb{T}^d)$ such that $w|_K=0$ and $w|_{\mathbb{T}^d\setminus K}>0$ and let $V_j:=-e^{-j}w$ for any $j\in\mathbb{N}$. Then $V_j\rightarrow 0$ in the $C^\infty$ topology. By Lemma \ref{lemma:ReduceAubrySet},  $F|_\Gamma=F_{V_j}|_\Gamma$ and  $\mathcal{A}_{V_j}=\Gamma$.  So $\mathcal{A}_{V_j}$ is a single periodic orbit with respect to $F_{V_j}$ for any $j\in\mathbb{N}$.

\section{Proof of (D$^\prime$): $P^d\subset\overline{HP^d}$}
Fix a symplectic twist map $F:\mathbb{A}^d\rightarrow\mathbb{A}^d$ with the generating function $S\in C^2(\mathbb R^{2d})$. Suppose that the Aubry set $\mathcal{A}$ associated with $S$ is a single periodic orbit. Our aim is to show that, there exists $\{V_j\}_{j\in\mathbb{N}}\subset C^\infty(\mathbb T^d)$ with $V_j\rightarrow 0$ in the $C^\infty$ topology such that the Aubry set $\mathcal{A}_{V_j}$ associated with the perturbed generating function  $S(x,y)-V_j(x)$ consists of a single hyperbolic periodic orbit.

\begin{proof}
	
Write the Aubry set as
\[
\mathcal {A}=\{z_0,\ldots,z_{q-1}\},
\]
where $q$ is its least period. Choose an orbit
$z_k=(x_k,p_k)$ satisfying
\[
x_{k+q}=x_k+\ell,\qquad p_{k+q}=p_k,
\qquad \ell\in{\mathbb Z}^d.
\]

Choose a nonnegative function $w\in C^\infty(\mathbb T^d)$ such that
\[
w(x_k)= D w(x_k)=0,\qquad  D^2w(x_k)=\mathbb I_d
\qquad\text{for every }0\leq k\leq q-1.
\]
Such a function can be constructed using nonnegative quadratic bumps
supported in pairwise disjoint neighborhoods of $(x_k)_{0\leq k\leq q-1}$.

Choose
\[
V_j=-e^{-j} w.
\]
Then $V_j\rightarrow0$ in the $C^\infty$ topology as $j\to+\infty$, and the perturbed generating function is
\[
S_j(x,y):=S(x,y)-V_j(x)
             =S(x,y)+e^{-j} w(x).
\]
Let  $\mathcal{A}_j$ be the Aubry set for $S_j$. By Lemma \ref{lemma:ReduceAubrySet}, we claim that $$\mathcal{A}_j=\mathcal{A}.$$
It remains to prove that $\mathcal {A}_j$ is hyperbolic.
Along the lifted orbit, set
\[
A_k=D_{22}S(x_{k-1},x_k)+D_{11}S(x_k,x_{k+1}),
\qquad
B_k=D_{12}S(x_k,x_{k+1}).
\]
Diagonal periodicity of $S$ and periodicity of the orbit imply
\[
A_{k+q}=A_k,\qquad B_{k+q}=B_k.
\]

For a finitely supported real sequence
$\eta=(\eta_k)_{k\in\mathbb Z}$, the Hessian of the original
action is
\[
Q(\eta)
=
\sum_{k\in\mathbb Z}
\left(\eta_k^TA_k\eta_k+2\eta_k^TB_k\eta_{k+1}\right).
\]
Every finite segment of an Aubry orbit minimizes the action with its
endpoints fixed. Taking endpoints outside the support of $\eta$
therefore gives
\[
Q(\eta)\ge0.
\]
Since $ D^2 w(x_k)=\mathbb{I}_d$, the perturbed Hessian satisfies
\[
Q_j(\eta)
=
Q(\eta)+e^{-j}\sum_{k\in\mathbb{Z}}|\eta_k|^2
\ge e^{-j}\sum_{k\in\mathbb{Z}}|\eta_k|^2.
\]

For finitely supported complex sequences $\eta=u+iv$, we use the Hermitian extension
\[
Q(u+iv)=Q(u)+Q(v).
\]
Thus
\[
Q(\eta)
=
\sum_{k\in\mathbb{Z}}
\left[
\eta_l^*A_k\eta_k
+
2\operatorname{Re}
\bigl(\eta_k^*B_k\eta_{k+1}\bigr)
\right],
\]
and the same estimate holds:
\begin{equation}\label{eq:hyperb-coercivity}
Q_j(\eta)\ge
e^{-j}\sum_k|\eta_k|^2.
\end{equation}

Define the discrete Jacobi operator by
\[
(J_j\eta)_k
=
B_{k-1}^T\eta_{k-1}
+(A_k+e^{-j}\mathbb{I})\eta_k
+B_k\eta_{k+1}.
\]
For finitely supported $\eta$, reindexing the sums gives
\begin{equation}\label{eq:hyperb-quadratic-identity}
Q_j(\eta)
=
\sum_{k\in\mathbb{Z}}\eta_k^*(J_j\eta)_k.
\end{equation}

Suppose, by contradiction, that
$
DF_{V_j}^q(z_0)
$
has an eigenvalue $\lambda$ with $|\lambda|=1$.
Choose a nonzero complex eigenvector $v_0$, and propagate it along the
linearized orbit:
\[
v_k=(\xi_k,\rho_k)=DF_{V_j}^k(z_0)v_0.
\]
Periodicity implies
\[
v_{k+q}=\lambda v_k,
\qquad
\xi_{k+q}=\lambda\xi_k.
\]
In particular, $(\xi_k)_{k\in\mathbb Z}$ is bounded.

Linearizing the generating equations gives
\[
\begin{aligned}
\rho_k
&=
-\bigl(D_{11}S(x_k,x_{k+1})+e^{-j}\mathbb{I}\bigr)\xi_k
-B_k\xi_{k+1},\\
\rho_{k+1}
&=
B_k^T\xi_k+D_{22}S(x_k,x_{k+1})\xi_{k+1}.
\end{aligned}
\]
Combining  these two equalities, we have
\begin{equation}\label{eq:hyperb-jacobi}
B_{k-1}^T\xi_{k-1}
+(A_k+e^{-j}\mathbb{I})\xi_k
+B_k\xi_{k+1}=0, 
\end{equation}
that is,  $J_j\xi=0$.

For a positive integer $N$, define the finite cutoff \[
\eta^{(N)}
=
\begin{cases}
\xi_k,&0\le k\le Nq-1,\\
0,&\text{otherwise}.
\end{cases}
\]
Therefore \eqref{eq:hyperb-coercivity} gives
\begin{equation}\label{eq:hyperb-cutoff-lower}
Q_j(\eta^{(N)})
\ge
e^{-j}\sum_{k=0}^{Nq-1}|\xi_k|^2
=
e^{-j} N\sum_{k=0}^{q-1}|\xi_k|^2.
\end{equation}

On the other hand, the Jacobi equation
\eqref{eq:hyperb-jacobi} implies
\[
(J_j\eta^{(N)})_k=0
\qquad\text{for }1\le k\le Nq-2.
\]
At the two endpoints,
\[
(J_j\eta^{(N)})_0=-B_{-1}^T\xi_{-1},
\qquad
(J_j\eta^{(N)})_{Nq-1}=-B_{Nq-1}\xi_{Nq}.
\]
Hence
\begin{align*}
	Q_j(\eta^{(N)})
=&\sum_{k\in\mathbb{Z}}{\eta_k^{(N)}}^*(J_V\eta^{(N)})_k\\ 
=&
-\xi_0^*B_{-1}\xi_{-1}
-\xi_{Nq-1}^*B_{Nq-1}\xi_{Nq}\\ 
=&-\xi_0^*B_{-1}\xi_{-1}-(\lambda^*)^N\xi_{-1}B_{-1}\lambda^N\xi_{0}\\
=&-2\operatorname{Re}\bigl(\xi_0^*B_{-1}\xi_{-1}\bigr),
\end{align*}
which is independent of $N$. This is impossible because $Q_j(\eta^{(N)})\geq e^{-j} N\sum_{k=0}^{q-1}|\xi_k|^2\rightarrow+\infty$ as $N\rightarrow+\infty$.

Thus $DF_{V_j}^q(z_0)$ has no eigenvalue on the unit circle, and
$\mathcal {A}_{j}$ is a hyperbolic periodic orbit.\end{proof}

\section{Proof of (E$^\prime$): $HP^d\subset\operatorname{Int}H^d$}\label{section:hyperbolic_open}
Fix an exact conservative twist map $F:\mathbb{A}^d\rightarrow\mathbb{A}^d$ with the generating function $S\in C^2(\mathbb{R}^{2d})$. Suppose that the Aubry set $\mathcal{A}$ associated with $S$ is a single hyperbolic periodic orbit. Our aim is to show that there exists $\varepsilon>0$ such that, for every $V\in C^\infty(\mathbb T^d)$ with $\|V\|_{C^2(\mathbb{T}^d)}<\varepsilon$, the Aubry set $\mathcal A_V$ associated with the perturbed generating function $S_V(x,y)=S(x,y)-V(x)$ is hyperbolic. 

\begin{proof}

We apply the stability of hyperbolicity \cite[Proposition 5.5.1]{brin2002introduction}.
Since $\mathcal A$ is a compact hyperbolic set for $F$,
there exist an open neighborhood $\mathcal U$ of
$\mathcal A$ and a $C^1$ neighborhood $\mathcal V$ of $F$ such that every compact
$G$-invariant set contained in $\mathcal U$, for $G\in\mathcal V$,
is hyperbolic. Since $\mathcal{A}$ is periodic and thus minimal,  it follows from  Lemma \ref{lemma:UpperSemicontinuity} that there exists 
$\varepsilon_1>0$ such that
\[
\|V\|_{C^2(\mathbb{T}^d)}<\varepsilon_1
\quad\Longrightarrow\quad
\mathcal A_V\subset \mathcal U.
\]
Moreover,  it follows from the generating equations that there is
$\varepsilon_2>0$ such that
\[
\|V\|_{C^2(\mathbb{T}^d)}<\varepsilon_2
\quad\Longrightarrow\quad
F_V\in\mathcal V.
\]
Set $\varepsilon=\min\{\varepsilon_1,\varepsilon_2\}$,
and suppose that $\|V\|_{C^2(\mathbb{T}^d)}<\varepsilon$. The set $\mathcal A_V$ is compact and $F_V$-invariant,
and is therefore hyperbolic .
\end{proof}

\section{Proof of (F$^\prime$): $HP^d\subset\operatorname{Int}P^d$}

Fix an exact conservative twist map $F:\mathbb{A}^d\rightarrow\mathbb{A}^d$ with the generating function $S\in C^2(\mathbb{R}^{2d})$. Suppose that the Aubry set $\mathcal{A}$ associated with $S$ is a single hyperbolic periodic orbit. Our aim is to show that there exists $\varepsilon>0$ such that, for every $V\in C^\infty(\mathbb T^d)$ with $\|V\|_{C^2(\mathbb{T}^d)}<\varepsilon$, the Aubry set $\mathcal A_V$ associated with the perturbed generating function $S_V(x,y)=S(x,y)-V(x)$ is a single periodic orbit.

\begin{proof}
The Aubry set $\mathcal A$ is a single hyperbolic
periodic orbit
\[
\mathcal A=\Gamma=\{z_0,\ldots,z_{q-1}\},
\qquad
F(z_i)=z_{i+1},
\]
where $q$ is the least period.
We first establish a fixed isolating neighborhood for the
perturbed periodic orbit. By
\cite[Proposition 5.5.3]{brin2002introduction}, every
diffeomorphism $G$ sufficiently $C^1$-close to $F$
has a hyperbolic periodic orbit
\[
\Gamma_G=\{z_0(G),\ldots,z_{q-1}(G)\},
\]
satisfying
\[
G(z_i(G))=z_{i+1}(G),
\qquad
z_i(G)\rightarrow z_i
\quad\text{as }G\rightarrow F.
\]

The uniform uniqueness statement in the shadowing theorem
\cite[Theorem 5.3.1]{brin2002introduction}
provides a neighborhood $\mathcal O$ of $\Gamma$,
a constant $\rho>0$, and, after shrinking, a $C^1$
neighborhood $\mathcal V$ of $F$, with the following
property: for each $G\in\mathcal V$ and each $0\leq i\leq q-1$, there is
at most one  $G$-orbit $(w_k)_{k\in\mathbb Z}$
contained in $\mathcal O$ such that
\begin{equation}\label{eq:hp-shadowing-uniqueness}
\sup_{k\in\mathbb Z}d(w_k,z_{i+k})<\rho.
\end{equation}
Indeed, the periodic sequence $(z_{i+k})_{k\in\mathbb Z}$
is a $G$-pseudo-orbit whose error tends to zero as
$G\to F$, so the uniform uniqueness statement applies.

Choose pairwise disjoint open
neighborhoods $U_i$ of $z_i$ such that
\[
\overline{U_i}\subset\mathcal O,
\qquad
U_i\subset B(z_i,\rho/2),
\]
and set
\[
\mathcal U:=\bigcup_{i=0}^{q-1}U_i.
\]
Because $F(z_i)=z_{i+1}$, the neighborhoods $U_i$
can be chosen sufficiently small that
\[
F(\overline{U_i})\cap\overline{U_j}=\varnothing
\qquad\text{whenever }j\ne i+1.
\]
Shrinking $\mathcal V$ further, we may therefore assume
that, for every $G\in\mathcal V$,
\begin{equation}\label{eq:hp-cyclic-neighborhoods}
z_i(G)\in U_i,
\qquad
G(U_i)\cap \mathcal U\subset U_{i+1}.
\end{equation}

We claim that
\begin{equation}\label{eq:hp-isolating-neighborhood}
\operatorname{Inv}(\mathcal U,G)
:=
\{w:G^k(w)\in \mathcal U\text{ for all }k\in\mathbb Z\}
=
\Gamma_G
\qquad \forall G\in\mathcal V.
\end{equation}
The inclusion $\Gamma_G\subset\operatorname{Inv}(\mathcal U,G)$
follows from \eqref{eq:hp-cyclic-neighborhoods}.
Conversely, take $w\in\operatorname{Inv}(\mathcal U,G)$ and let
$i$ be the index such that $w\in U_i$.
Then
\[
G^k(w)\in U_{i+k}
\qquad\text{for every }k\in\mathbb Z.
\]
Consequently, both orbits
$(G^k(w))_{k\in\mathbb Z}$ and
$(G^k(z_i(G)))_{k\in\mathbb Z}$
lie in $\mathcal O$ and satisfy
\eqref{eq:hp-shadowing-uniqueness}.
Uniqueness gives $w=z_i(G)$.
This proves \eqref{eq:hp-isolating-neighborhood}.

We now apply the upper semicontinuity of Aubry sets
established in Lemma \ref{lemma:UpperSemicontinuity}. Since $\mathcal A=\Gamma$
is a single periodic orbit, it is minimal. Hence, for
the fixed neighborhood $\mathcal U$ chosen above, there exists
$\varepsilon_1>0$ such that
\begin{equation}\label{eq:hp-aubry-containment}
\|V\|_{C^2(\mathbb{T}^d)}<\varepsilon_1
\quad\Longrightarrow\quad
\mathcal A_V\subset \mathcal U.
\end{equation}

Moreover,  it follows from the generating equations that there is
$\varepsilon_2>0$ such that
\[
\|V\|_{C^2(\mathbb{T}^d)}<\varepsilon_2
\quad\Longrightarrow\quad
F_V\in\mathcal V.
\]

Set $\varepsilon=\min\{\varepsilon_1,\varepsilon_2\}$,
and suppose that $\|V\|_{C^2(\mathbb{T}^d)}<\varepsilon$.
The Aubry set $\mathcal A_V$ is nonempty and $F_V$-invariant. By \eqref{eq:hp-aubry-containment},
every orbit through a point of $\mathcal A_V$
remains in $\mathcal U$. Hence
\[
\varnothing\ne\mathcal A_V
\subset\operatorname{Inv}(U,F_V)
=\Gamma_{F_V}.
\]
Since  $\Gamma_{F_V}$ is a single periodic orbit, invariance of $\mathcal A_V$
therefore gives the reverse inclusion, and consequently
\[
\mathcal A_V=\Gamma_{F_V}.
\]
In particular, $\mathcal A_V$ is a single periodic orbit.
\end{proof}

\section*{Acknowledgments}
This paper was completed during the first author's visit to the third author at the Universit\'e de Bordeaux.
The first author thanks his host for the invitation and warm hospitality.
He also thanks Marie-Claude Arnaud and Maxime Zavidovique for their generous help during his stay at Universit\'e Paris Cit\'e.
He is especially grateful to Marie-Claude Arnaud for her assistance with the administrative arrangements for his visit to Bordeaux.

\section*{AI-use declaration}
The authors used ChatGPT to assist with literature searches, correct grammatical errors, and convert their hand-drawn sketches into digital figures.
No AI tools were used to develop the mathematical ideas or devise the proofs presented in this paper.
The authors take sole responsibility for the entire content of the manuscript, including its main ideas, structure, and proofs.

\section*{Data availability}
This manuscript has no associated data.

\section*{Declarations}
\noindent\textbf{Competing interests.} The authors declare no competing interests.

\bibliographystyle{alpha}
\bibliography{reference}

\section*{Addresses}
\begingroup
\small
\noindent\begin{minipage}{\linewidth}
\textbf{Jianxing Du}\\
School of Mathematical Sciences, Beijing Normal University\\
No.~19 Xinjiekouwai Street, Haidian District\\
Beijing 100875, P.~R.~China\\
Email: \href{mailto:jianxingdu@mail.bnu.edu.cn}{\nolinkurl{jianxingdu@mail.bnu.edu.cn}}; \href{mailto:jxdu000@gmail.com}{\nolinkurl{jxdu000@gmail.com}}
\end{minipage}

\bigskip
\noindent\begin{minipage}{\linewidth}
\textbf{Xifeng Su}\\
School of Mathematical Sciences, Beijing Normal University\\
No.~19 Xinjiekouwai Street, Haidian District\\
Beijing 100875, P.~R.~China\\
Email: \href{mailto:xfsu@bnu.edu.cn}{\nolinkurl{xfsu@bnu.edu.cn}}
\end{minipage}

\bigskip
\noindent\begin{minipage}{\linewidth}
\textbf{Philippe Thieullen}\\
Institut de Math\'ematiques de Bordeaux, UMR~5251\\
Universit\'e de Bordeaux\\
351 cours de la Lib\'eration\\
33405 Talence Cedex, France\\
Email: \href{mailto:philippe.thieullen@u-bordeaux.fr}{\nolinkurl{philippe.thieullen@u-bordeaux.fr}}
\end{minipage}
\par
\endgroup

\end{document}